\documentclass[a4paper,10pt]{article}

\usepackage[T1]{fontenc}
\usepackage{lmodern}
\usepackage[margin=25mm]{geometry}
\usepackage{amsmath,amssymb,amsthm,mathtools}
\usepackage{microtype}
\usepackage{xcolor}
\usepackage[colorlinks=true,linkcolor=linkblue,citecolor=linkblue,urlcolor=linkblue,bookmarksnumbered=true]{hyperref}

\definecolor{linkblue}{RGB}{24,64,128}

\newcommand{\R}{\mathbb{R}}
\newcommand{\T}{\mathbb{T}}
\newcommand{\Z}{\mathbb{Z}}
\newcommand{\N}{\mathbb{N}}
\newcommand{\dd}{\,\mathrm{d}}
\newcommand{\osc}{\operatorname{osc}}
\newcommand{\supp}{\operatorname{supp}}

\newcommand{\essinf}{\operatorname*{ess\,inf}}
\newcommand{\esssup}{\operatorname*{ess\,sup}}
\newcommand{\sech}{\operatorname{sech}}

\newcommand{\ind}{\mathbf{1}}

\numberwithin{equation}{section}

\theoremstyle{plain}
\newtheorem{theorem}{Theorem}[section]
\newtheorem{lemma}[theorem]{Lemma}
\newtheorem{proposition}[theorem]{Proposition}
\newtheorem{corollary}[theorem]{Corollary}

\theoremstyle{definition}

\theoremstyle{remark}
\newtheorem{remark}[theorem]{Remark}

\allowdisplaybreaks[2]
\hypersetup{
  pdftitle={Global stability of scalar shocks: a sharp criterion, estimates uniform in viscosity, and shock shifts},
  pdfauthor={Zihao Ding, Qian Yuan, Yuan Yuan}
}

\title{\Large\bfseries Global stability of scalar shocks: a sharp criterion,\\[3pt]estimates uniform in viscosity, and shock shifts}
\author{%
  \begin{tabular}{@{}c@{\qquad}c@{\qquad}c@{}}
    Zihao Ding\textsuperscript{1} & Qian Yuan\textsuperscript{1} & Yuan Yuan\textsuperscript{2}
  \end{tabular}\\[0.7em]
  \begin{minipage}{0.96\textwidth}
    \centering\small
    \textsuperscript{1}Academy of Mathematics and Systems Science, Chinese Academy of Sciences,\\
    Beijing 100190, PR China\\[4pt]
    \textsuperscript{2}School of Mathematical Sciences, Key Laboratory of Mathematical Foundation\\
    and Computation in Nonlinear Sciences of Guangdong Higher Education Institutes,\\
    South China Normal University, Guangzhou 510631, China
  \end{minipage}%
}
\date{}

\begin{document}
\maketitle
\begingroup
  \renewcommand{\thefootnote}{}
  \footnotetext[0]{%
    \href{mailto:dingzihao26@mails.ucas.ac.cn}{\texttt{dingzihao26@mails.ucas.ac.cn}}~(Z.~Ding)\quad
    \href{mailto:qyuan@amss.ac.cn}{\texttt{qyuan@amss.ac.cn}}~(Q.~Yuan)\quad
    \href{mailto:yyuan2102@m.scnu.edu.cn}{\texttt{yyuan2102@m.scnu.edu.cn}}~(Y.~Yuan)}
\endgroup

\begin{abstract}
We study shocks for one-dimensional scalar conservation laws with uniformly convex flux. The perturbation $h\in L^\infty(\R)$ of the Riemann data need not be small or decay at infinity. We prove that for each fixed viscosity $\nu\ge0$, the solution approaches a moving shock profile in $L^\infty(\R)$ as~$t\to\infty$ if~and~only~if
\begin{equation*}
 \lim_{R\to\infty}\sup_{a\in\R}
 \left|\frac{1}{R}\int_a^{a+R} h(y)\dd y\right| = 0.
\end{equation*}
If this condition fails, the error is bounded away from zero uniformly in time, viscosity, and shock position. If it holds, the profile error is $o(1)$ and the shift from the unperturbed shock is $o(t)$. When $h$ has a bounded primitive, these bounds improve to $O(t^{-1/2})$ and $O(1)$, respectively. The estimates are uniform on every bounded viscosity interval $[0,\nu_*]$.

We characterize when the shift converges and derive sharp bounds on its growth. The shift converges, in particular, if the primitive of $h$ has almost periodic tails. For a stationary shock in Burgers' equation, we construct three counterexamples in which the profile error tends to zero but the shock position does not converge. (i)~The position can oscillate within a bounded interval even when $h$ has a bounded primitive. (ii)~An arbitrarily small smooth quasiperiodic perturbation on one side can drive the shock to $+\infty$ along a sequence of times. (iii)~For each $1<p<\infty$, the position can be unbounded in both directions even when $h$ vanishes at infinity and is arbitrarily small in $L^p(\R)\cap L^\infty(\R)$.
\end{abstract}

\medskip
\noindent{\small\textbf{Keywords.}\enspace Scalar conservation laws, viscous shocks, nonlocalized perturbations, shock shifts, almost periodic functions, vanishing viscosity.\par}
\noindent{\small\textbf{2020 Mathematics Subject Classification.}\enspace 35L65, 35L67, 35B35, 35B40, 35K15, 35F21.\par}

\medskip
\begingroup
  \small
  \linespread{1.05}\selectfont
  \tableofcontents
\endgroup

\section{Introduction and main results}\label{sec:intro}

We consider the scalar conservation law
\begin{equation}\label{eq:main-pde}
 u_t^\nu + \partial_x f(u^\nu) = \nu u_{xx}^\nu,
 \qquad u^\nu(0,x) = u_{\mathrm{in}}(x),
\end{equation}
for $t>0$, $x\in\R$, and $\nu\ge0$, with initial data
\begin{equation*}
 u_{\mathrm{in}}(x) =
 \begin{cases}
  u_-+h(x), & x<0,\\
  u_++h(x), & x>0,
 \end{cases}
 \qquad u_->u_+,\qquad h\in L^\infty(\R).
\end{equation*}
The flux $f$ is uniformly convex on an interval containing $u_\pm$ and the essential range of $u_{\mathrm{in}}$ (see~\eqref{eq:flux-hypothesis}). The perturbation $h$ is independent of $\nu$ and need neither be small nor decay at infinity. We take the bounded viscous solution for $\nu>0$ and the Kru\v{z}kov entropy solution for $\nu=0$. Denote by $s$ the Rankine--Hugoniot speed and by $\mathcal{S}_b^\nu$ the shock profile with end states $u_\pm$ centered at $b$. Thus $\mathcal{S}_b^0$ is the step with discontinuity at $x=b$.

If $h\in L^1(\R)$, conservation of mass determines the shift of the shock. Indeed, by~\eqref{eq:shock-normalization} the profile $\mathcal{S}_0^\nu$ differs from the Riemann data by an integrable function of zero mass, and translation by $a$ adds $(u_--u_+)a$ to the mass. For each fixed $\nu>0$, the $L^1$ stability theorem of Freist\"uhler and Serre~\cite{FS1998} thus gives
\begin{equation*}
 \lim_{t\to\infty}\bigl\|u^\nu(t)-\mathcal{S}_{st+a}^\nu\bigr\|_{L^1(\R)}=0,
 \qquad
 a=\frac{1}{u_--u_+}\int_\R h(y)\dd y.
\end{equation*}
For bounded $h$ this integral may not exist. Nevertheless, Engelberg and Schochet~\cite{ES2006} proved uniform convergence in space to a moving viscous shock when $h$ vanishes at both infinities. For data approaching periodic tails exponentially, Xin, Yuan, and Yuan~\cite{XYY2021} proved exponential convergence for fixed $\nu>0$ and identified the inviscid limit of the asymptotic shift. The corresponding inviscid problem was studied for a common periodic perturbation in~\cite{XYY2019} and for distinct periodic tails in~\cite{YY2020}. For balance laws with a stabilizing reaction, Blochas and Rodrigues~\cite{BR2024} obtained uniform stability for perturbations small in a viscosity-dependent norm.

For which bounded perturbations does the solution approach a moving shock? The answer involves the mean used by Lax~\cite[Definition~6.1 and Theorems~6.1--6.2]{Lax1957} in his study of decay to a constant. We prove in Theorem~\ref{thm:shock} that for each $\nu\ge0$,
\begin{equation*}
 \lim_{t\to\infty}\inf_{b\in\R}
 \bigl\|u^\nu(t)-\mathcal{S}_b^\nu\bigr\|_\infty=0
 \quad\Longleftrightarrow\quad
 \lim_{R\to\infty}\sup_{a\in\R}
 \left|\frac{1}{R}\int_a^{a+R}h(y)\dd y\right|=0.
\end{equation*}
For $\nu=0$, sufficiency follows from Lax's theorem and the decomposition in~\cite[Lemma~2.5]{YY2025}. The converse holds in a stronger form. If the mean condition fails, the error has a positive lower bound independent of $t>0$, $\nu\ge0$, and $b\in\R$. The supremum over $a$ is essential. A perturbation may satisfy $\int_0^x h(y)\dd y=o(|x|)$ as $|x|\to\infty$ and still equal $1$ on arbitrarily long intervals (see the example after Lemma~\ref{lem:uzm-classes}). If $h$ has uniform zero mean, the position $X^\nu(t)$ defined by~\eqref{eq:position-rule} satisfies
\begin{equation*}
 \bigl\|u^\nu(t)-\mathcal{S}_{X^\nu(t)}^\nu\bigr\|_\infty=o(1),
 \qquad
 \xi^\nu(t):=X^\nu(t)-st=o(t)
 \qquad (t\to\infty),
\end{equation*}
uniformly on every bounded viscosity interval $[0,\nu_*]$.

The difficulty in making these estimates uniform down to $\nu=0$ is already apparent in the periodic case. The periodic solutions on either side of the shock decay to their means uniformly for $0\le\nu\le1$~\cite[Lemma~3.8]{XYY2021}. Across the viscous layer, however, an error of order $\nu$ in the position can cause an $O(1)$ error in the solution. At $\nu=0$ any nonzero displacement of the step gives an $L^\infty$ error of $u_--u_+$. We determine the position from two solutions $P_\pm^\nu$ of the Hamilton--Jacobi equation associated with~\eqref{eq:main-pde}. Their initial values are $u_\pm x+H_{\mathrm{in}}(x)$, where $H_{\mathrm{in}}(x)=\int_0^x h(y)\dd y$. At large times the inviscid shock lies where the two potentials agree. For $\nu>0$ we impose a zero-mass condition as in~\cite{XYY2021} by setting a weighted average of $P_-^\nu-P_+^\nu$ across the layer equal to zero. Comparison with a smooth minimum of the potentials localizes the error to the layer. There a weighted estimate gives damping at rate $c/\nu$, so the far-field errors need not be integrable in time.

The relative shift $\xi^\nu(t)$ need not converge. For viscous shocks, Il'in and Oleinik~\cite[Theorem~1]{IO1960} proved convergence to a fixed translate when $h$ tends to zero at both infinities and both one-sided integrals of $h$ exist. Otherwise, different translates may arise locally along different sequences of times~\cite[Remark~2, pp.~203--205]{IO1960}. Even for monotone data the shift may diverge~\cite[Proposition~4.1 and Remark~4.2]{GS2024}. For more general wave patterns with nonlinear diffusion, Gasnikov~\cite[Theorem~3.1]{Gas2009} studied the asymptotic speeds of the fronts. For $h$ of uniform zero mean, we can test convergence along the unperturbed shock line $x=st$. By Theorem~\ref{thm:phase-main}\textup{(2)}, for each fixed $\nu\ge0$ the shift $\xi^\nu(t)$ has a finite limit if and only if $(P_+^\nu-P_-^\nu)(t,st)$ does. The corrections to the two affine potentials need not converge separately. Proposition~\ref{prop:initial-shift-criteria} gives equivalent conditions directly in terms of $H_{\mathrm{in}}$, using two Hopf--Lax minima for $\nu=0$ and Gaussian averages of $\exp[-f''(u_\pm)H_{\mathrm{in}}/(2\nu)]$ for fixed $\nu>0$. In the latter case we assume in addition that $H_{\mathrm{in}}$ is bounded and $h$ vanishes at both infinities.

When $H_{\mathrm{in}}$ is bounded, the profile error is $O(t^{-1/2})$ and the shift is bounded, uniformly for $0\le\nu\le\nu_*$. Yuan and Yuan~\cite[Theorem~2.1 and Remark~2.3]{YY2025} obtained these bounds for $\nu=0$ and left open whether the shift converges for every perturbation with a bounded primitive. The answer is negative even for Burgers' equation with $u_-=1$ and $u_+=-1$. In the first of three counterexamples to convergence of the shock position, $\|H_{\mathrm{in}}\|_\infty=\varepsilon$, $0<\varepsilon<1/4$, and for each fixed $\nu\ge0$,
\begin{equation*}
 X^\nu(t)=-\frac{\varepsilon}{2}\sin\log(1+t)+o(1)
 \qquad (t\to\infty).
\end{equation*}
In the second, an arbitrarily small smooth quasiperiodic perturbation on one side drives the shock to $+\infty$ along a sequence of times. In the third, for any prescribed $1<p<\infty$, the position is unbounded in both directions although $h$ vanishes at infinity and can be arbitrarily small in $L^p(\R)\cap L^\infty(\R)$. In all three examples the solution approaches a moving shock. The failure of the position to converge is independent of its definition, since any two positions giving a vanishing $L^\infty$ error differ by $o(1)$ for fixed $\nu>0$ and eventually coincide for $\nu=0$ (Theorem~\ref{thm:phase-main}\textup{(1)}).

The formula for the shift of a viscous shock under an integrable perturbation has a useful analogue when the total excess mass is undefined. We integrate $h$ between the feet of the two characteristics through $(t,st)$ with speeds $f'(u_\pm)$. If
\begin{equation*}
 \sup_{a\in\R}\left|\int_a^{a+R}h(y)\dd y\right|=O(R^r)
 \qquad (R\to\infty),\qquad 0<r<1,
\end{equation*}
then Theorem~\ref{thm:phase-main}\textup{(4)} gives, uniformly for $0\le\nu\le\nu_*$,
\begin{equation*}
 \xi^\nu(t)=\frac{1}{u_--u_+}
 \int_{(s-f'(u_-))t}^{(s-f'(u_+))t}h(y)\dd y
 +O\bigl(t^{r/(2-r)}\bigr).
\end{equation*}
The leading term is independent of $\nu$ and can grow like $t^r$. The exponent $r/(2-r)$ proposed for the shift in~\cite[Remark~2.2, (2.4)--(2.5)]{YY2025} is sharp for the \emph{remainder}. Both powers are optimal for every admissible flux and pair of end states. The inviscid profile estimate $O(t^{-(1-r)/(2-r)})$ in~\cite{YY2025} remains valid. For bounded $h\in L^p(\R)$, $1<p<\infty$, the optimal remainder estimate is $o(t^{(p-1)/(p+1)})$.

When $H_{\mathrm{in}}$ has Bohr almost periodic tails $F_\pm$ as in~\eqref{ap:tail-assumption}, the shift converges to $X_\infty^\nu$ uniformly for $0\le\nu\le\nu_*$. For $\nu=0$ we obtain $X_\infty^0=(\inf F_+-\inf F_-)/(u_--u_+)$ by Panov's theorem~\cite{Panov2021}. For the globally quadratic Burgers flux and $\nu>0$, our formula in terms of Bohr means allows the ranges of the perturbed states to overlap (cf.~\cite[Theorem~3.1]{YY2025}). The uniform convergence of the shifts also allows us to pass to the inviscid limit uniformly in time. On finite time intervals, Theorem~\ref{thm:vanishing} supplements the classical result~\cite{Kruzhkov1970} with quantitative bounds for the shock positions and profiles. Under~\eqref{ap:tail-assumption}, we obtain $u^\nu\to u^0$ in $L^p_{\mathrm{loc}}(\R)$, $1\le p<\infty$, uniformly for all $t\ge0$ as $\nu\downarrow0$ (Corollary~\ref{cor:uniform-time}).

\subsection{Problem setting and notation}\label{subsec:equation-data}\label{subsec:phase-assumptions}\label{subsec:profiles-potentials}

\paragraph{Initial data and flux.}
Write $\ind_E$ for the indicator of $E\subset\R$. For $u_->u_+$, define the step function $r_{\mathrm{in}}$ and its primitive by
\begin{equation}\label{eq:riemann-initial}
 r_{\mathrm{in}}(x) = u_-\ind_{(-\infty,0)}(x) + u_+\ind_{(0,\infty)}(x),
 \qquad
 J_{\mathrm{in}}(x) = \int_0^x r_{\mathrm{in}}(y)\dd y.
\end{equation}
For the perturbation and its primitive, we write
\begin{equation}\label{eq:perturbation-primitive}
 h = u_{\mathrm{in}} - r_{\mathrm{in}},
 \qquad
 H_{\mathrm{in}}(x) = \int_0^x h(y)\dd y,
 \qquad
 m = \|h\|_\infty.
\end{equation}
Unless otherwise stated, spatial norms are taken over $\R$, and $\|\cdot\|_\infty$ denotes the essential supremum norm. For $q\in L^\infty(\R)$, we write $\osc q = \esssup q - \essinf q$. For continuous $q$, this reduces to $\sup q - \inf q$.

We say that $h$ has \emph{uniform zero mean} if
\begin{equation}\label{eq:uniform-zero-mean}
 h\in\mathcal{U} := \left\{ q\in L^\infty(\R) :
 \lim_{R\to\infty}\sup_{a\in\R}
 \left|\frac{1}{R}\int_a^{a+R} q(y)\dd y\right| = 0 \right\}.
\end{equation}
The modulus of continuity of $H_{\mathrm{in}}$ is
\begin{equation}\label{eq:increment-modulus}
 \Omega(R) = \sup_{x\in\R}\sup_{|z|\le R}
 \bigl|H_{\mathrm{in}}(x+z) - H_{\mathrm{in}}(x)\bigr|,
 \qquad R\ge 0.
\end{equation}
By Lemma~\ref{lem:uzm-modulus}, $h\in\mathcal{U}$ if and only if $\Omega(R)=o(R)$ as $R\to\infty$. The nondecreasing function $\Omega$ need not be bounded.

The invariant interval $I$ for $u^\nu$ is given by
\begin{equation*}
 \underline{u} = \min\{u_-, u_+, \essinf u_{\mathrm{in}}\},
 \qquad
 \overline{u} = \max\{u_-, u_+, \esssup u_{\mathrm{in}}\},
 \qquad
 I = [\underline{u}, \overline{u}],
\end{equation*}
and we set $M = \max\{|\underline{u}|, |\overline{u}|\}$. We assume that
\begin{equation}\label{eq:flux-hypothesis}
 f\in C^4(\R),
 \qquad
 0 < \kappa \le f''(q) \le K \quad \text{for all } q\in I.
\end{equation}
The initial slopes $u_\pm+h$ of the auxiliary potentials below may lie outside $I$. We therefore fix a $C^4$ extension of $f$ that agrees with $f$ on a neighborhood of $I$ and satisfies
\begin{equation}\label{eq:extended-flux}
 0 < \kappa_0 \le f''(q) \le K_0 < \infty \quad \text{for all } q\in\R.
\end{equation}
To construct the extension, use a smooth cutoff equal to one near $I$ with compact support in $\{f''>0\}$ to interpolate between $f''$ and a positive constant. Integrate twice, matching $f$ and $f'$ on $I$. We denote the extension again by $f$ and use it for both auxiliary potentials. The bounds $\kappa_0,K_0$ may differ from $\kappa,K$. The extension leaves $u^\nu$ and the shock profile unchanged since both take values in $I$ almost everywhere.

For the auxiliary potentials, set
\begin{equation*}
 J = [\underline{u}-4m, \overline{u}+4m],
 \qquad
 M_J = \max\{|\underline{u}-4m|, |\overline{u}+4m|\} = M + 4m,
\end{equation*}
Both auxiliary potentials have spatial derivatives in $J$ almost everywhere, as we show below.

Throughout, $\nu_*>0$ is arbitrary, and $C,c>0$ may change from line to line. In estimates uniform in $\nu$, we fix the initial datum and $\nu_*$. The constants and starting times are then independent of $\nu$ in the stated interval. In Theorem~\ref{thm:shock} they may depend on $\|f\|_{C^4(J)}$, the bounds in~\eqref{eq:extended-flux}, $u_\pm$, $m$, $\Omega$, and $\nu_*$.

To express the decay estimates in terms of $\Omega$, set
\begin{equation}\label{eq:decay-modulus}
 \delta(0) = m,
 \qquad
 \delta(t) = \min\left\{ m, \inf_{R>0}
 \left[\frac{\Omega(R)}{R} + \frac{R}{2\kappa_0 t}\right] \right\},
 \qquad t>0.
\end{equation}
The function $\delta$ is bounded and nonincreasing on $[0,\infty)$. If $h\in\mathcal{U}$, taking $R=\sqrt{t}$ gives
\begin{equation*}
 0 \le \delta(t) \le \frac{\Omega(\sqrt{t})}{\sqrt{t}} + \frac{1}{2\kappa_0\sqrt{t}}
 \longrightarrow 0 \qquad \text{as } t\to\infty.
\end{equation*}
If, in addition,
\begin{equation}\label{eq:bounded-primitive}
 H_{\mathrm{in}} \in L^\infty(\R),
\end{equation}
we set
\begin{equation}\label{eq:initial-constants}
 B = \|H_{\mathrm{in}}\|_\infty,
 \qquad
 A = \osc H_{\mathrm{in}} = \sup H_{\mathrm{in}} - \inf H_{\mathrm{in}}.
\end{equation}

\paragraph{Almost periodic tails of the primitive.}
Let $\mathrm{AP}(\R)$ denote the space of real-valued Bohr almost periodic functions. It is the uniform closure of the real linear span of $1$, $\cos(\lambda x)$, and $\sin(\lambda x)$, $\lambda\in\R$. Every $w\in\mathrm{AP}(\R)$ has a Bohr mean
\begin{equation*}
 \mathcal{M}(w) = \lim_{R\to\infty}\frac{1}{R}\int_0^R w(x)\dd x,
\end{equation*}
which is continuous and translation invariant on $\mathrm{AP}(\R)$~\cite{Bohr1947}. For trigonometric polynomials, the averages converge to the constant term uniformly under translations. By uniform approximation, every $w\in\mathrm{AP}(\R)$ satisfies $|\mathcal{M}(w)|\le\|w\|_\infty$ and
\begin{equation*}
 \lim_{R\to\infty}\sup_{a\in\R}
 \left|\frac{1}{R}\int_a^{a+R}w(x)\dd x-\mathcal{M}(w)\right|=0.
\end{equation*}

The relative shift converges if $H_{\mathrm{in}}$ has almost periodic tails, that is, if there exist $F_-, F_+ \in \mathrm{AP}(\R)\cap W^{1,\infty}(\R)$ such that
\begin{equation}\label{ap:tail-assumption}
 \lim_{R\to\infty}\sup_{x\le -R}\bigl|H_{\mathrm{in}}(x) - F_-(x)\bigr| = 0,
 \qquad
 \lim_{R\to\infty}\sup_{x\ge R}\bigl|H_{\mathrm{in}}(x) - F_+(x)\bigr| = 0.
\end{equation}
Condition~\eqref{ap:tail-assumption} fixes the additive constants in $F_\pm$ and implies that $H_{\mathrm{in}}$ is bounded, hence $h\in\mathcal{U}$. The differences $H_{\mathrm{in}}'-F_\pm'$ need not be absolutely integrable on the respective half-lines. Among the main results, only Theorems~\ref{thm:phase-main}\textup{(3)} and~\ref{thm:vanishing}\textup{(4)} assume~\eqref{ap:tail-assumption}.

\paragraph{Shock profiles and auxiliary potentials.}
We denote the shock strength and Rankine--Hugoniot speed by
\begin{equation}\label{eq:shock-speed}
 \Delta = u_- - u_+ > 0,
 \qquad
 s = \frac{f(u_-) - f(u_+)}{\Delta}.
\end{equation}
Let $\mathcal{S}^1$ be the unique strictly decreasing solution of
\begin{equation}\label{eq:shock-profile}
 (\mathcal{S}^1)' = f(\mathcal{S}^1) - f(u_+) - s(\mathcal{S}^1 - u_+),
 \qquad
 \mathcal{S}^1(-\infty) = u_-,
 \quad
 \mathcal{S}^1(+\infty) = u_+,
\end{equation}
subject to the zero-mass normalization
\begin{equation}\label{eq:shock-normalization}
 \int_\R \bigl(\mathcal{S}^1(x) - r_{\mathrm{in}}(x)\bigr)\dd x = 0.
\end{equation}
Translating the profile to the right by $a$ adds $\Delta a$ to the integral in~\eqref{eq:shock-normalization} (see Section~\ref{subsec:shock-normalization}). The normalization~\eqref{eq:shock-normalization} thus fixes the origin of the profile without changing $u_{\mathrm{in}}$ or imposing any mass condition on $h$. We set
\begin{equation}\label{eq:shock-scaling}
 \mathcal{S}^\nu(z) = \mathcal{S}^1(z/\nu),
 \quad
 g^\nu(z) = \frac{\mathcal{S}^\nu(z) - u_+}{\Delta}
 \quad (\nu>0),
 \qquad
 \mathcal{S}^0 = r_{\mathrm{in}},
\end{equation}
and write $\mathcal{S}_a^\nu(x) := \mathcal{S}^\nu(x-a)$ for $a\in\R$ and $\nu\ge 0$. Then $\mathcal{S}_{st+a}^\nu$ is the traveling wave with constant relative shift $a$. For $\nu>0$, $\rho^\nu := -(g^\nu)'$ is a positive probability density with zero mean by~\eqref{eq:shock-kernel-moments}.

All potentials below grow at most linearly at infinity and are uniformly Lipschitz in space on finite time intervals. For $\nu=0$, we interpret the Hamilton--Jacobi equations in the viscosity sense. The potential $P^\nu$ of $u^\nu$ solves
\begin{equation}\label{eq:full-potential-definition}
 P_{\mathrm{in}}(x) = \int_0^x u_{\mathrm{in}}(y)\dd y
 = J_{\mathrm{in}}(x) + H_{\mathrm{in}}(x),
 \qquad
 P_t^\nu + f(P_x^\nu) = \nu P_{xx}^\nu,
 \quad
 P^\nu(0) = P_{\mathrm{in}}.
\end{equation}
For each end state, we introduce the initial data
\begin{equation}\label{eq:shock-initial-splitting}
 P_{\pm,\mathrm{in}}(x) = u_\pm x + H_{\mathrm{in}}(x),
 \qquad
 W_{\pm,\mathrm{in}}(x) = H_{\mathrm{in}}(x),
\end{equation}
and solve
\begin{equation}\label{eq:branch-potential-definition}
 (P_\pm^\nu)_t + f\bigl((P_\pm^\nu)_x\bigr) = \nu(P_\pm^\nu)_{xx},
 \qquad
 P_\pm^\nu(0,x) = P_{\pm,\mathrm{in}}(x).
\end{equation}
We denote the corrections to the two affine solutions and their difference by
\begin{equation}\label{eq:main-branch-corrections}
 W_\pm^\nu(t,x) = P_\pm^\nu(t,x) - u_\pm x + f(u_\pm)t,
 \qquad
 \Pi^\nu = W_-^\nu - W_+^\nu.
\end{equation}
Since both corrections start from $H_{\mathrm{in}}$, we have $\Pi^\nu(0,\cdot) \equiv 0$.

\subsection{Shock stability}\label{subsec:stability-statement}

For bounded $u_{\mathrm{in}}$ and $t>0$, define the best uniform approximation error over all translates by
\begin{equation*}
 E^\nu(t) := \inf_{b\in\R}\bigl\|u^\nu(t) - \mathcal{S}_b^\nu\bigr\|_\infty,
 \qquad \nu\ge 0.
\end{equation*}
For $h\in\mathcal{U}$ and sufficiently large $t$, let $X^\nu(t)$ be the unique $a\in\R$ satisfying
\begin{equation}\label{eq:position-rule}
 \int_\R (P_-^\nu - P_+^\nu)(t, a+z)\rho^\nu(z)\dd z = 0 \quad (\nu>0),
 \qquad
 P_-^0(t,a) = P_+^0(t,a) \quad (\nu=0).
\end{equation}
For $\nu=0$, $X^0(t)$ is the crossing point of the two potentials. For $\nu>0$, \eqref{eq:position-rule} means that the difference between $u^\nu$ and the weighted sum of the two auxiliary solutions has zero total mass (Remark~\ref{rem:mass-identity}). Any position giving a vanishing $L^\infty$ error is asymptotically equivalent to $X^\nu(t)$ by Theorem~\ref{thm:phase-main}\textup{(1)}.

\begin{theorem}[Characterization of shock stability and uniform estimates]\label{thm:shock}
Let $u_->u_+$ and $u_{\mathrm{in}}\in L^\infty(\R)$, and assume~\eqref{eq:flux-hypothesis}. We have the following results.
\begin{enumerate}
 \item \emph{Stability criterion.} For each fixed $\nu\ge 0$,
 \begin{equation*}
  h \in \mathcal{U}
  \quad\Longleftrightarrow\quad
  \liminf_{t\to\infty} E^\nu(t) = 0
  \quad\Longleftrightarrow\quad
  \lim_{t\to\infty} E^\nu(t) = 0.
 \end{equation*}

 \item \emph{A uniform lower bound.} For every bounded perturbation $h$,
 \begin{equation*}
  \inf_{\nu\ge 0}\inf_{t>0} E^\nu(t)
  \ge \limsup_{R\to\infty}\sup_{a\in\R}
  \left|\frac{1}{R}\int_a^{a+R} h(x)\dd x\right|.
 \end{equation*}
 In particular, if $h\notin\mathcal{U}$, then
 \begin{equation*}
  \inf_{\nu\ge 0}\inf_{t>0} E^\nu(t)>0.
 \end{equation*}

 \item \emph{Uniform stability estimates.} Suppose $h\in\mathcal{U}$. Then $\Omega$ and $\delta$ in~\eqref{eq:increment-modulus} and~\eqref{eq:decay-modulus} satisfy
 \begin{equation}\label{eq:shock-modulus-limits}
  \lim_{R\to\infty}\frac{\Omega(R)}{R} = 0,
  \qquad
  \lim_{t\to\infty}\delta(t) = 0.
 \end{equation}
 For each $\nu_*>0$ there are constants $C,c,T_0>0$, independent of $\nu$, such that~\eqref{eq:position-rule} uniquely determines $X^\nu(t)$ for $t\ge T_0$ and $0\le\nu\le\nu_*$, and the following estimates hold.
 \begin{enumerate}
  \item \emph{Viscous shocks.} For $0<\nu\le\nu_*$, $X^\nu\in C^1([T_0,\infty))$ and
  \begin{equation}\label{eq:shock-main-rate}
   \sup_{0<\nu\le\nu_*}
   \bigl\|u^\nu(t) - \mathcal{S}_{X^\nu(t)}^\nu\bigr\|_\infty
   \le C\bigl[\delta(t/4) + e^{-ct/\nu_*}\bigr],
   \qquad t\ge T_0.
  \end{equation}
  The relative shift and the shock speed satisfy
  \begin{equation}\label{eq:shock-phase-main}
   |X^\nu(t) - st| \le K_0\int_0^t \delta(r)\dd r = o(t),
   \qquad
   |(X^\nu)'(t) - s| \le C\delta(t),
   \qquad t\ge T_0,
  \end{equation}
  where the $o(t)$ bound is uniform for $0<\nu\le\nu_*$.

  \item \emph{Inviscid shock.} The entropy solution $u^0$ has a shock along the Lipschitz curve $X^0\colon [T_0,\infty)\to\R$, and
  \begin{equation}\label{eq:inviscid-shock-rate}
   \bigl\|u^0(t) - \mathcal{S}_{X^0(t)}^0\bigr\|_\infty \le \delta(t),
   \qquad
   |X^0(t) - st| \le K_0\int_0^t \delta(r)\dd r,
   \qquad t\ge T_0.
  \end{equation}
  Combining the two cases, we obtain
  \begin{equation}\label{eq:shock-main-convergence}
   \lim_{t\to\infty}\sup_{0\le\nu\le\nu_*}
   \bigl\|u^\nu(t) - \mathcal{S}_{X^\nu(t)}^\nu\bigr\|_\infty = 0,
   \qquad
   \lim_{t\to\infty}\sup_{0\le\nu\le\nu_*}
   \frac{|X^\nu(t) - st|}{t} = 0,
  \end{equation}
  and, for the viscous shock speeds, $\lim_{t\to\infty}\sup_{0<\nu\le\nu_*}|(X^\nu)'(t)-s|=0$.

  \item \emph{Bounded primitives.} Assume also~\eqref{eq:bounded-primitive}. For $0<\nu\le\nu_*$, $X^\nu$ admits a continuous extension to $[0,\infty)$ such that, for all $t>0$,
  \begin{equation}\label{eq:shock-bp-rate}
   \sup_{0<\nu\le\nu_*}\bigl\|u^\nu(t) - \mathcal{S}_{X^\nu(t)}^\nu\bigr\|_\infty
   \le Ct^{-1/2},
   \qquad
   \sup_{0<\nu\le\nu_*}|X^\nu(t) - st| \le \frac{2B}{\Delta}.
  \end{equation}
 \end{enumerate}
\end{enumerate}
The condition $h\in\mathcal{U}$ alone guarantees neither boundedness nor convergence of the relative shift $X^\nu(t)-st$.
\end{theorem}

\subsection{Convergence and growth of the relative shift}\label{subsec:shift-statement}

To test convergence of the relative shift, we can evaluate the potential difference along $x=st$ without first solving~\eqref{eq:position-rule} for $X^\nu(t)$. For $t\ge T_0$, with $\Pi^\nu$ as in~\eqref{eq:main-branch-corrections}, set
\begin{equation}\label{eq:phase-observable}
 \xi^\nu(t) = X^\nu(t) - st,
 \qquad
 \mathfrak{q}^\nu(t) = \Pi^\nu(t, st).
\end{equation}

When the relative shift has a finite limit, we write
\begin{equation}\label{eq:main-limit-phase-notation}
 X_\infty^\nu := \lim_{t\to\infty}\bigl(X^\nu(t) - st\bigr).
\end{equation}

\begin{theorem}[Convergence, sharp growth bounds, and oscillation of the relative shift]\label{thm:phase-main}
Let $u_->u_+$ and assume~\eqref{eq:uniform-zero-mean} and~\eqref{eq:flux-hypothesis}. Let $X^\nu(t)$ be given by~\eqref{eq:position-rule}.
\begin{enumerate}
 \item \emph{Asymptotic uniqueness.} Fix $\nu\ge 0$ and suppose that two positions $X_1^\nu, X_2^\nu$ satisfy
 \begin{equation*}
  \lim_{t\to\infty}\bigl\|u^\nu(t) - \mathcal{S}_{X_j^\nu(t)}^\nu\bigr\|_\infty = 0,
  \qquad j=1,2.
 \end{equation*}
 For $\nu=0$, $X_1^0(t) = X_2^0(t)$ for all sufficiently large $t$. For $\nu>0$, $|X_1^\nu(t) - X_2^\nu(t)|/\nu \to 0$ as $t\to\infty$. This convergence is uniform for $0<\nu\le\nu_*$ if both approximation errors tend to zero uniformly on that interval.

 \item \emph{Convergence criterion.} For each fixed $\nu\ge 0$, $\xi^\nu(t)$ has a finite limit as $t\to\infty$ if and only if $\mathfrak{q}^\nu(t)$ does. In this case,
 \begin{equation*}
  \begin{split}
   X_\infty^\nu
   &= -\frac{1}{\Delta}\lim_{t\to\infty}\mathfrak{q}^\nu(t)
    = -\frac{1}{\Delta}\lim_{t\to\infty}\Pi^\nu(t, st)\\
   &= \frac{1}{\Delta}\lim_{t\to\infty}
    \bigl[W_+^\nu(t, st) - W_-^\nu(t, st)\bigr],
  \end{split}
 \end{equation*}
 although the two corrections $W_\pm^\nu(t,st)$ need not converge separately. Likewise, $\xi^\nu$ is bounded for large $t$ if and only if $\mathfrak{q}^\nu$ is.

 \item \emph{Almost periodic tails.} Assume~\eqref{ap:tail-assumption}. For $\sigma\in\{-,+\}$ and $\nu\ge 0$, let $Z_\sigma^\nu$ solve
 \begin{equation}\label{eq:main-tail-potentials}
  \partial_t Z_\sigma^\nu + f\bigl(u_\sigma + \partial_x Z_\sigma^\nu\bigr) - f(u_\sigma)
  = \nu\partial_x^2 Z_\sigma^\nu,
  \qquad
  Z_\sigma^\nu(0,x) = F_\sigma(x),
 \end{equation}
 in the viscosity sense if $\nu=0$. For each $\nu\ge 0$, the limits
 \begin{equation*}
  c_\sigma^\nu := \lim_{t\to\infty} Z_\sigma^\nu(t, 0)
 \end{equation*}
 exist. As $t\to\infty$, $\|Z_\sigma^\nu(t,\cdot) - c_\sigma^\nu\|_\infty \to 0$ uniformly on every bounded viscosity interval $[0,\nu_*]$. The limiting shifts are given by
 \begin{equation}\label{eq:main-tail-phase-formula}
  X_\infty^\nu = \frac{c_+^\nu - c_-^\nu}{\Delta},
  \qquad
  X_\infty^0 = \frac{\inf_{x\in\R} F_+(x) - \inf_{x\in\R} F_-(x)}{\Delta},
 \end{equation}
 and for every $\nu_*>0$,
 \begin{equation}\label{eq:phase-main-uniform}
  \lim_{t\to\infty}\sup_{0\le\nu\le\nu_*}|\xi^\nu(t) - X_\infty^\nu| = 0,
 \end{equation}
 where the rate may depend on $F_\pm$ and on the decay of $H_{\mathrm{in}} - F_\pm$ at $\pm\infty$. For each fixed $\nu>0$,
 \begin{equation}\label{eq:fixed-profile-main}
  \lim_{t\to\infty}\bigl\|u^\nu(t) - \mathcal{S}_{st+X_\infty^\nu}^\nu\bigr\|_\infty = 0,
 \end{equation}
 with no assertion of uniform convergence in~\eqref{eq:fixed-profile-main} as $\nu\downarrow 0$. If $f(q)=q^2/2$ on $\R$ in both the original and the auxiliary equations, the Bohr mean $\mathcal{M}$ gives
 \begin{equation}\label{eq:main-burgers-phase-formula}
  X_\infty^\nu = \frac{2\nu}{\Delta}
  \log\frac{\mathcal{M}\!\left(e^{-F_-/(2\nu)}\right)}{\mathcal{M}\!\left(e^{-F_+/(2\nu)}\right)},
  \qquad \nu>0,
 \end{equation}
 where the additive constants in $F_\pm$ enter only through their difference.

 \item \emph{Sharp asymptotics.} Assume that for some $0<r<1$ and $C_\Omega>0$,
 \begin{equation}\label{eq:power-shift-hyp}
  \Omega(R) \le C_\Omega(1+R)^r,
  \qquad R\ge 0.
 \end{equation}
 Set $\gamma = r/(2-r)$ and define
 \begin{equation}\label{eq:incoming-mass}
  \begin{gathered}
   a_- = f'(u_-) - s > 0,
   \qquad
   a_+ = s - f'(u_+) > 0,\\
   \mathcal{I}_h(t) = \frac{1}{\Delta}\int_{-a_- t}^{a_+ t} h(y)\dd y
   = \frac{H_{\mathrm{in}}(a_+ t) - H_{\mathrm{in}}(-a_- t)}{\Delta}.
  \end{gathered}
 \end{equation}
 For every $\nu_*>0$ there exist $C>0$ and $T\ge T_0$ such that, for all $t\ge T$,
 \begin{equation}\label{eq:main-shift-expansion}
  \sup_{0\le\nu\le\nu_*}|\xi^\nu(t) - \mathcal{I}_h(t)| \le C t^\gamma,
  \qquad
  \sup_{0\le\nu\le\nu_*}|\xi^\nu(t)| \le C t^r.
 \end{equation}
 Here $C$ and $T$ may depend on $r$, $C_\Omega$, and $\nu_*$ but are independent of $\nu$.

 Both exponents are sharp for every admissible flux and pair of end states. Fix $0<r<1$ and $\eta>0$. For every sufficiently small $\varepsilon>0$, there are two perturbations with $\|h\|_\infty\le\varepsilon r<\eta$ and $\Omega(R)\le\varepsilon R^r$. Neither depends on $\nu$ or $\nu_*$. The following limits hold for every $\nu_*>0$.
 \begin{itemize}
  \item \emph{Growth of the shift.} For the first perturbation,
  \begin{equation*}
   \lim_{t\to\infty}\sup_{0\le\nu\le\nu_*}
   \left|t^{-r}\xi^\nu(t) + \frac{\varepsilon a_-^r}{\Delta}\right| = 0;
  \end{equation*}
  \item \emph{Size of the remainder.} For the second perturbation, $\mathcal{I}_h(t_n)=0$ at every $t_n=2^n$ ($n\ge 1$), and
  \begin{equation*}
   \lim_{n\to\infty}\sup_{0\le\nu\le\nu_*}
   \left|t_n^{-\gamma}\bigl(\xi^\nu(t_n) - \mathcal{I}_h(t_n)\bigr) - c_*\right| = 0,
  \end{equation*}
  where
  \begin{equation*}
   c_* = \frac{\varepsilon}{\Delta}\left(1 - \frac{r}{2}\right)
   \bigl(\varepsilon r f''(u_-)\bigr)^\gamma > 0.
  \end{equation*}
  In particular, $\xi^\nu(t_n) \ge (c_*/2)t_n^\gamma$ for all $n\ge N(\nu_*)$ and $0\le\nu\le\nu_*$.
 \end{itemize}

 \smallskip
 \noindent\emph{Bounded $L^p$ perturbations.} Let $1<p<\infty$ and set $r=1-1/p$. For every fixed $h\in L^\infty(\R)\cap L^p(\R)$ and every $\nu_*>0$, as $t\to\infty$ we have
 \begin{equation*}
  \sup_{0\le\nu\le\nu_*}|\xi^\nu(t) - \mathcal{I}_h(t)|
  = o\bigl(t^{(p-1)/(p+1)}\bigr),
  \qquad
  \sup_{0\le\nu\le\nu_*}|\xi^\nu(t)| = o\bigl(t^{1-1/p}\bigr).
 \end{equation*}
 The remainder estimate is optimal. Fix $1<p<\infty$ and $\eta>0$. For any $\omega\colon [1,\infty)\to(0,\infty)$ with $\lim_{t\to\infty}\omega(t)=0$, there exists $h\in C^\infty(\R)\cap L^p(\R)\cap L^\infty(\R)$ with $h\notin L^1(\R)$ such that
 \begin{equation*}
  \|h\|_{L^p} + \|h\|_\infty < \eta,
  \qquad
  h(x) = 0 \quad (x\ge 0),
  \qquad
  \lim_{x\to-\infty} h(x) = 0,
 \end{equation*}
 and, for every $\nu_*>0$,
 \begin{equation*}
  \limsup_{t\to\infty}\,\inf_{0\le\nu\le\nu_*}
  \frac{|\xi^\nu(t) - \mathcal{I}_h(t)|}{\omega(t)\,t^{(p-1)/(p+1)}} = +\infty.
 \end{equation*}
 More precisely, there is a sequence $\tau_n\to\infty$ with $\mathcal{I}_h(\tau_n)=0$ for all $n$ such that the infimum above tends to $+\infty$ along this sequence for every $\nu_*>0$. Both $h$ and $(\tau_n)$ may depend on $\omega$ but are independent of $\nu$ and $\nu_*$.

 \item \emph{Examples for Burgers' equation.} Let $f(q)=q^2/2$, $u_-=1$, and $u_+=-1$. Then $s=0$. In all four examples $h\in\mathcal{U}$.
 \begin{enumerate}
  \item \emph{Bounded oscillations.} For every $0<\varepsilon<1/4$, there are data with $\|H_{\mathrm{in}}\|_\infty = \varepsilon$ such that, for each fixed $\nu\ge 0$,
  \begin{equation*}
   X^\nu(t) = -\frac{\varepsilon}{2}\sin\log(1+t) + o(1)
   \qquad (t\to\infty).
  \end{equation*}
  Thus a bounded primitive need not yield a convergent shift.

  \item \emph{A perturbation on one side.} Given $0<\varepsilon<1/4$, there is a continuous odd Bohr almost periodic function $w$ with $\mathcal{M}(w)=0$ and $\|w\|_\infty<\varepsilon$ for which the initial data
  \begin{equation*}
   u_{\mathrm{in}}(x) = 1 + w(x) \quad (x<0),
   \qquad
   u_{\mathrm{in}}(x) = -1 \quad (x>0),
  \end{equation*}
  yield an unbounded primitive $H_{\mathrm{in}}$. There exists a sequence $t_n\to\infty$ such that, for each fixed $\nu\ge 0$, every position $\widetilde{X}^\nu$ satisfying
  \begin{equation*}
   \lim_{t\to\infty}\bigl\|u^\nu(t) - \mathcal{S}_{\widetilde{X}^\nu(t)}^\nu\bigr\|_\infty = 0
  \end{equation*}
  obeys $\widetilde{X}^\nu(t_n) > n/8$ for all sufficiently large $n$. We may choose $w$ smooth and quasiperiodic with two basic frequencies.

  \item \emph{The same perturbation on both sides.} Take $u_{\mathrm{in}} = \mathcal{S}^0 + w$ with the odd function $w$ from~\textup{(b)}. The primitive is still unbounded, yet for every $\nu_*>0$ we have $X^\nu(t) = 0$ for all $t\ge T_0$ and $0\le\nu\le\nu_*$, with $T_0$ independent of $\nu$ on this interval.

  \item \emph{Unbounded oscillations.} For every $1<p<\infty$ and $\eta>0$, there exists $h\notin L^1(\R)$ with
  \begin{equation*}
   h(x) = 0 \quad (x\ge 0),
   \qquad
   \lim_{x\to-\infty} h(x) = 0,
   \qquad
   \|h\|_{L^p} + \|h\|_\infty < \eta,
  \end{equation*}
  such that, for each fixed $\nu\ge 0$, every position $\widetilde{X}^\nu$ satisfying the approximation condition in~\textup{(b)} obeys
  \begin{equation*}
   \liminf_{t\to\infty}\widetilde{X}^\nu(t) = -\infty,
   \qquad
   \limsup_{t\to\infty}\widetilde{X}^\nu(t) = +\infty.
  \end{equation*}
 \end{enumerate}
\end{enumerate}
\end{theorem}

\subsection{Vanishing viscosity}\label{subsec:vanishing-statement}

We compare the viscous and inviscid solutions on finite time intervals. When $H_{\mathrm{in}}$ has almost periodic tails, we also compare their limiting shifts.

\begin{theorem}[Vanishing-viscosity limits]\label{thm:vanishing}
Assume~\eqref{eq:uniform-zero-mean} and~\eqref{eq:flux-hypothesis}. Take the same initial datum $u_{\mathrm{in}}$ for all $\nu\ge0$. Fix $\nu_*>0$ and let $T_0$ and $X^\nu$ be as in Theorem~\ref{thm:shock}.
\begin{enumerate}
 \item \emph{Potentials.} For every $T>0$ and $\nu>0$,
 \begin{equation}\label{eq:potential-vanishing-main}
  \sup_{0\le t\le T}\bigl\|P^\nu(t) - P^0(t)\bigr\|_\infty
  \le 2M\sqrt{\frac{\nu T}{\pi}}.
 \end{equation}
 The same bound holds for $P_\pm^\nu-P_\pm^0$ with $M_J$ in place of $M$.

 \item \emph{Solutions.} For every $T>0$, every bounded interval $J_0\subset\R$, and every $1\le p<\infty$,
 \begin{equation}\label{eq:solution-vanishing-main}
  \lim_{\nu\downarrow 0}\sup_{0\le t\le T}
  \bigl\|u^\nu(t) - u^0(t)\bigr\|_{L^p(J_0)} = 0.
 \end{equation}

 \item \emph{Shock positions and profiles.} For every $T>T_0$ and $0<\nu\le\nu_*$,
 \begin{align}
  \sup_{T_0\le t\le T}|X^\nu(t) - X^0(t)| &\le C\bigl(\nu + \sqrt{\nu T}\bigr),\label{eq:phase-vanishing-main}\\
  \sup_{T_0\le t\le T}\bigl\|\mathcal{S}_{X^\nu(t)}^\nu - \mathcal{S}_{X^0(t)}^0\bigr\|_{L^1(\R)}
  &\le C\bigl(\nu + \sqrt{\nu T}\bigr).\label{eq:profile-vanishing-main}
 \end{align}
 Hence $X^\nu\to X^0$ uniformly on $[T_0,T]$ and, for every $1\le p<\infty$,
 \begin{equation*}
  \lim_{\nu\downarrow 0}\sup_{T_0\le t\le T}
  \bigl\|\mathcal{S}_{X^\nu(t)}^\nu - \mathcal{S}_{X^0(t)}^0\bigr\|_{L^p(\R)} = 0.
 \end{equation*}

 \item \emph{Limiting shifts.} Under~\eqref{ap:tail-assumption}, the limits in~\eqref{eq:main-limit-phase-notation} exist for all $\nu\ge0$, are finite, and satisfy
 \begin{equation}\label{ap:phase-zero-limit}
  \lim_{\nu\downarrow 0} X_\infty^\nu = X_\infty^0,
  \qquad
  X_\infty^0 = \frac{\inf_{x\in\R} F_+(x) - \inf_{x\in\R} F_-(x)}{\Delta}.
 \end{equation}
 For every $1\le p<\infty$, the profiles centered at these shifts satisfy
 \begin{equation}\label{eq:fixed-phase-profile-vanishing-main}
  \lim_{\nu\downarrow 0}
  \bigl\|\mathcal{S}_{X_\infty^\nu}^\nu - \mathcal{S}_{X_\infty^0}^0\bigr\|_{L^p(\R)} = 0.
 \end{equation}
\end{enumerate}
\end{theorem}

The restriction $p<\infty$ in \textup{(3)} and \textup{(4)} is essential. Every continuous function has $L^\infty$ distance at least $\Delta/2$ from a step of height $\Delta$. The moving profiles $\mathcal{S}_{X^\nu(t)}^\nu$ need not solve~\eqref{eq:main-pde}. For $\nu>0$, the residual is $(s-(X^\nu)'(t))(\mathcal{S}^\nu)'(x-X^\nu(t))$. For $\nu=0$, the Rankine--Hugoniot condition requires speed $s$.

Under~\eqref{ap:tail-assumption}, the relative shift converges uniformly in $\nu$. Hence the convergence in \textup{(2)} and \textup{(3)} is uniform on $[0,\infty)$ and $[T_0,\infty)$, respectively (Corollary~\ref{cor:uniform-time}).

\paragraph{Outline of the paper.}
Section~\ref{sec:stability} proves the stability criterion and the uniform estimates in Theorem~\ref{thm:shock}. Section~\ref{sec:vanishing} proves Theorem~\ref{thm:vanishing}\textup{(1)--(3)} and studies the large-time behavior of almost periodic potentials. Section~\ref{sec:phase} gives the criteria for convergence of the shift, proves the sharp growth estimates, and constructs the counterexamples. This completes the proofs of Theorems~\ref{thm:phase-main} and~\ref{thm:vanishing}\textup{(4)}.

\section{Shock stability and uniform estimates}\label{sec:stability}\label{sec:shock}

To prove necessity in Theorem~\ref{thm:shock}, we test the conservation law against smoothed characteristic functions of intervals. The resulting bound on the change in mass is independent of the interval. The main difficulty in proving sufficiency lies inside the viscous shock layer. On the scale $O(\nu)$, an $O(\nu)$ error in the potential can produce an $O(1)$ error in its spatial derivative.

\subsection{Necessity of the uniform zero-mean condition}\label{subsec:necessity}

We adapt Lax's proof of the preservation of the mean~\cite[Theorem~6.1]{Lax1957} to include diffusion. By working on finite intervals we avoid assuming that the initial data have a mean.

\begin{proof}[Proof of necessity in Theorem~\ref{thm:shock}]
Fix $\nu\ge0$ and $t>0$. Write $\|\cdot\|_1$ for the $L^1(\R)$ norm. We take the representative of $u^\nu$ that is continuous in time with values in $L^1_{\mathrm{loc}}(\R)$ and has initial trace $u_{\mathrm{in}}$. For $\nu=0$ this continuity follows from Kru\v{z}kov's entropy theory~\cite{Kruzhkov1970} (see also~\cite[Definition~2.1 and Theorem~3.3]{EJ2014} with zero diffusion). For $\nu>0$ it follows from the local $L^1$ continuity of the heat semigroup and Duhamel's formula. By comparison, $u^\nu$ takes values in $I$, so $\|u^\nu(t)\|_\infty\le M$. Set $K_f=\max_{v\in I}|f(v)|$.

Choose $\eta\in C_c^\infty((-1,1))$ nonnegative with $\int_\R \eta = 1$. For $a\in\R$ and $R>0$, put $Q = [a, a+R]$ and $\chi = \ind_Q * \eta$. The identity $\chi'(x) = \eta(x-a) - \eta(x-a-R)$ and the bound $\|\ind_Q(\cdot - z) - \ind_Q\|_1 \le 2|z|$ give
\begin{equation*}
 \|\chi'\|_1 \le 2,
 \qquad
 \|\chi''\|_1 \le 2\|\eta'\|_1,
 \qquad
 \|\chi - \ind_Q\|_1 \le 2\int_\R |z|\eta(z)\dd z \le 2.
\end{equation*}
Testing~\eqref{eq:main-pde} in space against $\chi$ and integrating in time, we obtain
\begin{equation*}
 \int_\R \bigl(u^\nu(t,x) - u_{\mathrm{in}}(x)\bigr)\chi(x)\dd x
 = \int_0^t \int_\R
 \bigl[f(u^\nu(\tau,x))\chi'(x) + \nu u^\nu(\tau,x)\chi''(x)\bigr]\dd x\dd\tau,
\end{equation*}
where the pairing with $\chi$ has a bounded distributional derivative in time, and the initial trace determines the constant of integration. Replacing $\chi$ by $\ind_Q$ on the left changes the integral by at most $4M$. Thus
\begin{equation*}
 \left|\int_Q \bigl(u^\nu(t,x) - u_{\mathrm{in}}(x)\bigr)\dd x\right|
 \le 4M + 2t\bigl(K_f + \nu M\|\eta'\|_1\bigr) =: C_{\nu,t},
\end{equation*}
uniformly in $a\in\R$ and $R>0$.

Fix $b\in\R$. Apply the triangle inequality with $\mathcal{S}_b^0$ and use the scaling~\eqref{eq:shock-scaling} to obtain
\begin{equation*}
 \|\mathcal{S}_b^\nu - r_{\mathrm{in}}\|_1
 \le \nu\|\mathcal{S}^1 - r_{\mathrm{in}}\|_1 + \Delta|b| < \infty,
\end{equation*}
where the first term is finite because $\mathcal{S}^1$ approaches its end states exponentially (Section~\ref{subsec:shock-normalization}). The second is the $L^1$ distance from $r_{\mathrm{in}}$ to its translate $\mathcal{S}_b^0$. Adding and subtracting $u^\nu(t)$ and $\mathcal{S}_b^\nu$ in the integral of the difference between $u_{\mathrm{in}}$ and $r_{\mathrm{in}}$, we obtain
\begin{equation*}
 \sup_{a\in\R}\left|\frac{1}{R}\int_a^{a+R} h(x)\dd x\right|
 \le \|u^\nu(t) - \mathcal{S}_b^\nu\|_\infty
 + \frac{C_{\nu,t} + \|\mathcal{S}_b^\nu - r_{\mathrm{in}}\|_1}{R}.
\end{equation*}
Take the upper limit as $R\to\infty$ with $t,\nu,b$ fixed, then the infimum over $b\in\R$. This proves the uniform lower bound in Theorem~\ref{thm:shock}. In particular, if $\liminf_{t\to\infty} E^\nu(t) = 0$ for a single $\nu\ge 0$, the averages of $h$ tend to zero uniformly in $a$, so $h\in\mathcal{U}$.
\end{proof}

\subsection{Decomposition of the potential and convergence of the auxiliary solutions}\label{sec:prelim}\label{subsec:shock-normalization}

Assume $h\in\mathcal{U}$ for the rest of this section. We first show that the spatial derivatives of the auxiliary potentials, initially $u_- + h$ and $u_+ + h$, converge uniformly to $u_-$ and $u_+$, respectively. Since $u_->u_+$, the derivatives remain uniformly separated for all sufficiently large times.

\subsubsection{Uniform averages}

\begin{lemma}[Uniform averages and increments of the primitive]\label{lem:uzm-modulus}
Let $h\in L^\infty(\R)$ and define $m$, $\Omega$, and $\delta$ by~\eqref{eq:perturbation-primitive}, \eqref{eq:increment-modulus}, and~\eqref{eq:decay-modulus}, respectively. The following assertions hold.
\begin{enumerate}
 \item The modulus of continuity $\Omega$ is nondecreasing on $[0,\infty)$ with $\Omega(0)=0$ and $0\le\Omega(R)\le mR$.
 \item Condition~\eqref{eq:uniform-zero-mean} holds if and only if $\lim_{R\to\infty}\Omega(R)/R = 0$.
 \item The class $\mathcal{U}$ is a closed linear subspace of $L^\infty(\R)$.
 \item If $h\in\mathcal{U}$, then $\delta$ is continuous and nonincreasing on $(0,\infty)$ and satisfies
 \begin{equation*}
  \lim_{t\to\infty}\delta(t) = 0,
  \qquad
  \lim_{t\to\infty}\frac{1}{t}\int_0^t \delta(r)\dd r = 0.
 \end{equation*}
\end{enumerate}
\end{lemma}

\begin{proof}
Set $B_h(r) = \sup_{x\in\R}\bigl|\int_x^{x+r} h(y)\dd y\bigr|$ for $r\ge 0$. Then $\Omega(R) = \sup_{0\le r\le R} B_h(r)$ and $B_h(r)\le mr$, proving~\textup{(1)}. Suppose $B_h(r)/r\to 0$. Given $\varepsilon>0$, choose $R_\varepsilon>0$ so that $B_h(r)\le\varepsilon r$ for all $r\ge R_\varepsilon$. Splitting the supremum at this point gives
\begin{equation*}
 \Omega(R) \le \max\{mR_\varepsilon, \varepsilon R\},
 \qquad R\ge R_\varepsilon.
\end{equation*}
Dividing by $R$ and letting first $R\to\infty$ and then $\varepsilon\downarrow 0$ gives $\Omega(R)/R\to 0$. The converse follows from $B_h(R)\le\Omega(R)$, proving~\textup{(2)}. By linearity of integration, $\mathcal{U}$ is a linear subspace of $L^\infty(\R)$. If $h_n\in\mathcal{U}$ converges to $h$ in $L^\infty(\R)$, the averages of $h_n$ and $h$ on any interval differ by at most $\|h_n - h\|_\infty$. This proves~\textup{(3)}.

By~\eqref{eq:decay-modulus}, $\delta$ is nonincreasing. For $q>0$, $q\mapsto\delta(1/q)$ is the infimum of the constant $m$ and the affine functions $\Omega(R)/R + Rq/(2\kappa_0)$, $R>0$. It is finite and concave on $(0,\infty)$, hence continuous, as is $\delta$. If $h\in\mathcal{U}$, the estimate following~\eqref{eq:decay-modulus} gives $\delta(t)\to 0$. Given $\varepsilon>0$, choose $T_\varepsilon>0$ so that $\delta(r)\le\varepsilon$ for $r\ge T_\varepsilon$. Then
\begin{equation*}
 \frac{1}{t}\int_0^t \delta(r)\dd r
 \le \frac{mT_\varepsilon}{t} + \varepsilon,
 \qquad t\ge T_\varepsilon.
\end{equation*}
Letting $t\to\infty$ and then $\varepsilon\downarrow 0$ completes the proof of~\textup{(4)}.
\end{proof}

\begin{lemma}[Examples of admissible perturbations]\label{lem:uzm-classes}
The class $\mathcal{U}$ contains all bounded functions with bounded primitives, all Bohr almost periodic functions of zero mean, and all bounded functions vanishing as $x\to\pm\infty$. More generally, if $w_-, w_+ \in \mathcal{U}$ and
\begin{equation*}
 h(x) = w_-(x) + e_-(x) \quad (x<0),
 \qquad
 h(x) = w_+(x) + e_+(x) \quad (x>0),
\end{equation*}
where $e_-,e_+\in L^\infty$ are either integrable on $(-\infty,0)$ and $(0,\infty)$, respectively, or satisfy $e_-(x)\to 0$ as $x\to-\infty$ and $e_+(x)\to 0$ as $x\to+\infty$, then $h\in\mathcal{U}$.
\end{lemma}

\begin{proof}
A bounded primitive gives $\Omega(R)\le\osc H_{\mathrm{in}}$. For Bohr almost periodic functions of zero mean, use the uniform convergence of the averages in Section~\ref{subsec:phase-assumptions}. In the general case, given $\varepsilon>0$, the absolute value of the integral of $w_\pm$ over any interval of length $r$ is at most $C_\varepsilon + \varepsilon r$. The same bound holds for $e_\pm$ on their respective half-lines, by integrability or by separating a bounded interval from the tail. Splitting intervals at the origin now gives $h\in\mathcal{U}$. Taking $w_\pm=0$ covers bounded functions vanishing at $\pm\infty$.
\end{proof}

The condition $\int_0^x h(y)\dd y = o(|x|)$ as $|x|\to\infty$ is weaker than~\eqref{eq:uniform-zero-mean}. On each of the disjoint intervals $[2^{n^2}, 2^{n^2}+2n]$ in $(0,\infty)$, set $h=1$ on the first half and $h=-1$ on the second. Put $h=0$ elsewhere. The primitive returns to zero at the end of each interval and satisfies $\int_0^x h(y)\dd y = o(|x|)$. Yet the average is $1$ on intervals of arbitrarily large length, so $h\notin\mathcal{U}$.

\subsubsection{Potential comparison and one-sided estimates}

To control increments of the potentials, we shall use comparison for functions of at most linear growth. Write $\Gamma_\tau(y)=(4\pi\tau)^{-1/2}e^{-y^2/(4\tau)}$ for the one-dimensional heat kernel at time $\tau>0$ and $*$ for spatial convolution. The Legendre transform of the extended flux $f$ is
\begin{equation}\label{eq:legendre-definition}
 \mathcal{L}(q) = \sup_{p\in\R}\{pq - f(p)\},
 \qquad q\in\R.
\end{equation}
By~\eqref{eq:extended-flux}, $f'$ is strictly increasing and $f'(\pm\infty)=\pm\infty$. Hence $p(q) = (f')^{-1}(q)$ is the unique maximizer in~\eqref{eq:legendre-definition}. The inverse function theorem gives
\begin{equation*}
 \mathcal{L}(q) = q\,p(q) - f(p(q)),
 \qquad
 \mathcal{L}'(q) = p(q),
 \qquad
 \frac{1}{K_0} \le \mathcal{L}''(q) = \frac{1}{f''(p(q))} \le \frac{1}{\kappa_0}.
\end{equation*}
In particular, $\mathcal{L}\in C^2(\R)$ is uniformly convex and quadratically coercive.

\begin{lemma}[Comparison of potentials]\label{lem:potential}
Let $F_0, \widetilde{F}_0$ be globally Lipschitz, with derivatives in a fixed bounded interval almost everywhere. Let $F^\nu, \widetilde{F}^\nu$ ($\nu\ge 0$) solve
\begin{equation}\label{eq:hj-basic}
 F_t^\nu + f(F_x^\nu) = \nu F_{xx}^\nu,
 \qquad F^\nu(0,x) = F_0(x),
\end{equation}
and the same equation with initial datum $\widetilde{F}_0$, respectively. We consider solutions of at most linear growth in $x$ that are uniformly Lipschitz in space on finite time intervals. If $F_0 \le \widetilde{F}_0$, then $F^\nu \le \widetilde{F}^\nu$, even if $F_0 - \widetilde{F}_0$ is unbounded. This implication also holds if $F^\nu$ and $\widetilde{F}^\nu$ are, respectively, a viscosity subsolution and a viscosity supersolution in the same class. For two solutions with $F_0 - \widetilde{F}_0$ bounded, we have
\begin{equation}\label{eq:potential-comparison}
 \inf(F_0 - \widetilde{F}_0)
 \le F^\nu(t,x) - \widetilde{F}^\nu(t,x)
 \le \sup(F_0 - \widetilde{F}_0).
\end{equation}
The derivatives $F_x^\nu$ and $\widetilde{F}_x^\nu$ solve~\eqref{eq:main-pde} with initial data $F_0'$ and $\widetilde{F}_0'$, respectively. For $\nu=0$ these are the Kru\v{z}kov entropy solutions.
\end{lemma}

\begin{proof}
We use the comparison theorem of Da Lio and Ley~\cite[Theorem~3.1]{DL2011} with $p=p'=2$, diffusion coefficient $\sqrt{\nu}$, zero drift and $s(x,t)\equiv 1$ in their notation. The theorem allows $O(1+|x|^2)$ growth on finite time intervals. By~\eqref{eq:extended-flux}, the Hamiltonian $f$ depends only on the gradient and is convex with at most quadratic growth. Thus comparison holds for ordered initial traces and every $\nu\ge 0$. Adding constants gives~\eqref{eq:potential-comparison}.

For $\nu=0$, the conditions $f''>0$ and $f'(\pm\infty)=\pm\infty$ allow us to use the Hopf--Lax formula and the correspondence in Colombo and Perrollaz~\cite[(1.2), (2.1)--(2.2)]{CP2025}. We obtain
\begin{equation*}
 F^0(t,x) = \min_{y\in\R}\left\{F_0(y) + t\mathcal{L}\!\left(\frac{x-y}{t}\right)\right\},
\end{equation*}
where $F_x^0$ is the Kru\v{z}kov entropy solution with datum $F_0'$. For unbounded $F_0$, approximate $F_0'$ in $L^1_{\mathrm{loc}}(\R)$ by smooth compactly supported functions $g_n$ with $\|g_n\|_\infty \le \|F_0'\|_\infty$. The primitives $F_0(0)+\int_0^x g_n(y)\dd y$ are bounded and Lipschitz, so the theorem of Karlsen and Risebro~\cite[Theorem~1.1]{KR2002} applies. Quadratic coercivity of $\mathcal{L}$ and the common Lipschitz bound confine all minimizers to $|x-y|\le Ct$ uniformly in $n$. Thus the potentials converge locally uniformly to $F^0$. Local $L^1$ contraction and finite speed of propagation~\cite{Kruzhkov1970} give convergence of the entropy solutions at each time. For each approximant, continuity in $\mathcal{D}'(\R)$ extends the spatial derivative identity to every $t>0$. Passing to the limit at each such $t$ gives
\begin{equation*}
 \int_\R F^0(t,x)\varphi'(x)\dd x = -\int_\R u^0(t,x)\varphi(x)\dd x,
 \qquad \varphi\in C_c^\infty(\R),
\end{equation*}
where $u^0$ is the entropy solution with datum $F_0'$. Thus $F_x^0(t,\cdot)=u^0(t,\cdot)$ almost everywhere for every $t>0$.

For $\nu>0$, let $v^\nu$ be the bounded viscous solution with initial datum $F_0'$, and define
\begin{equation*}
 F^\nu(t) = \Gamma_{\nu t} * F_0
 - \int_0^t \Gamma_{\nu(t-r)} * f(v^\nu(r))\dd r.
\end{equation*}
The function $(\tau,y)\mapsto v^\nu(\nu\tau,\nu y)$ solves~\eqref{eq:main-pde} with unit viscosity. Returning to the original variables in the Duhamel formula of Gallay and Scheel~\cite[(A.3)]{GS2024} and differentiating under the integral sign, as justified by $\|\partial_y\Gamma_\tau\|_1 = (\pi\tau)^{-1/2}$, we obtain $F_x^\nu = v^\nu$. Put $L_0 = \|F_0'\|_\infty$. The maximum principle gives $\|v^\nu(t)\|_\infty \le L_0$. This bound and the first absolute moment of $\Gamma_{\nu t}$ yield
\begin{equation}\label{eq:potential-initial}
 \|F^\nu(t) - F_0\|_\infty
 \le 2L_0\sqrt{\frac{\nu t}{\pi}} + t\max_{|p|\le L_0}|f(p)|.
\end{equation}
In particular, Lemma~\ref{lem:potential} applied to~\eqref{eq:full-potential-definition} gives $P_x^\nu = u^\nu$ (almost everywhere for $\nu=0$).
\end{proof}

\begin{lemma}[Oleinik's one-sided estimate]\label{lem:oleinik}
Solutions of~\eqref{eq:main-pde} with bounded initial data satisfy
\begin{equation}\label{eq:oleinik}
 \partial_x u^\nu(t,\cdot) \le \frac{1}{\kappa_0 t},
 \qquad t>0,\quad \nu\ge 0,
\end{equation}
in the sense of distributions for $\nu=0$. If the initial datum and the solution both take values in $I$, we may replace $\kappa_0$ by $\kappa$.
\end{lemma}

\begin{proof}
For $\nu=0$ this is Oleinik's estimate~\cite{Oleinik1957}. Monotonicity of the Hopf--Lax minimizers~\cite[\S~3.4]{Evans} gives $f'(u^0(t,x_2)) - f'(u^0(t,x_1)) \le (x_2 - x_1)/t$ at any two points $x_1 < x_2$ of differentiability of the potential. The mean value theorem uses only the lower bound on $f''$ between the two states. For $\nu>0$ the estimate follows by scaling from Gallay and Scheel~\cite[(2.2) and Appendix~A.1]{GS2024}. Their maximum principle argument differentiates the equation once at positive times and applies to our $C^4$ flux.
\end{proof}

\begin{lemma}[A Glaeser-type inequality for semiconcave functions]\label{lem:triangle}
Let $Z$ be a bounded, locally absolutely continuous function on $\R$. Set $q = Z'$ almost everywhere and suppose that $q'\le L$ in the sense of distributions for some $L>0$. Then
\begin{equation}\label{eq:triangle}
 \|q\|_\infty^2 \le 2L\,\osc Z.
\end{equation}
\end{lemma}

\begin{proof}
Since $Z''\le L$ in distributions, $x\mapsto Z(x) - Lx^2/2$ is concave. At almost every $x\in\R$, $q(x)$ is therefore a supergradient of the nonnegative semiconcave function $Z - \inf Z$. By Capuzzo Dolcetta~\cite[Proposition~2.1, (2.1)]{Capuzzo}, $|q(x)|^2 \le 2L\bigl(Z(x) - \inf Z\bigr) \le 2L\,\osc Z$.
\end{proof}

\begin{lemma}[Decay toward a constant state]\label{lem:constant-decay}
Let $a\in\R$, and let $W_0$ be a globally Lipschitz function satisfying
\begin{equation*}
 |W_0(x+z) - W_0(x)| \le \Omega(|z|),
 \qquad \|W_0'\|_\infty \le m.
\end{equation*}
Let $W^\nu$ ($\nu\ge 0$) solve
\begin{equation}\label{eq:constant-potential}
 W_t^\nu + f(a + W_x^\nu) - f(a) = \nu W_{xx}^\nu,
 \qquad W^\nu(0) = W_0,
\end{equation}
and set $v^\nu = a + W_x^\nu$. Then, for all $\nu\ge 0$ and $t>0$,
\begin{equation}\label{eq:constant-decay}
 |W^\nu(t, x+z) - W^\nu(t,x)| \le \Omega(|z|),
 \qquad
 \|v^\nu(t) - a\|_\infty \le \delta(t).
\end{equation}
For any bounded globally Lipschitz $W_0$, even without the bounds in terms of $\Omega$ and $m$, we have
\begin{equation}\label{eq:constant-bp-decay}
 \inf W_0 \le W^\nu(t,x) \le \sup W_0,
 \qquad
 \|W_x^\nu(t)\|_\infty \le \sqrt{\frac{2\,\osc W_0}{\kappa_0 t}}.
\end{equation}
\end{lemma}

\begin{proof}
Equation~\eqref{eq:constant-potential} is invariant under spatial translations and addition of constants. Compare $W^\nu(t, x+z)$ with $W^\nu(t,x)\pm\Omega(|z|)$ by Lemma~\ref{lem:potential} to obtain the increment bound. The maximum principle gives $\|v^\nu(t) - a\|_\infty \le m$.

Fix $t>0$ and put $q = W_x^\nu(t)$. By Lemma~\ref{lem:oleinik}, $x\mapsto q(x) - x/(\kappa_0 t)$ has a nonincreasing representative. Thus at every Lebesgue point $x$ of $q$ and for each $R>0$ we have $q(y) \ge q(x) - (x-y)/(\kappa_0 t)$ for almost every $y\in[x-R,x]$. Integrating over $[x-R,x]$ and using the increment bound gives
\begin{equation*}
 q(x) \le \frac{\Omega(R)}{R} + \frac{R}{2\kappa_0 t}.
\end{equation*}
Integration on $[x, x+R]$ gives the corresponding lower bound. Taking the infimum over $R>0$ and using $\|q\|_\infty\le m$ proves~\eqref{eq:constant-decay}. For bounded $W_0$, comparison with constants gives the bounds on the potential, and Lemma~\ref{lem:triangle} gives the derivative estimate in~\eqref{eq:constant-bp-decay}.
\end{proof}

\subsubsection{Profile normalization and separation of the slopes of the two potentials}

By classical traveling-wave theory~\cite[\S~2, (2.3)--(2.4)]{GS2024}, equation~\eqref{eq:shock-profile} has a strictly decreasing solution $\widetilde{\mathcal{S}}^{\,1}$, unique up to translation. It approaches $u_\pm$ exponentially as $z\to\pm\infty$. In particular,
\begin{equation*}
 M_{\mathrm{sh}} := \int_\R \bigl(\widetilde{\mathcal{S}}^{\,1}(z) - r_{\mathrm{in}}(z)\bigr)\dd z
 \quad\text{is finite},
 \qquad
 \int_\R |(\widetilde{\mathcal{S}}^{\,1})'(z)|\dd z = \Delta.
\end{equation*}
For any $a\in\R$, Fubini's theorem gives
\begin{equation*}
 \int_\R \bigl(\widetilde{\mathcal{S}}^{\,1}(z-a) - r_{\mathrm{in}}(z)\bigr)\dd z
 = M_{\mathrm{sh}} - \int_0^a \int_\R (\widetilde{\mathcal{S}}^{\,1})'(z-r)\dd z\dd r
 = M_{\mathrm{sh}} + \Delta a.
\end{equation*}
Thus $a_* = -M_{\mathrm{sh}}/\Delta$ is the unique normalizing shift, and $\mathcal{S}^1(z) := \widetilde{\mathcal{S}}^{\,1}(z - a_*)$ satisfies~\eqref{eq:shock-normalization}.

Write $g = g^1$. For $\nu>0$, \eqref{eq:shock-scaling} gives $g^\nu(z) = g(z/\nu)$ and $\rho^\nu(z) = -g'(z/\nu)/\nu$. With $C_g = \int_\R |z|(-g'(z))\dd z < \infty$, we have $\rho^\nu > 0$ and
\begin{equation}\label{eq:shock-kernel-moments}
 \int_\R \rho^\nu(z)\dd z = 1,
 \qquad
 \int_\R z\rho^\nu(z)\dd z = 0,
 \qquad
 \int_\R |z|\rho^\nu(z)\dd z = C_g\nu.
\end{equation}
By~\eqref{eq:shock-normalization} and integration by parts on each half-line,
\begin{equation*}
 \int_\R z\rho^\nu(z)\dd z
 = \frac{1}{\Delta}\int_\R \bigl(\mathcal{S}^\nu(z) - r_{\mathrm{in}}(z)\bigr)\dd z
 = \frac{\nu}{\Delta}\int_\R \bigl(\mathcal{S}^1(y) - r_{\mathrm{in}}(y)\bigr)\dd y = 0,
\end{equation*}
where the boundary terms vanish by exponential decay at $\pm\infty$ and at the origin because $z=0$. The profile equation~\eqref{eq:shock-profile} and the strict Lax inequalities $f'(u_+) < s < f'(u_-)$ give constants $\beta_s > 0$ and $C_s > 0$ such that
\begin{equation}\label{eq:shock-profile-tails}
 \begin{split}
  |1 - g(z)| + |g'(z)| + |g''(z)| &\le C_s e^{\beta_s z}, \qquad z\le 0,\\
  |g(z)| + |g'(z)| + |g''(z)| &\le C_s e^{-\beta_s z}, \qquad z\ge 0.
 \end{split}
\end{equation}

\begin{lemma}[Decomposition of the initial potential]\label{lem:shock-initial-split}
The initial potentials $P_{\mathrm{in}}$ and $P_{\pm,\mathrm{in}}$ defined in~\eqref{eq:full-potential-definition} and~\eqref{eq:shock-initial-splitting} are globally Lipschitz and satisfy
\begin{equation}\label{eq:shock-splitting-properties}
 P_{\mathrm{in}} = \min\{P_{-,\mathrm{in}}, P_{+,\mathrm{in}}\},
 \qquad
 P_{\pm,\mathrm{in}}' = u_\pm + h \in J
 \quad\text{almost everywhere}.
\end{equation}
In particular, $P_{-,\mathrm{in}} = P_{\mathrm{in}}$ on $(-\infty,0]$ and $P_{+,\mathrm{in}} = P_{\mathrm{in}}$ on $[0,\infty)$.
\end{lemma}

\begin{proof}
Since $u_- > u_+$, we have $J_{\mathrm{in}}(x) = \min\{u_- x, u_+ x\}$. Adding $H_{\mathrm{in}}$ gives the first identity in~\eqref{eq:shock-splitting-properties}. The derivatives lie in $J$ since $H_{\mathrm{in}}' = h$ and $\|h\|_\infty = m$.
\end{proof}

For the potentials in~\eqref{eq:branch-potential-definition}, set $v_\pm^\nu = \partial_x P_\pm^\nu$. By Lemma~\ref{lem:potential}, $v_\pm^\nu$ solve~\eqref{eq:main-pde} with initial data $u_\pm + h$. The corrections $W_\pm^\nu$ in~\eqref{eq:main-branch-corrections} may be unbounded, but their increments satisfy~\eqref{eq:constant-decay}. We write
\begin{equation}\label{eq:shock-branch-notation}
 \begin{split}
  a^\nu(t) &= \|v_-^\nu(t) - u_-\|_\infty + \|v_+^\nu(t) - u_+\|_\infty,\\
  D^\nu &= v_-^\nu - v_+^\nu,
  \qquad \Pi^\nu = W_-^\nu - W_+^\nu,\\
  F^\nu &= P_-^\nu - P_+^\nu = \Delta(x - st) + \Pi^\nu,
  \qquad \mathfrak{F}^\nu = f(v_-^\nu) - f(v_+^\nu),
 \end{split}
\end{equation}
and define $J_\delta(t) = K_0\Delta\int_0^t \delta(r)\dd r$.

\begin{lemma}[Convergence of $v_\pm^\nu$ to $u_\pm$ and a bound on the potential difference]\label{lem:shock-branch-decay}
For all $\nu\ge 0$ and $t>0$,
\begin{equation}\label{eq:shock-branch-decay}
 \|v_\pm^\nu(t) - u_\pm\|_\infty \le \delta(t),
 \qquad
 \|\Pi^\nu(t)\|_\infty \le J_\delta(t) = o(t).
\end{equation}
In particular, $a^\nu(t) \le 2\delta(t)$. There is a time $T_{\mathrm{sep}} \ge 1$, independent of $\nu$, such that
\begin{equation}\label{eq:shock-separated-branches}
 D^\nu(t,x) \ge \frac{\Delta}{2},
 \qquad t\ge T_{\mathrm{sep}},
\end{equation}
almost everywhere for $\nu=0$. If $H_{\mathrm{in}}$ is bounded, then $\|W_\pm^\nu(t)\|_\infty \le B$ and $\|\Pi^\nu(t)\|_\infty \le 2B$.
\end{lemma}

\begin{proof}
Lemma~\ref{lem:constant-decay} gives the bound on $\|v_\pm^\nu(t) - u_\pm\|_\infty$. To estimate $\Pi^\nu$, put $\mathcal{H}_a(p) = f(a+p) - f(a)$. By~\eqref{eq:extended-flux},
\begin{equation*}
 |\mathcal{H}_{u_-}(p) - \mathcal{H}_{u_+}(p)|
 = \left|\int_{u_+}^{u_-}\bigl(f'(q+p) - f'(q)\bigr)\dd q\right|
 \le K_0\Delta|p|.
\end{equation*}
Lemmas~\ref{lem:constant-decay} and~\ref{lem:uzm-modulus} give $|W_{+,x}^\nu|\le\delta(t)$ and $J_\delta'(t) = K_0\Delta\delta(t)$ for $t>0$. Thus $W_+^\nu + J_\delta$ and $W_+^\nu - J_\delta$ are a supersolution and a subsolution, respectively, of the equation for $W_-^\nu$. For $\nu=0$ the same bound on the spatial derivative holds for any test function at a point of contact. Both barriers have initial value $H_{\mathrm{in}}$. Comparison as in Lemma~\ref{lem:potential} yields $|\Pi^\nu|\le J_\delta$, and Lemma~\ref{lem:uzm-modulus} gives $J_\delta(t) = o(t)$.

Since $|D^\nu - \Delta| \le 2\delta(t)$, it suffices to choose $T_{\mathrm{sep}}\ge 1$ with $2\delta(T_{\mathrm{sep}})\le\Delta/2$ to obtain~\eqref{eq:shock-separated-branches}. If $H_{\mathrm{in}}$ is bounded, comparison with constants gives the remaining estimates.
\end{proof}

\subsection{The viscous shock position and the approximate solution}\label{subsec:shock-softmin}\label{subsec:shock-phase}

In this subsection and Section~\ref{subsec:shock-residual} we fix $0 < \nu \le \nu_*$, leaving the case $\nu=0$ to Section~\ref{subsec:inviscid-stability}. The unique crossing point of the auxiliary potentials locates the transition layer. We use the normalized viscous profile to select a nearby center $X^\nu(t)$ for which the difference between the solution and its approximation has integral zero.

\subsubsection{Localization by a smooth minimum}

With the notation of~\eqref{eq:shock-branch-notation}, let $c_{\mathrm{sm}} = 2/\kappa_0$ and define the smooth minimum of the two potentials by
\begin{equation*}
 Q^\nu = -c_{\mathrm{sm}}\nu\log\!\left(
 e^{-P_-^\nu/(c_{\mathrm{sm}}\nu)} + e^{-P_+^\nu/(c_{\mathrm{sm}}\nu)}\right).
\end{equation*}
To compute the residual, introduce the weight and the corresponding variance
\begin{equation*}
 \vartheta^\nu =
 \frac{e^{-P_-^\nu/(c_{\mathrm{sm}}\nu)}}{e^{-P_-^\nu/(c_{\mathrm{sm}}\nu)} + e^{-P_+^\nu/(c_{\mathrm{sm}}\nu)}},
 \qquad
 \mathcal{V}^\nu = \vartheta^\nu(1 - \vartheta^\nu)(D^\nu)^2,
\end{equation*}
and the convexity gap
\begin{equation*}
 \mathcal{J}^\nu =
 \vartheta^\nu f(v_-^\nu) + (1 - \vartheta^\nu) f(v_+^\nu)
 - f\bigl(\vartheta^\nu v_-^\nu + (1 - \vartheta^\nu) v_+^\nu\bigr).
\end{equation*}

\begin{lemma}[Comparison with the smooth minimum]\label{lem:shock-softmin}
The smooth minimum $Q^\nu$ satisfies the subsolution inequality
\begin{equation}\label{eq:shock-softmin-residual}
 Q_t^\nu + f(Q_x^\nu) - \nu Q_{xx}^\nu
 = -\mathcal{J}^\nu + \frac{1}{c_{\mathrm{sm}}}\mathcal{V}^\nu \le 0.
\end{equation}
It follows that
\begin{equation}\label{eq:shock-softmin-enclosure}
 Q^\nu \le P^\nu \le \min\{P_-^\nu, P_+^\nu\},
\end{equation}
and, more precisely,
\begin{equation}\label{eq:shock-softmin-localized}
 \begin{split}
  0 \le \min\{P_-^\nu, P_+^\nu\} - P^\nu
  &\le c_{\mathrm{sm}}\nu\log\!\left(1 + e^{-|F^\nu|/(c_{\mathrm{sm}}\nu)}\right)\\
  &\le c_{\mathrm{sm}}\nu\, e^{-|F^\nu|/(c_{\mathrm{sm}}\nu)}.
 \end{split}
\end{equation}
For each $t\ge T_{\mathrm{sep}}$ the function $F^\nu(t,\cdot)$ has a unique zero $Y^\nu(t)$,
\begin{equation*}
 \{Y^\nu(t)\} := \{x\in\R : F^\nu(t,x) = 0\},
\end{equation*}
and we have
\begin{equation}\label{eq:shock-crossing-estimates}
 |Y^\nu(t) - st| \le \frac{J_\delta(t)}{\Delta},
 \qquad
 |F^\nu(t,x)| \ge \frac{\Delta}{2}|x - Y^\nu(t)|.
\end{equation}
\end{lemma}

\begin{proof}
Since $\partial_x\vartheta^\nu = -\vartheta^\nu(1-\vartheta^\nu)D^\nu/(c_{\mathrm{sm}}\nu)$, direct differentiation gives
\begin{equation*}
 \begin{split}
  Q_x^\nu &= \vartheta^\nu v_-^\nu + (1 - \vartheta^\nu)v_+^\nu,\\
  Q_{xx}^\nu &= \vartheta^\nu v_{-,x}^\nu + (1 - \vartheta^\nu)v_{+,x}^\nu
              - \frac{\mathcal{V}^\nu}{c_{\mathrm{sm}}\nu},\\
  Q_t^\nu &= \vartheta^\nu\bigl(\nu v_{-,x}^\nu - f(v_-^\nu)\bigr)
           + (1 - \vartheta^\nu)\bigl(\nu v_{+,x}^\nu - f(v_+^\nu)\bigr).
 \end{split}
\end{equation*}
Substitution into the potential equation gives the identity in~\eqref{eq:shock-softmin-residual}. The inequality follows from uniform convexity, since $f''\ge\kappa_0$ implies $\mathcal{J}^\nu \ge (\kappa_0/2)\mathcal{V}^\nu$. By the initial decomposition~\eqref{eq:shock-splitting-properties}, $Q^\nu(0) \le P_{\mathrm{in}} \le P_{\pm,\mathrm{in}}$. Lemma~\ref{lem:potential} therefore gives~\eqref{eq:shock-softmin-enclosure}. To obtain~\eqref{eq:shock-softmin-localized}, factor the larger exponential out of the sum defining $Q^\nu$ and use $\log(1+z)\le z$ for $z\ge 0$.

For $t\ge T_{\mathrm{sep}}$, the bound~\eqref{eq:shock-separated-branches} implies that $F^\nu(t,\cdot)$ is strictly increasing and tends to $\pm\infty$ as $x\to\pm\infty$. Hence its zero $Y^\nu(t)$ is unique. The identity $F^\nu = \Delta(x-st) + \Pi^\nu$ evaluated at $x=Y^\nu(t)$ and the bound $\|\Pi^\nu(t)\|_\infty \le J_\delta(t)$ give the first estimate in~\eqref{eq:shock-crossing-estimates}. Integrating $F_x^\nu \ge \Delta/2$ from the crossing point gives the second.
\end{proof}

\subsubsection{The zero-mass condition and the approximate potential}

The crossing point $Y^\nu(t)$ satisfies $F^\nu(t, Y^\nu(t)) = 0$. To determine the shock position $X^\nu(t)$, we average $F^\nu$ against the probability density $\rho^\nu = -(g^\nu)'$. Recall $C_g$ and $a^\nu$ from~\eqref{eq:shock-kernel-moments} and~\eqref{eq:shock-branch-notation}. For $t\ge T_{\mathrm{sep}}$, the condition~\eqref{eq:position-rule} reads
\begin{equation}\label{eq:shock-phase-definition}
 \int_\R F^\nu(t,x)\rho^\nu\bigl(x - X^\nu(t)\bigr)\dd x = 0.
\end{equation}

\begin{lemma}[Existence and bounds for the shock position]\label{lem:shock-phase}
Condition~\eqref{eq:shock-phase-definition} defines a unique function $X^\nu \in C^1([T_{\mathrm{sep}},\infty))$. It satisfies
\begin{equation}\label{eq:shock-phase-identity}
 \Delta\bigl(X^\nu(t) - st\bigr)
 = \int_\R \Pi^\nu(t,x)(g^\nu)'\bigl(x - X^\nu(t)\bigr)\dd x,
 \qquad
 |X^\nu(t) - st| \le \frac{J_\delta(t)}{\Delta},
\end{equation}
and its distance from the crossing point satisfies
\begin{equation}\label{eq:shock-phase-crossing-distance}
 |X^\nu(t) - Y^\nu(t)| \le \frac{2C_g}{\Delta}\nu a^\nu(t).
\end{equation}
The shock position $X^\nu$ evolves according to
\begin{equation}\label{eq:shock-phase-ode}
 (X^\nu)' =
 \frac{\displaystyle\int_\R
 \bigl[\mathfrak{F}^\nu(t,x)(g^\nu)'(x - X^\nu)
 + \nu D^\nu(t,x)(g^\nu)''(x - X^\nu)\bigr]\dd x}
 {\displaystyle\int_\R D^\nu(t,x)(g^\nu)'(x - X^\nu)\dd x},
\end{equation}
and in particular
\begin{equation}\label{eq:shock-phase-speed}
 |(X^\nu)'(t) - s| \le C a^\nu(t).
\end{equation}
\end{lemma}

\begin{proof}
Fix $t\ge T_{\mathrm{sep}}$ and set
\begin{equation*}
 \Psi_t^\nu(X) = \int_\R F^\nu(t, X+z)\rho^\nu(z)\dd z,
\end{equation*}
where the integral converges absolutely because $F^\nu$ grows at most linearly. By~\eqref{eq:shock-separated-branches},
\begin{equation*}
 \frac{\dd}{\dd X}\Psi_t^\nu(X)
 = \int_\R D^\nu(t, X+z)\rho^\nu(z)\dd z \ge \frac{\Delta}{2}.
\end{equation*}
Since $\Pi^\nu(t)$ is bounded and $\rho^\nu$ has zero first moment, $\Psi_t^\nu(X) = \Delta(X - st) + O(1)$ as $X\to\pm\infty$. Thus the strictly increasing function $\Psi_t^\nu$ has a unique zero $X^\nu(t)$. Substitution of $F^\nu = \Delta(x-st) + \Pi^\nu$ in the integral at $X^\nu(t)$ gives~\eqref{eq:shock-phase-identity}.

To compare the two positions, use $\Pi_x^\nu = D^\nu - \Delta$ and the first absolute moment of the kernel to obtain
\begin{equation*}
 |F^\nu(t, X^\nu)|
 = \left|\Pi^\nu(t, X^\nu) - \int_\R \Pi^\nu(t, X^\nu + z)\rho^\nu(z)\dd z\right|
 \le C_g\nu a^\nu(t),
\end{equation*}
which, by the lower bound~\eqref{eq:shock-separated-branches}, proves~\eqref{eq:shock-phase-crossing-distance}.

Parabolic regularity for $t>0$ and the implicit function theorem give $X^\nu \in C^1([T_{\mathrm{sep}},\infty))$. Put $z = x - X^\nu(t)$ in~\eqref{eq:shock-phase-definition}, differentiate in time and use $F_t^\nu = -\mathfrak{F}^\nu + \nu D_x^\nu$ to obtain
\begin{equation*}
 0 = \int_\R
 \bigl[-\mathfrak{F}^\nu + \nu D_x^\nu + (X^\nu)' D^\nu\bigr](t, X^\nu(t) + z)
 \rho^\nu(z)\dd z.
\end{equation*}
Integrate the term in $D_x^\nu$ by parts and use $\rho^\nu = -(g^\nu)'$ to obtain~\eqref{eq:shock-phase-ode}. For fixed $\nu>0$ the derivatives of the auxiliary solutions are bounded on compact time intervals in $(0,\infty)$. This and the exponential decay of $\rho^\nu$ and $(\rho^\nu)'$ justify both differentiation under the integral and integration by parts. The denominator in~\eqref{eq:shock-phase-ode} has absolute value at least $\Delta/2$. Subtract $s$ times the denominator from the numerator and use $f(u_-) - f(u_+) = s\Delta$, $\int_\R (g^\nu)'' = 0$, and $\nu\|(g^\nu)''\|_1 = \|g''\|_1$ to obtain~\eqref{eq:shock-phase-speed}.
\end{proof}

Below, the argument of $g^\nu$ and its derivatives is $x - X^\nu(t)$ unless otherwise indicated. Following Xin, Yuan, and Yuan~\cite{XYY2021}, we use the normalized profile to weight the two auxiliary solutions and set
\begin{equation}\label{eq:shock-ansatz}
 A^\nu = g^\nu v_-^\nu + (1 - g^\nu)v_+^\nu.
\end{equation}
Differentiating $g^\nu P_-^\nu + (1 - g^\nu)P_+^\nu$ produces the extra term $F^\nu(g^\nu)'$. To cancel it, we define the approximate potential by
\begin{equation}\label{eq:shock-ansatz-potential}
 \mathcal{P}^\nu(t,x)
 = g^\nu P_-^\nu + (1 - g^\nu)P_+^\nu
 - \int_{-\infty}^x F^\nu(t,y)(g^\nu)'\bigl(y - X^\nu(t)\bigr)\dd y.
\end{equation}

\begin{lemma}[Tails of the approximate potential and the zero-mass remainder]\label{lem:shock-ansatz-potential}
The potential~\eqref{eq:shock-ansatz-potential} satisfies $\mathcal{P}_x^\nu = A^\nu$ and the identities
\begin{equation}\label{eq:shock-ansatz-potential-tails}
 \begin{split}
  \mathcal{P}^\nu(t,x) - P_-^\nu(t,x)
  &= -\int_{-\infty}^x D^\nu(t,y)\bigl(1 - g^\nu(y - X^\nu(t))\bigr)\dd y,\\
  \mathcal{P}^\nu(t,x) - P_+^\nu(t,x)
  &= -\int_x^\infty D^\nu(t,y)g^\nu(y - X^\nu(t))\dd y.
 \end{split}
\end{equation}
There is a constant $\beta>0$, independent of $\nu$, such that $V^\nu := P^\nu - \mathcal{P}^\nu$ satisfies
\begin{equation}\label{eq:shock-primitive-baseline}
 |V^\nu(t,x)| \le C\nu\exp\!\left(-\frac{\beta|x - X^\nu(t)|}{\nu}\right),
 \qquad t\ge T_{\mathrm{sep}}.
\end{equation}
We also have $V_x^\nu = u^\nu - A^\nu \in L^1(\R)$ and $\int_\R (u^\nu - A^\nu)(t,x)\dd x = 0$.
\end{lemma}

\begin{proof}
Differentiation gives $\mathcal{P}_x^\nu = A^\nu$. Since~\eqref{eq:shock-phase-definition} implies $\int_\R F^\nu(g^\nu)' = 0$, we may integrate by parts from $-\infty$ and $+\infty$ to obtain the two identities in~\eqref{eq:shock-ansatz-potential-tails}.

The uniform bound on $D^\nu$, the exponential decay~\eqref{eq:shock-profile-tails} and the distance estimate~\eqref{eq:shock-phase-crossing-distance} imply that for some $\beta>0$,
\begin{equation*}
 \bigl|\mathcal{P}^\nu - \min\{P_-^\nu, P_+^\nu\}\bigr|
 \le C\nu\exp\!\left(-\frac{\beta|x - X^\nu|}{\nu}\right),
 \qquad t\ge T_{\mathrm{sep}}.
\end{equation*}
Indeed, the two identities in~\eqref{eq:shock-ansatz-potential-tails} give the estimate for $x\le\min\{X^\nu, Y^\nu\}$ and $x\ge\max\{X^\nu, Y^\nu\}$, respectively. The interval between the two centers has length at most $C\nu a^\nu(t)$. There both identities in~\eqref{eq:shock-ansatz-potential-tails} give an $O(\nu)$ bound, which suffices since the exponential factor is bounded below on this interval. Combining this estimate with~\eqref{eq:shock-softmin-localized} gives~\eqref{eq:shock-primitive-baseline} after decreasing $\beta$ if necessary.

We now have $V_x^\nu = u^\nu - A^\nu$ and $V^\nu(t,\pm\infty) = 0$. To prove integrability of the derivative, fix $\nu>0$ and $t\ge T_{\mathrm{sep}}$. Parabolic regularity gives $K_{\nu,t} := 1 + \|V_{xx}^\nu(t)\|_\infty < \infty$. Put $A_{\nu,t}(x) = \sup_{|y-x|\le 1}|V^\nu(t,y)|$. Taylor's formula yields, for $0<r\le 1$,
\begin{equation*}
 |V_x^\nu(t,x)| \le \frac{2A_{\nu,t}(x)}{r} + \frac{K_{\nu,t} r}{2}.
\end{equation*}
Take $r = \min\{1, \sqrt{A_{\nu,t}(x)/K_{\nu,t}}\}$ if $A_{\nu,t}(x)>0$. We have $V_x^\nu(t,x)=0$ if $A_{\nu,t}(x)=0$. Thus~\eqref{eq:shock-primitive-baseline} gives
\begin{equation*}
 |V_x^\nu(t,x)|
 \le C\bigl[A_{\nu,t}(x) + \sqrt{K_{\nu,t} A_{\nu,t}(x)}\bigr]
 \le C_{\nu,t}\,e^{-\beta|x - X^\nu(t)|/(2\nu)},
\end{equation*}
where $C_{\nu,t}$ may depend on $\nu$ and $t$. Hence $u^\nu - A^\nu \in L^1(\R)$ and $\int_\R (u^\nu - A^\nu)(t,x)\dd x = V^\nu(t,+\infty) - V^\nu(t,-\infty) = 0$. The definition of $X^\nu$ through the potentials requires no prior assumption that the remainder is integrable.
\end{proof}

\begin{remark}[Equivalence with the zero-mass condition]\label{rem:mass-identity}
Fix $t\ge T_{\mathrm{sep}}$ and $\nu>0$. For $a\in\R$, put $A_a^\nu(t,x) = v_+^\nu(t,x) + g^\nu(x-a)D^\nu(t,x)$, so that $A_{X^\nu(t)}^\nu = A^\nu$. By monotonicity of $g^\nu$ and the identity $\int_\R \rho^\nu = 1$, we have $\|g^\nu(\cdot - a) - g^\nu(\cdot - b)\|_{L^1(\R)} = |a-b|$ for all $a,b\in\R$. Since $D^\nu$ is bounded, $A^\nu - A_a^\nu \in L^1(\R)$. Lemma~\ref{lem:shock-ansatz-potential} now gives $u^\nu - A_a^\nu \in L^1(\R)$ and
\begin{equation}\label{eq:mass-identity}
 \int_\R (u^\nu - A_a^\nu)(t,x)\dd x
 = \int_\R (A^\nu - A_a^\nu)(t,x)\dd x
 = -\int_\R F^\nu(t,x)\rho^\nu(x-a)\dd x.
\end{equation}
For the last equality, integrate $D^\nu = \partial_x F^\nu$ against $g^\nu(x - X^\nu(t)) - g^\nu(x-a)$ by parts and use~\eqref{eq:shock-phase-definition}. The boundary terms vanish by exponential decay of the difference of the weights and at most linear growth of $F^\nu$. Thus~\eqref{eq:shock-phase-definition} imposes the zero-mass condition of Xin, Yuan, and Yuan~\cite{XYY2021} on the approximation built from~\eqref{eq:shock-initial-splitting}. Here both auxiliary solutions start with the full nonlocalized perturbation, whereas Xin, Yuan, and Yuan use the periodic far fields.
\end{remark}

\subsection{The remainder equation and uniform estimates}\label{subsec:shock-residual}\label{subsec:unit-gradient}

By Lemma~\ref{lem:shock-ansatz-potential}, the primitive $V^\nu = P^\nu - \mathcal{P}^\nu$ satisfies $V_x^\nu = u^\nu - A^\nu$ and the exponential bound~\eqref{eq:shock-primitive-baseline}. To prove decay in time uniformly in $\nu$, we derive the equation for this primitive. In the moving frame, the drift outside the layer points inward for all sufficiently large times.

\subsubsection{Cancellation in the residual}

With the notation of~\eqref{eq:shock-branch-notation}, the residual of the approximation~\eqref{eq:shock-ansatz} is
\begin{equation*}
 \mathcal{R}^\nu = A_t^\nu + \partial_x f(A^\nu) - \nu A_{xx}^\nu.
\end{equation*}
To put the residual in the form $\partial_x Q_A^\nu + J^\nu$, set
\begin{equation}\label{eq:shock-residual-QJ}
 \begin{split}
  Q_A^\nu &= f(A^\nu) - g^\nu f(v_-^\nu) - (1 - g^\nu)f(v_+^\nu) - 2\nu D^\nu(g^\nu)',\\
  J^\nu &= \bigl(\mathfrak{F}^\nu - (X^\nu)' D^\nu\bigr)(g^\nu)' + \nu D^\nu(g^\nu)''.
 \end{split}
\end{equation}
The profile equation~\eqref{eq:shock-profile} and the scaling~\eqref{eq:shock-scaling} give
\begin{equation*}
 f(\mathcal{S}^\nu) - g^\nu f(u_-) - (1 - g^\nu)f(u_+) = \nu\Delta(g^\nu)'.
\end{equation*}
Thus replacing $v_\pm^\nu$ and $(X^\nu)'$ by $u_\pm$ and $s$ in~\eqref{eq:shock-residual-QJ} gives
\begin{equation*}
 Q_0^\nu = -\nu\Delta(g^\nu)',
 \qquad
 J_0^\nu = \nu\Delta(g^\nu)'',
 \qquad
 \partial_x Q_0^\nu + J_0^\nu = 0.
\end{equation*}
This cancellation allows us to write the source in the equation for $V^\nu$ as
\begin{equation}\label{eq:shock-primitive-source}
 H^\nu = -Q_A^\nu - \int_{-\infty}^x J^\nu(t,y)\dd y
 = -(Q_A^\nu - Q_0^\nu) - \int_{-\infty}^x (J^\nu - J_0^\nu)(t,y)\dd y,
\end{equation}
and the bounded drift coefficient as
\begin{equation*}
 b^\nu(t,x) = \int_0^1
 f'\bigl(A^\nu(t,x) + \theta(u^\nu(t,x) - A^\nu(t,x))\bigr)\dd\theta.
\end{equation*}
We decrease $\beta>0$ from Lemma~\ref{lem:shock-ansatz-potential} if necessary so that the residual and the remainder have the same exponent of spatial decay.

\begin{lemma}[Residual bounds and the equation for the primitive]\label{lem:shock-residual}
For $t\ge T_{\mathrm{sep}}$, the residual satisfies
\begin{equation}\label{eq:shock-residual-decomposition}
 \mathcal{R}^\nu = \partial_x Q_A^\nu + J^\nu,
\end{equation}
where $\int_\R J^\nu(t,x)\dd x = 0$. The differences from the corresponding terms for the traveling wave satisfy
\begin{equation}\label{eq:shock-residual-differences}
 \begin{split}
  |Q_A^\nu - Q_0^\nu| &\le C a^\nu(t)\,e^{-\beta|x - X^\nu|/\nu},\\
  |J^\nu - J_0^\nu| &\le \frac{C}{\nu} a^\nu(t)\,e^{-\beta|x - X^\nu|/\nu},
 \end{split}
\end{equation}
and hence
\begin{equation}\label{eq:shock-source-bound}
 |H^\nu(t,x)| \le C a^\nu(t)\,e^{-\beta|x - X^\nu(t)|/\nu}.
\end{equation}
The primitive $V^\nu$ solves
\begin{equation}\label{eq:shock-primitive-equation}
 V_t^\nu - \nu V_{xx}^\nu + b^\nu V_x^\nu = H^\nu.
\end{equation}
\end{lemma}

\begin{proof}
The equations for $v_-^\nu$ and $v_+^\nu$ give
\begin{equation*}
 \begin{split}
  A_t^\nu - \nu A_{xx}^\nu
  ={}& -g^\nu\partial_x f(v_-^\nu) - (1 - g^\nu)\partial_x f(v_+^\nu)\\
     & -(X^\nu)' D^\nu(g^\nu)' - 2\nu D_x^\nu(g^\nu)' - \nu D^\nu(g^\nu)''.
 \end{split}
\end{equation*}
Adding $\partial_x f(A^\nu)$ and writing the term in $D_x^\nu$ in divergence form gives~\eqref{eq:shock-residual-decomposition}. The identity~\eqref{eq:shock-phase-ode} gives $\int_\R J^\nu(t,x)\dd x = 0$.

To prove~\eqref{eq:shock-residual-differences}, put $G(\theta, p, q) = f(\theta p + (1-\theta)q) - \theta f(p) - (1-\theta)f(q)$. For $0\le\theta\le 1$ and $p,q\in J$, differentiation gives
\begin{equation*}
 |G_p| + |G_q| \le 2K_0\theta(1-\theta)|p - q|.
\end{equation*}
With $\theta=g^\nu$, apply the mean value theorem on the segment joining $(v_-^\nu,v_+^\nu)$ to $(u_-,u_+)$. The factor $g^\nu(1-g^\nu)$ decays exponentially on both sides of the layer. For the other terms we use $|D^\nu-\Delta|\le a^\nu(t)$ and $|\mathfrak{F}^\nu-(X^\nu)'D^\nu|\le Ca^\nu(t)$, the latter by~\eqref{eq:shock-phase-speed}. Combining these bounds with the scaled estimates for $(g^\nu)'$ and $(g^\nu)''$ from~\eqref{eq:shock-profile-tails} proves~\eqref{eq:shock-residual-differences}.

The integrals of $J^\nu$ and $J_0^\nu$ over the line both vanish. Thus
\begin{equation*}
 -\int_{-\infty}^x (J^\nu - J_0^\nu)(t,y)\dd y
 = \int_x^\infty (J^\nu - J_0^\nu)(t,y)\dd y.
\end{equation*}
Use the integral on the left for $x\le X^\nu(t)$ and the one on the right for $x\ge X^\nu(t)$. Integration of the exponential contributes the factor $\nu/\beta$, which cancels $\nu^{-1}$ in~\eqref{eq:shock-residual-differences} and gives~\eqref{eq:shock-source-bound}.

Integrating the residual equation in space would leave a function of time undetermined. We therefore differentiate~\eqref{eq:shock-ansatz-potential} directly in $t$. Using $F_t^\nu = \nu D_x^\nu - \mathfrak{F}^\nu$ and $\partial_t g^\nu(x - X^\nu) = -(X^\nu)'(g^\nu)'(x - X^\nu)$ and integrating by parts, we obtain
\begin{equation*}
 \begin{split}
  \mathcal{P}_t^\nu
  ={}& \nu\bigl[g^\nu v_{-,x}^\nu + (1 - g^\nu)v_{+,x}^\nu\bigr]
       - g^\nu f(v_-^\nu) - (1 - g^\nu)f(v_+^\nu)\\
     & -\nu D^\nu(g^\nu)' + \int_{-\infty}^x J^\nu(t,y)\dd y,\\
  \mathcal{P}_{xx}^\nu
  ={}& g^\nu v_{-,x}^\nu + (1 - g^\nu)v_{+,x}^\nu + D^\nu(g^\nu)'.
 \end{split}
\end{equation*}
For fixed $\nu>0$ and on compact time intervals in $(0,\infty)$, $F^\nu$ grows at most linearly, $F_t^\nu$, $v_\pm^\nu$, and $v_{\pm,x}^\nu$ are bounded, and $(g^\nu)'$ and $(g^\nu)''$ decay exponentially. These bounds justify differentiation under the integral and integration by parts. It follows that
\begin{equation*}
 \mathcal{P}_t^\nu - \nu\mathcal{P}_{xx}^\nu + f(A^\nu)
 = Q_A^\nu + \int_{-\infty}^x J^\nu(t,y)\dd y = -H^\nu.
\end{equation*}
Subtract this identity from the equation for $P^\nu$ and use $f(u^\nu) - f(A^\nu) = b^\nu V_x^\nu$ to obtain~\eqref{eq:shock-primitive-equation}.
\end{proof}

\subsubsection{Inward drift and weighted comparison}

\begin{lemma}[Drift toward the transition layer]\label{lem:shock-inward-drift}
There exist constants $T\ge T_{\mathrm{sep}}$, $N\ge 1$, and $c_0>0$, all independent of $\nu$, such that
\begin{equation}\label{eq:shock-inward-drift}
 \begin{split}
  b^\nu(t,x) - (X^\nu)'(t) &\ge c_0,
  \qquad x - X^\nu(t) \le -N\nu,\quad t\ge T,\\
  b^\nu(t,x) - (X^\nu)'(t) &\le -c_0,
  \qquad x - X^\nu(t) \ge N\nu,\quad t\ge T.
 \end{split}
\end{equation}
\end{lemma}

\begin{proof}
We first estimate $u^\nu$ outside the layer. Fix $n\ge 1$. If $x\le Y^\nu(t) - n\nu$, then $P_-^\nu$ attains the minimum on $[x - n\nu, x + n\nu]$. By~\eqref{eq:shock-softmin-enclosure} and the bound $\min\{P_-^\nu, P_+^\nu\} - P^\nu \le c_{\mathrm{sm}}\nu\log 2$, the integral of $u^\nu - v_-^\nu$ over any subinterval of $[x - n\nu, x + n\nu]$ has absolute value at most $C\nu$. We integrate the one-sided bound $u_x^\nu \le 1/(\kappa_0 t)$ of Lemma~\ref{lem:oleinik} and average over $[x - n\nu, x]$ for an upper bound and over $[x, x + n\nu]$ for a lower bound. Together these give
\begin{equation}\label{eq:shock-u-localization}
 |u^\nu(t,x) - u_-|
 \le a^\nu(t) + \frac{C}{n} + \frac{n\nu}{2\kappa_0 t},
 \qquad x\le Y^\nu(t) - n\nu.
\end{equation}
The same argument gives the bound with $u_+$ for $x\ge Y^\nu(t) + n\nu$.

Put $c_0 = \frac{1}{2}\min\{f'(u_-) - s,\, s - f'(u_+)\} > 0$. We have $|X^\nu - Y^\nu|\le C\nu$ by~\eqref{eq:shock-phase-crossing-distance}. Thus for $N\ge n + C$ the preceding bounds hold on $x - X^\nu(t)\le -N\nu$ and $x - X^\nu(t)\ge N\nu$, respectively. By~\eqref{eq:shock-ansatz} and~\eqref{eq:shock-profile-tails}, $A^\nu$ differs from $u_-$ on the left and from $u_+$ on the right by at most $a^\nu(t) + Ce^{-cN}$. Choose $n$ large, then $T$ large. Since $\nu\le\nu_*$ and $f'$ is uniformly continuous on $J$, the definition of $b^\nu$ and the speed estimate~\eqref{eq:shock-phase-speed} give $|b^\nu - f'(u_\pm)| + |(X^\nu)' - s| \le c_0$ in the respective regions. This proves~\eqref{eq:shock-inward-drift}.
\end{proof}

Let $T, N, c_0$ be as in Lemma~\ref{lem:shock-inward-drift}. We adapt the weighted comparison argument of Xin, Yuan, and Yuan~\cite[Lemmas~3.6--3.7]{XYY2021}. In the variable $y = (x - X^\nu(t))/\nu$, the drift and diffusion have a common factor $1/\nu$. We can therefore use a single weight for all $\nu\in(0,\nu_*]$. Choose $M_d>0$ so that $|b^\nu - (X^\nu)'|\le M_d$ for $t\ge T$. Fix $k > 2M_d + 1$ and put $m_w = k\sinh(kN) > 0$. Define the even, $C^1$, piecewise-$C^2$ function
\begin{equation*}
 \psi(y) =
 \begin{cases}
  \cosh(ky) - 1, & |y|\le N,\\
  \cosh(kN) - 1 + m_w(|y| - N), & |y|\ge N.
 \end{cases}
\end{equation*}
Choose $\eta_w > 0$ so small that
\begin{equation*}
 \eta_w m_w^2 \le \frac{k^2}{4},
 \qquad
 \eta_w m_w \le \frac{c_0}{2},
 \qquad
 \mu := \eta_w m_w < \beta,
\end{equation*}
and set $\Theta(y) = e^{-\eta_w\psi(y)}$.

\begin{lemma}[Weighted comparison and decay of the primitive]\label{lem:shock-weighted-decay}
There is a constant $\lambda>0$ independent of $\nu$ such that for all $t\ge T$ the inequality
\begin{equation}\label{eq:shock-weight-inequality}
 \bigl(\partial_t - \nu\partial_x^2 + b^\nu\partial_x\bigr)
 \Theta\!\left(\frac{x - X^\nu(t)}{\nu}\right)
 \ge \frac{\lambda}{\nu}\Theta\!\left(\frac{x - X^\nu(t)}{\nu}\right)
\end{equation}
holds pointwise away from $x = X^\nu(t)\pm N\nu$ and in the sense of distributions on $[T,\infty)\times\R$. Consequently, $V^\nu$ satisfies the uniform decay estimate
\begin{equation}\label{eq:shock-primitive-decay}
 \|V^\nu(t)\|_\infty
 \le C\nu\bigl[\delta(t/2) + e^{-\lambda t/(2\nu)}\bigr],
 \qquad t\ge 2T.
\end{equation}
\end{lemma}

\begin{proof}
Put $y = (x - X^\nu(t))/\nu$. For $|y|<N$, the inequality $k > 2M_d$ gives
\begin{equation*}
 \psi''(y) - M_d|\psi'(y)| \ge k(k - M_d)\cosh(ky) \ge \frac{k^2}{2},
\end{equation*}
whereas for $|y|>N$, Lemma~\ref{lem:shock-inward-drift} gives $-(b^\nu - (X^\nu)')\psi'(y) \ge c_0 m_w$. Dividing the left side of~\eqref{eq:shock-weight-inequality} by $\Theta(y)$ gives
\begin{equation*}
 \frac{\eta_w}{\nu}\Bigl[\psi''(y) - \eta_w\bigl(\psi'(y)\bigr)^2 - \bigl(b^\nu - (X^\nu)'\bigr)\psi'(y)\Bigr],
\end{equation*}
so~\eqref{eq:shock-weight-inequality} holds away from $|y|=N$ with $\lambda = \eta_w\min\{k^2/4,\, c_0 m_w/2\} > 0$. Since $\Theta'$ is continuous across $|y|=N$, the distributional second derivative has no singular part at the interfaces.

Since $\mu < \beta$, estimates~\eqref{eq:shock-primitive-baseline} and~\eqref{eq:shock-source-bound} give constants $C_0, C_1 > 0$ independent of $\nu$ such that
\begin{equation*}
 |V^\nu(t,x)| \le C_0\nu\,\Theta\!\left(\frac{x - X^\nu(t)}{\nu}\right),
 \qquad
 |H^\nu(t,x)| \le C_1 a^\nu(t)\,\Theta\!\left(\frac{x - X^\nu(t)}{\nu}\right).
\end{equation*}
Fix $t\ge 2T$ and put $r_0 = t/2$. Consider the nonnegative, absolutely continuous function
\begin{equation*}
 q_t(r) = C_0\nu e^{-\lambda(r - r_0)/\nu}
 + C_1\int_{r_0}^r e^{-\lambda(r - \sigma)/\nu} a^\nu(\sigma)\dd\sigma,
 \qquad r\in[r_0, t],
\end{equation*}
which satisfies $q_t(r_0) = C_0\nu$ and $q_t' + (\lambda/\nu)q_t = C_1 a^\nu$ almost everywhere. By~\eqref{eq:shock-weight-inequality}, the function $(r,x)\mapsto q_t(r)\Theta((x - X^\nu(r))/\nu)$ is a supersolution for both $V^\nu$ and $-V^\nu$ on $[r_0, t]\times\R$. Comparison gives
\begin{equation}\label{eq:shock-weighted-convolution}
 |V^\nu(t,x)| \le C\,\Theta\!\left(\frac{x - X^\nu(t)}{\nu}\right)
 \left[\nu e^{-\lambda t/(2\nu)}
 + \int_{t/2}^t e^{-\lambda(t - r)/\nu} a^\nu(r)\dd r\right].
\end{equation}
To justify comparison on the line, add a constant $\varepsilon>0$ to the supersolution. Since $X^\nu$ is bounded on $[t/2, t]$, \eqref{eq:shock-primitive-baseline} implies that $V^\nu$ tends to zero uniformly as $|x|\to\infty$. Thus $\pm V^\nu$ lie below the enlarged supersolution at the endpoints of a sufficiently large finite interval. Let $w$ be the positive part of the difference between $\pm V^\nu$ and this supersolution. Then $w$ vanishes initially and at the endpoints. Testing the inequality with $w$ and using the $C^1$ regularity of $\Theta$ across the interfaces gives
\begin{equation*}
 \frac{1}{2}\frac{\dd}{\dd r}\|w\|_2^2 + \frac{\nu}{2}\|w_x\|_2^2
 \le \frac{\|b^\nu\|_\infty^2}{2\nu}\|w\|_2^2,
\end{equation*}
where the $L^2$ norms are taken over the finite interval. Gronwall's inequality gives $w\equiv 0$ for each fixed $\nu>0$, so the factor $1/\nu$ does not affect comparison. Let the interval increase to $\R$ and then let $\varepsilon\downarrow 0$ to obtain~\eqref{eq:shock-weighted-convolution}. Since $a^\nu(r)\le 2\delta(r)\le 2\delta(t/2)$ on $[t/2, t]$ and $\int_0^\infty e^{-\lambda r/\nu}\dd r = \nu/\lambda$, the integral is at most $C\nu\delta(t/2)$. This proves~\eqref{eq:shock-primitive-decay} without requiring $a^\nu$ to be integrable in time.
\end{proof}

\subsubsection{A gradient estimate on the viscous scale}

On the scale $\nu$, differentiation introduces a factor $\nu^{-1}$ which cancels the factor $\nu$ in~\eqref{eq:shock-primitive-decay}. We use the following estimate on a unit time interval.

\begin{lemma}[Gradient estimate for bounded drift]\label{lem:shock-unit-gradient}
Consider on $[0,1]\times\R$ the equation
\begin{equation*}
 z_\tau - z_{yy} + c(\tau,y)z_y = \mathfrak{h}(\tau,y),
 \qquad |c|\le M_1,
\end{equation*}
where $c$ and $\mathfrak{h}$ are bounded and measurable. If $z$ is the bounded mild solution with $z(0)\in L^\infty(\R)$, then
\begin{equation}\label{eq:shock-unit-gradient}
 \|z_y(1)\|_\infty
 \le C(M_1)\Bigl(\|z(0)\|_\infty + \|\mathfrak{h}\|_{L^\infty((0,1)\times\R)}\Bigr),
\end{equation}
without any assumption on derivatives of $c$.
\end{lemma}

\begin{proof}
Let $p(\theta, y; \theta', \eta)$ denote the transition density of the diffusion with drift $-c(1-\theta, y)$ and diffusion coefficient $\sqrt{2}$. The hypotheses of Menozzi, Pesce, and Zhang~\cite[Theorem~1.2(ii)]{MPZ2021} hold with $\beta=0$ in their condition on the drift. For $0\le r<\tau\le 1$, set
\begin{equation*}
 U(\tau, r)\varphi(y) = \int_\R p(1-\tau, y; 1-r, \eta)\varphi(\eta)\dd\eta.
\end{equation*}
In reversed time the backward generator is $\partial_{yy} - c(1-\theta, y)\partial_y$. Integrating the Gaussian bound for the derivative in the initial variable $y$ over the terminal variable $\eta$ gives
\begin{equation*}
 \|\partial_y U(\tau, r)\|_{L^\infty\to L^\infty}
 \le C(M_1)(\tau - r)^{-1/2}.
\end{equation*}
Apply this bound to the mild representation $z(1) = U(1,0)z(0) + \int_0^1 U(1,r)\mathfrak{h}(r)\dd r$. We obtain~\eqref{eq:shock-unit-gradient} since $\int_0^1 (1-r)^{-1/2}\dd r = 2$.

For a bounded classical solution continuous up to $\tau=0$, the same representation follows from It\^o's formula. Apply it to $z(1-\theta, \cdot)$ along the diffusion, stopping at $\theta = 1-\varepsilon$ or at the first exit from $[-N,N]$, whichever comes first. Take expectations and pass to the limit first as $N\to\infty$ and then as $\varepsilon\downarrow 0$ by bounded convergence.
\end{proof}

\subsection{The inviscid shock curve and completion of the proof}\label{subsec:inviscid-stability}

For $\nu=0$, the Hopf--Lax formula preserves the decomposition of the initial potential as a minimum. With the notation of~\eqref{eq:shock-branch-notation}, we show that the crossing point of the two evolving potentials traces an entropy shock.

\begin{lemma}[The inviscid shock curve]\label{lem:inviscid-shock-stability}
The inviscid potential satisfies
\begin{equation}\label{eq:inviscid-min-preservation}
 P^0(t,x) = \min\{P_-^0(t,x), P_+^0(t,x)\}.
\end{equation}
For each $t\ge T_{\mathrm{sep}}$, the set
\begin{equation*}
 \{X^0(t)\} := \{x\in\R : P_-^0(t,x) = P_+^0(t,x)\}
\end{equation*}
is a singleton. The curve $X^0$ is Lipschitz on $[T_{\mathrm{sep}},\infty)$ and carries an entropy shock of $u^0$. The left and right traces differ from $u_-$ and $u_+$, respectively, by at most $\delta(t)$. Thus the jump is at least $\Delta/2$. We also have
\begin{equation}\label{eq:inviscid-shock-stability}
 \bigl\|u^0(t) - \mathcal{S}_{X^0(t)}^0\bigr\|_\infty \le \delta(t),
 \qquad
 |X^0(t) - st| \le K_0\int_0^t \delta(r)\dd r.
\end{equation}
\end{lemma}

\begin{proof}
In the Hopf--Lax formula the infimum over the initial points commutes with the minimum of the two initial potentials. Lemma~\ref{lem:shock-initial-split} therefore gives~\eqref{eq:inviscid-min-preservation}. By~\eqref{eq:shock-separated-branches}, for $t\ge T_{\mathrm{sep}}$,
\begin{equation*}
 \partial_x(P_-^0 - P_+^0) = v_-^0 - v_+^0 \ge \frac{\Delta}{2}
 \qquad\text{almost everywhere}.
\end{equation*}
Since $P_-^0 - P_+^0 = \Delta(x - st) + \Pi^0$ and $\Pi^0(t,\cdot)$ is bounded, the potentials cross at a unique point $X^0(t)$. At this point,
\begin{equation*}
 \Delta\bigl(X^0(t) - st\bigr) = -\Pi^0\bigl(t, X^0(t)\bigr),
 \qquad
 |X^0(t) - st| \le \frac{J_\delta(t)}{\Delta} = K_0\int_0^t \delta(r)\dd r.
\end{equation*}
Set $K_J = \max_{q\in J}|f(q)|$. The Hopf--Lax potentials are locally Lipschitz, with $\partial_t P_\pm^0 = -f(v_\pm^0)$ almost everywhere. Integrating in time and using continuity in space gives $|P_\pm^0(t,x) - P_\pm^0(r,x)| \le K_J|t - r|$ for all $x\in\R$. By the lower slope bound for $F^0 = P_-^0 - P_+^0$, we obtain for $t,r\ge T_{\mathrm{sep}}$
\begin{equation*}
 \frac{\Delta}{2}|X^0(t) - X^0(r)|
 \le |F^0(t, X^0(r)) - F^0(r, X^0(r))|
 \le 2K_J|t - r|,
\end{equation*}
so $X^0$ is Lipschitz on $[T_{\mathrm{sep}},\infty)$.

The minimum in~\eqref{eq:inviscid-min-preservation} equals $P_-^0$ to the left of $X^0(t)$ and $P_+^0$ to the right. By~\eqref{eq:oleinik}, $x\mapsto u^0(t,x) - x/(\kappa_0 t)$ has a nonincreasing representative. Thus $u^0(t,\cdot)\in BV_{\mathrm{loc}}(\R)$, and we may define its traces along $X^0$ by
\begin{equation*}
 u_L(t) = u^0(t, X^0(t)-),
 \qquad
 u_R(t) = u^0(t, X^0(t)+).
\end{equation*}
By~\eqref{eq:shock-branch-decay}, both $|u_L(t) - u_-|$ and $|u_R(t) - u_+|$ are bounded by $\delta(t)$. Thus $u_L(t) - u_R(t) \ge \Delta - 2\delta(t) \ge \Delta/2$. Along any Lipschitz curve, spatial $BV_{\mathrm{loc}}$ regularity implies that the essential oscillations on the two sides tend to zero as the intervals shrink to the curve. They are uniformly bounded by $2M$, so they tend to zero in $L^1$ on every finite time interval by dominated convergence. This verifies the strong trace condition of Contreras Hip and Lamy~\cite[(1.5), Lemma~3.1]{CHL2021}. Their Rankine--Hugoniot relation yields
\begin{equation*}
 (X^0)'(t) = \frac{f(u_L(t)) - f(u_R(t))}{u_L(t) - u_R(t)}
 \qquad\text{for almost every } t\ge T_{\mathrm{sep}}.
\end{equation*}
Strict convexity of $f$ gives $f'(u_R(t)) < (X^0)'(t) < f'(u_L(t))$ almost everywhere. Thus $X^0$ is an entropy shock curve. Since $u^0$ agrees almost everywhere with $v_-^0$ to the left of $X^0(t)$ and with $v_+^0$ to the right, the bound~\eqref{eq:shock-branch-decay} and the estimate on the crossing point prove~\eqref{eq:inviscid-shock-stability}.
\end{proof}

\begin{proof}[Completion of the proof of Theorem~\ref{thm:shock}]
First let $0<\nu\le\nu_*$, with $T$ and $\lambda$ as in Lemmas~\ref{lem:shock-inward-drift} and~\ref{lem:shock-weighted-decay}. Fix $t\ge 2T + 2\nu_*$ and rescale $[t-\nu, t]$ to $[0,1]$ by setting
\begin{equation*}
 z(\tau, y) = \nu^{-1} V^\nu(t - \nu + \nu\tau, \nu y).
\end{equation*}
Since $t - \nu \ge 2T > 0$, parabolic regularity makes $z$ a bounded classical solution up to $\tau=0$. It therefore satisfies the mild representation in Lemma~\ref{lem:shock-unit-gradient} with
\begin{equation*}
 c(\tau, y) = b^\nu(t - \nu + \nu\tau, \nu y),
 \qquad
 \mathfrak{h}(\tau, y) = H^\nu(t - \nu + \nu\tau, \nu y).
\end{equation*}
As $t - \nu \ge t/2$, the bounds~\eqref{eq:shock-primitive-decay} and~\eqref{eq:shock-source-bound} give
\begin{equation*}
 \|z(0)\|_\infty + \|\mathfrak{h}\|_\infty
 \le C\bigl[\delta(t/4) + e^{-\lambda t/(4\nu_*)}\bigr].
\end{equation*}
Since $z_y(1, y) = V_x^\nu(t, \nu y)$, Lemma~\ref{lem:shock-unit-gradient} gives
\begin{equation}\label{eq:shock-remainder-decay}
 \|u^\nu(t) - A^\nu(t)\|_\infty
 = \|V_x^\nu(t)\|_\infty
 \le C\bigl[\delta(t/4) + e^{-\lambda t/(4\nu_*)}\bigr].
\end{equation}
By~\eqref{eq:shock-ansatz}, $\|A^\nu(t) - \mathcal{S}_{X^\nu(t)}^\nu\|_\infty \le a^\nu(t)$. Combining this bound with~\eqref{eq:shock-remainder-decay} gives~\eqref{eq:shock-main-rate} with $T_0 = 2T + 2\nu_*$ and $c = \lambda/4$, both independent of $\nu$. The bounds on position and speed in Lemma~\ref{lem:shock-phase} and the limits in Lemma~\ref{lem:uzm-modulus} give~\eqref{eq:shock-modulus-limits}, \eqref{eq:shock-phase-main}, and the viscous part of~\eqref{eq:shock-main-convergence}.

Suppose now that $H_{\mathrm{in}}$ is bounded. Then $\Omega(R)\le A = \osc H_{\mathrm{in}}$. If $A>0$, take $R = \sqrt{2\kappa_0 A t}$ in~\eqref{eq:decay-modulus} to obtain $\delta(t) \le \sqrt{2A/(\kappa_0 t)}$. If $A=0$, then $h=0$ almost everywhere and $\delta\equiv 0$. Comparison with constants keeps both $W_\pm^\nu$ in $[\inf H_{\mathrm{in}}, \sup H_{\mathrm{in}}]$. Thus $\|\Pi^\nu(t)\|_\infty \le A$, and~\eqref{eq:position-rule} gives $|X^\nu(t)-st| \le A/\Delta \le 2B/\Delta$ for $t\ge T_{\mathrm{sep}}$ and $0\le\nu\le\nu_*$. For $0<\nu\le\nu_*$ and $0\le t\le T_{\mathrm{sep}}$, the linear interpolation
\begin{equation*}
 X^\nu(t) = st + \frac{t}{T_{\mathrm{sep}}}\bigl(X^\nu(T_{\mathrm{sep}}) - sT_{\mathrm{sep}}\bigr)
\end{equation*}
extends $X^\nu$ continuously to $[0,\infty)$ and preserves the bound on the shift. The $L^\infty$ bounds on $(0, T_0]$ and the large-time estimate together give~\eqref{eq:shock-bp-rate}.

The inviscid estimates~\eqref{eq:inviscid-shock-rate} follow from Lemma~\ref{lem:inviscid-shock-stability}. Since $\delta(t)\to 0$ and $t^{-1}\int_0^t\delta\to 0$, they give the inviscid part of~\eqref{eq:shock-main-convergence}. For any fixed $\nu\ge 0$, choose $\nu_*>0$ with $\nu\le\nu_*$. Then $E^\nu(t) \le \|u^\nu(t) - \mathcal{S}_{X^\nu(t)}^\nu\|_\infty \to 0$ by~\eqref{eq:shock-main-convergence}. Together with the necessity proved in Section~\ref{subsec:necessity}, this proves Theorem~\ref{thm:shock}.
\end{proof}

\begin{remark}
Since both initial potentials contain the full primitive $H_{\mathrm{in}}$, the oscillations at $-\infty$ and $+\infty$ may differ and need not be almost periodic. Estimate~\eqref{eq:shock-softmin-localized} supplies the exponential tails in~\eqref{eq:shock-primitive-baseline} needed to start the weighted comparison at time $t/2$. A global $O(\nu)$ bound alone would not suffice.
\end{remark}

\begin{corollary}[Decay under a power bound on primitive increments]\label{cor:power-rate}
Under the hypotheses of Theorem~\ref{thm:shock}, suppose that for some $0\le\alpha<1$ and $C_\Omega>0$ we have $\Omega(R) \le C_\Omega(1+R)^\alpha$ for all $R\ge 0$. Then
\begin{equation*}
 \delta(t) \le C(1+t)^{-(1-\alpha)/(2-\alpha)},
\end{equation*}
where $C$ may also depend on $\alpha$ and $C_\Omega$. For large $t$, the uniform approximation error in Theorem~\ref{thm:shock} has the same bound. It is $O(t^{-1/2})$ when $\alpha=0$.
\end{corollary}

\begin{proof}
For $t\ge 1$, take $R = t^{1/(2-\alpha)}$ in~\eqref{eq:decay-modulus}. Both terms are then bounded by a constant times $t^{-(1-\alpha)/(2-\alpha)}$. For $0\le t\le 1$, use $\delta(t)\le m$.
\end{proof}

\section{Vanishing viscosity}\label{sec:vanishing}

We study the limit $\nu\downarrow0$ on finite time intervals. Bounded initial data suffice for uniform convergence of the potentials and local strong convergence of the solutions. To compare shock positions and profiles, we also use the uniform lower bound on the difference $D^\nu$ between the slopes of the auxiliary potentials.

\subsection{Comparison of potentials and local strong convergence}

The following estimate applies to $P^\nu$ and to both auxiliary potentials $P_\pm^\nu$. We use the extended flux $f$ of Section~\ref{sec:intro} and its Legendre transform $\mathcal{L}$ given by~\eqref{eq:legendre-definition}.

\begin{lemma}[A uniform bound on the potential error]\label{lem:potential-vanishing-rate}
Let $L_\Phi\ge 0$, and let $\Phi_{\mathrm{in}}\colon\R\to\R$ be globally Lipschitz with
\begin{equation*}
 |\Phi_{\mathrm{in}}(x) - \Phi_{\mathrm{in}}(y)| \le L_\Phi|x - y|,
 \qquad x,y\in\R.
\end{equation*}
For $\nu\ge 0$, let $\Phi^\nu$ solve
\begin{equation*}
 \Phi_t^\nu + f(\Phi_x^\nu) = \nu\Phi_{xx}^\nu,
 \qquad \Phi^\nu(0,x) = \Phi_{\mathrm{in}}(x).
\end{equation*}
Then
\begin{equation}\label{eq:potential-vanishing-rate}
 \|\Phi^\nu(t) - \Phi^0(t)\|_\infty
 \le 2L_\Phi\sqrt{\frac{\nu t}{\pi}},
 \qquad \nu>0,\quad t\ge 0.
\end{equation}
\end{lemma}

\begin{proof}
Fix $\nu>0$. With the heat kernel $\Gamma_\tau$ of Section~\ref{sec:prelim}, set
\begin{equation*}
 U(t,x) = \bigl(\Gamma_{\nu t} * \Phi^0(t,\cdot)\bigr)(x),
 \qquad
 U_a(t,x) = (\Gamma_{\nu t} * \Phi_{\mathrm{in}})(x - at) + t\mathcal{L}(a)
 \quad (a\in\R).
\end{equation*}
The heat flow applied to the inviscid solution gives a subsolution. Reversing the order gives a supersolution for each fixed velocity in the Hopf--Lax formula. We claim that
\begin{equation}\label{eq:heat-hj-comparison}
 U(t,x) \le \Phi^\nu(t,x) \le \inf_{a\in\R} U_a(t,x).
\end{equation}
Indeed, $\Phi^0$ is $L_\Phi$-Lipschitz in space and satisfies $\Phi_t^0 = -f(\Phi_x^0)$ almost everywhere. Convolution in space with $\Gamma_{\nu t}$ and Jensen's inequality give
\begin{equation*}
 U_t - \nu U_{xx} + f(U_x)
 = -\Gamma_{\nu t} * f(\Phi_x^0) + f(\Gamma_{\nu t} * \Phi_x^0) \le 0.
\end{equation*}
This calculation holds in the sense of distributions. By Lemma~\ref{lem:potential}, $\Phi_x^0$ is a bounded entropy solution, continuous in time with values in $L^1_{\mathrm{loc}}(\R)$. Gaussian decay then gives continuity of the convolutions and of $U_{xx}$ for $t>0$. Thus $U$ is a classical subsolution. For each $a\in\R$ the definition of the Legendre transform gives
\begin{equation*}
 (U_a)_t - \nu(U_a)_{xx} + f\bigl((U_a)_x\bigr)
 = \mathcal{L}(a) - a(U_a)_x + f\bigl((U_a)_x\bigr) \ge 0.
\end{equation*}
Both $U$ and $U_a$ have initial trace $\Phi_{\mathrm{in}}$ and spatial Lipschitz constant at most $L_\Phi$. Apply Lemma~\ref{lem:potential} and take the infimum over $a\in\R$ to obtain~\eqref{eq:heat-hj-comparison}.

Put $\omega_\Phi(\ell) = \sup_{|x-y|\le\ell}|\Phi_{\mathrm{in}}(x) - \Phi_{\mathrm{in}}(y)|$ ($\ell\ge 0$). By comparison with translates, $\omega_\Phi$ also bounds the spatial increments of $\Phi^0(t,\cdot)$. Convolution with $\Gamma_{\nu t}$ changes either function by at most the integral of $\omega_\Phi(|y|)$ against $\Gamma_{\nu t}(y)\dd y$. Thus~\eqref{eq:heat-hj-comparison} and the Hopf--Lax formula give, for every $t>0$,
\begin{equation*}
 \|\Phi^\nu(t) - \Phi^0(t)\|_\infty
 \le \int_\R \omega_\Phi(|y|)\Gamma_{\nu t}(y)\dd y
 \le 2L_\Phi\sqrt{\frac{\nu t}{\pi}}.
\end{equation*}
We use the first inequality again in Section~\ref{sec:sharp-shift}.
\end{proof}

Since $\|P_{\mathrm{in}}'\|_\infty \le M$ and $\|P_{\pm,\mathrm{in}}'\|_\infty \le M_J$ by~\eqref{eq:shock-splitting-properties}, Lemma~\ref{lem:potential-vanishing-rate} gives, for all $t\ge 0$,
\begin{equation}\label{eq:full-potential-limit}
 \|P^\nu(t) - P^0(t)\|_\infty \le 2M\sqrt{\frac{\nu t}{\pi}},
 \qquad
 \|P_\pm^\nu(t) - P_\pm^0(t)\|_\infty \le 2M_J\sqrt{\frac{\nu t}{\pi}}.
\end{equation}

\subsubsection{Positive times and the initial trace}

Away from $t=0$, Oleinik's estimate gives uniform semiconcavity. The $L^\infty$ distance between the potentials then controls the local $L^1$ distance between their derivatives. Since the semiconcavity bound blows up as $t\downarrow 0$, we use weighted $L^1$ contraction near the initial time.

\begin{lemma}[Local strong convergence away from the initial time]\label{lem:positive-time-local-convergence}
Fix $0<\tau<T$ and $R>0$. There is a constant $C_{R,\tau,T}>0$, independent of $\nu$, such that for all sufficiently small $\nu>0$,
\begin{equation}\label{eq:positive-time-local-rate}
 \sup_{\tau\le t\le T}\|u^\nu(t) - u^0(t)\|_{L^1(-R,R)}
 \le C_{R,\tau,T}\nu^{1/4}.
\end{equation}
The same constant applies to every translate of $(-R,R)$. We also have convergence in $L^p_{\mathrm{loc}}(\R)$ for every $1\le p<\infty$.
\end{lemma}

\begin{proof}
Fix $t\in[\tau, T]$ and $b\in\R$, and set $I_b = (b-R, b+R)$. By~\eqref{eq:oleinik}, the functions
\begin{equation*}
 x \longmapsto \frac{(x-b)^2}{2\kappa_0\tau} - P^\mu(t,x),
 \qquad \mu\in\{0,\nu\},
\end{equation*}
are convex on $I_b$, with derivatives bounded in absolute value by $M + R/(\kappa_0\tau)$ almost everywhere. Thus the union of their derivative ranges has diameter at most $2\bigl(M + R/(\kappa_0\tau)\bigr)$, independently of $b$. Applying the stability estimate of Chazal, Cohen-Steiner, and M\'erigot~\cite[Proposition~3.6]{CCM2010} on $I_b$ and using~\eqref{eq:full-potential-limit}, we obtain for all sufficiently small $\nu>0$
\begin{equation*}
 \|u^\nu(t) - u^0(t)\|_{L^1(I_b)}
 \le C_{R,\tau}\|P^\nu(t) - P^0(t)\|_\infty^{1/2}
 \le C_{R,\tau,T}\nu^{1/4}.
\end{equation*}
For $1\le p<\infty$, apply the interpolation inequality $\|w\|_{L^p(I_b)}^p \le \|w\|_\infty^{p-1}\|w\|_{L^1(I_b)}$ to $w = u^\nu(t) - u^0(t)$. Since $\|w\|_\infty \le 2M$, this gives convergence in $L^p$.
\end{proof}

\begin{lemma}[Convergence to the initial data in weighted $L^1$, uniformly in $\nu$]\label{lem:uniform-initial-trace}
With the integrable weight $\varpi(x) = e^{-\sqrt{1+x^2}}$, we have
\begin{equation*}
 \lim_{t\downarrow 0}\sup_{0\le\nu\le 1}
 \int_\R |u^\nu(t,x) - u_{\mathrm{in}}(x)|\varpi(x)\dd x = 0.
\end{equation*}
In particular, local $L^1$ continuity at $t=0$ holds uniformly for $0\le\nu\le 1$.
\end{lemma}

\begin{proof}
We have $|\varpi'|\le\varpi$ and $|\varpi''|\le 2\varpi$. Given $\varepsilon>0$, choose a smooth $I$-valued function $g_\varepsilon$ with bounded derivatives of all orders by mollifying $u_{\mathrm{in}}$ at a scale small enough that
\begin{equation*}
 \int_\R |u_{\mathrm{in}} - g_\varepsilon|\varpi\dd x < \varepsilon.
\end{equation*}
Let $L_f = \max_{v\in I}|f'(v)|$, set $C_\varpi = L_f + 2$, and define
\begin{equation*}
 K_\varepsilon = \int_\R \bigl(|\partial_x f(g_\varepsilon)| + |g_\varepsilon''|\bigr)\varpi\dd x < \infty.
\end{equation*}
We regard $g_\varepsilon$ as a stationary solution with source $\partial_x f(g_\varepsilon) - \nu g_\varepsilon''$. Since $u^\nu$ and $g_\varepsilon$ take values in $I$, we may extend $f$ by constants outside $I$ for this comparison. The resulting flux has global Lipschitz constant $L_f$. Put $\psi(t,x) = e^{-C_\varpi t}\varpi(x)$. The derivative bounds on $\varpi$ give
\begin{equation*}
 \psi_t + L_f|\psi_x| + \nu\max\{\psi_{xx}, 0\} \le 0,
 \qquad 0\le\nu\le 1.
\end{equation*}

Fix $0<a<t$. For either solution $v$, the diffusion function $\varphi(v) = \nu v$ belongs to $L^2((a,t); H^1_{\mathrm{loc}}(\R))$ by parabolic regularity if $\nu>0$ and vanishes if $\nu=0$. The source is bounded. The function $\psi$ is smooth and bounded, is continuous in time with values in $L^1(\R)$, and has integrable first and second spatial derivatives. We may therefore apply the weighted contraction estimate of Endal and Jakobsen~\cite[Definition~2.1 and Corollary~4.3(c)]{EJ2014} on $[a,t]$. We interchange the solutions and add the two positive-part inequalities. We may now let $a\downarrow 0$ for each fixed $\nu$. The local $L^1$ initial trace suffices here since both solutions are bounded and $\varpi\in L^1(\R)$. We obtain
\begin{equation*}
 \int_\R |u^\nu(t) - g_\varepsilon|\varpi\dd x
 \le e^{C_\varpi t}(\varepsilon + tK_\varepsilon).
\end{equation*}
By the triangle inequality,
\begin{equation*}
 \sup_{0\le\nu\le 1}\int_\R |u^\nu(t) - u_{\mathrm{in}}|\varpi\dd x
 \le (1 + e^{C_\varpi t})\varepsilon + t e^{C_\varpi t}K_\varepsilon.
\end{equation*}
Let $t\downarrow 0$ and then $\varepsilon\downarrow 0$ to obtain the weighted limit. Since $\varpi$ has a positive lower bound on each bounded interval, we obtain uniform local $L^1$ continuity at $t=0$.
\end{proof}

\subsection{Convergence of the shock positions and profiles}

We first compare the crossing point $Y^\nu(t)$ of the viscous potentials with the inviscid shock position $X^0(t)$. We then use the estimate for the distance from $Y^\nu(t)$ to the center $X^\nu(t)$ selected by the zero-mass condition.

\begin{lemma}[Convergence of the crossing points]\label{lem:inviscid-crossing-limit}
Let $Y^\nu$ ($\nu>0$) and $X^0$ be the crossing points defined in Lemmas~\ref{lem:shock-softmin} and~\ref{lem:inviscid-shock-stability}, respectively. For every $t\ge T_0$,
\begin{equation}\label{eq:crossing-limit}
 |Y^\nu(t) - X^0(t)| \le \frac{8M_J}{\Delta}\sqrt{\frac{\nu t}{\pi}}.
\end{equation}
\end{lemma}

\begin{proof}
With $F^\nu = P_-^\nu - P_+^\nu$ as in~\eqref{eq:shock-branch-notation}, we have $F^\nu(t, Y^\nu(t)) = F^0(t, X^0(t)) = 0$. Applying the lower bound~\eqref{eq:shock-separated-branches} on the slope in the inviscid case and then using~\eqref{eq:full-potential-limit}, we obtain
\begin{equation*}
 \frac{\Delta}{2}|Y^\nu(t) - X^0(t)|
 \le |F^0(t, Y^\nu(t))|
 \le \|F^\nu(t) - F^0(t)\|_\infty
 \le 4M_J\sqrt{\frac{\nu t}{\pi}}. \qedhere
\end{equation*}
\end{proof}

\begin{lemma}[Convergence of the shock positions and profiles]\label{lem:shock-profile-limit}
Set $C_{\mathcal{S}} = \|\mathcal{S}^1 - \mathcal{S}^0\|_{L^1(\R)} < \infty$. For every finite $T>T_0$ and $0<\nu\le\nu_*$,
\begin{equation}\label{eq:mass-phase-limit}
 \sup_{T_0\le t\le T}|X^\nu(t) - X^0(t)|
 \le C\nu + C\sqrt{\nu T},
\end{equation}
and for every $t\ge T_0$,
\begin{equation}\label{eq:profile-global-l1-limit}
 \bigl\|\mathcal{S}_{X^\nu(t)}^\nu - \mathcal{S}_{X^0(t)}^0\bigr\|_{L^1(\R)}
 \le \nu C_{\mathcal{S}} + \Delta|X^\nu(t) - X^0(t)|.
\end{equation}
Hence $\mathcal{S}_{X^\nu(t)}^\nu - \mathcal{S}_{X^0(t)}^0 \to 0$ in $L^p(\R)$ as $\nu\downarrow0$, uniformly for $t\in[T_0,T]$ whenever $1\le p<\infty$.
\end{lemma}

\begin{proof}
By~\eqref{eq:shock-phase-crossing-distance} and $a^\nu(t)\le 2\delta(t)$, we have $|X^\nu(t) - Y^\nu(t)| \le C\nu\delta(t)$. Together with~\eqref{eq:crossing-limit} this proves~\eqref{eq:mass-phase-limit}. In the profile estimate of Section~\ref{subsec:necessity}, take $b = X^\nu(t) - X^0(t)$ and translate both profiles by $X^0(t)$ to obtain~\eqref{eq:profile-global-l1-limit}. The profile difference tends to zero in $L^1$ uniformly on the given time interval. Since its $L^\infty$ norm is at most $\Delta$, interpolation gives convergence in $L^p(\R)$ for every $1\le p<\infty$.
\end{proof}

\begin{proof}[Proof of Theorem~\ref{thm:vanishing}, parts~\textup{(1)}--\textup{(3)}]
Taking the supremum over $t\in[0,T]$ in~\eqref{eq:full-potential-limit} proves part~\textup{(1)}. For part~\textup{(2)}, fix $T>0$ and choose $R>0$ so that $J_0\subset(-R,R)$. Given $\varepsilon>0$, use Lemma~\ref{lem:uniform-initial-trace} and the triangle inequality to choose $0<\tau<T$ such that
\begin{equation*}
 \sup_{0\le t\le\tau}\|u^\nu(t) - u^0(t)\|_{L^1(-R,R)} < \varepsilon
 \qquad (0<\nu\le 1).
\end{equation*}
Apply Lemma~\ref{lem:positive-time-local-convergence} on $[\tau, T]$. Letting first $\nu\downarrow 0$ and then $\varepsilon\downarrow 0$, we obtain
\begin{equation}\label{eq:full-solution-local-limit}
 \lim_{\nu\downarrow 0}\sup_{0\le t\le T}
 \int_{-R}^R |u^\nu(t,x) - u^0(t,x)|\dd x = 0.
\end{equation}
Interpolating as in Lemma~\ref{lem:positive-time-local-convergence}, we obtain~\eqref{eq:solution-vanishing-main} for every $1\le p<\infty$. The estimates in Lemmas~\ref{lem:inviscid-crossing-limit} and~\ref{lem:shock-profile-limit} prove part~\textup{(3)}.
\end{proof}

\subsection{Limits of almost periodic potentials}

To study the limiting shifts in Theorem~\ref{thm:vanishing}\textup{(4)}, we take $F_-$ and $F_+$ as initial data on the whole line. We show that the two potentials converge to constants as time tends to infinity and determine the inviscid limits of these constants.

\begin{lemma}[Uniform decay of the oscillation]\label{ap:constant-limit}
Let $a\in\R$ and $F\in\mathrm{AP}(\R)\cap W^{1,\infty}(\R)$. For $\nu\ge 0$, let $Z^\nu$ solve
\begin{equation}\label{ap:pure-potential}
 Z_t^\nu + f(a + Z_x^\nu) - f(a) = \nu Z_{xx}^\nu,
 \qquad Z^\nu(0,x) = F(x).
\end{equation}
Then there exist constants $c^\nu\in[\inf F, \sup F]$ such that, for every $\nu_*>0$,
\begin{equation}\label{ap:constant-limit-uniform}
 \lim_{t\to\infty}\sup_{0\le\nu\le\nu_*}
 \|Z^\nu(t,\cdot) - c^\nu\|_\infty = 0.
\end{equation}
In the inviscid case,
\begin{equation}\label{ap:constant-limit-zero}
 c^0 = \inf_{x\in\R} F(x).
\end{equation}
\end{lemma}

\begin{proof}
For $\nu=0$, Panov's theorem~\cite[Theorem~2]{Panov2021} gives uniform convergence to the constant in~\eqref{ap:constant-limit-zero}. Indeed, $F$ is Bohr almost periodic and the Hamiltonian $p\mapsto f(a+p) - f(a)$ is convex, vanishes at $0$ and is not affine in any neighborhood of $0$.

To prove uniformity in $\nu$, put $A_F = \osc F$. By Lemma~\ref{lem:constant-decay},
\begin{equation}\label{ap:range-gradient}
 \inf F \le Z^\nu(t,x) \le \sup F,
 \qquad
 \|Z_x^\nu(t,\cdot)\|_\infty \le \sqrt{\frac{2A_F}{\kappa_0 t}},
 \qquad \nu\ge 0,
\end{equation}
where $Z_x^0$ is understood almost everywhere. By Bohr's characterization~\cite[Theorem~1.3]{Braides1992}, given $\varepsilon>0$ there is an $L_\varepsilon>0$ such that for each $r\in\R$ we can find an $\varepsilon$-almost period $\sigma$ with
\begin{equation}\label{ap:common-periods}
 |r - \sigma| \le L_\varepsilon,
 \qquad
 \|F(\cdot + \sigma) - F\|_\infty \le \varepsilon.
\end{equation}
Translation invariance and comparison (Lemma~\ref{lem:potential}) give
\begin{equation*}
 \|Z^\nu(t, \cdot + \sigma) - Z^\nu(t,\cdot)\|_\infty \le \varepsilon,
 \qquad t\ge 0,\quad \nu\ge 0.
\end{equation*}
Given $x,y\in\R$, take $r = x - y$ in~\eqref{ap:common-periods}. The preceding estimate controls the increment over the almost period, and the gradient bound~\eqref{ap:range-gradient} controls the remaining increment. Taking the supremum gives
\begin{equation}\label{ap:oscillation-bound}
 \osc Z^\nu(t,\cdot)
 \le \varepsilon + L_\varepsilon\sqrt{\frac{2A_F}{\kappa_0 t}}.
\end{equation}
For fixed $F$, neither $A_F$ nor $L_\varepsilon$ depends on $\nu$. For $\nu>0$, comparison with constants shows that the intervals $[\inf_x Z^\nu(t,x),\, \sup_x Z^\nu(t,x)]$ are nested as $t$ increases. Since their lengths tend to zero uniformly in $\nu$, their intersection is a single point $c^\nu$ and $\|Z^\nu(t) - c^\nu\|_\infty \le \osc Z^\nu(t)$. Together with the inviscid case this proves~\eqref{ap:constant-limit-uniform}.
\end{proof}

\begin{lemma}[Continuity at zero viscosity]\label{lem:ap-constant-vanishing}
The limiting constants $c^\nu$ of Lemma~\ref{ap:constant-limit} satisfy $\lim_{\nu\downarrow 0} c^\nu = c^0 = \inf F$.
\end{lemma}

\begin{proof}
Fix $T>0$. Lemma~\ref{lem:potential-vanishing-rate} applied to the initial potential $ax + F(x)$ gives
\begin{equation*}
 \|Z^\nu(T,\cdot) - Z^0(T,\cdot)\|_\infty \le C_{a,F}\sqrt{\nu T},
\end{equation*}
where $C_{a,F} = 2(|a| + \|F'\|_\infty)/\sqrt{\pi}$ is independent of $\nu$ and $T$. The spatial supremum is nonincreasing by comparison with constants. Hence, by Lemma~\ref{ap:constant-limit},
\begin{equation*}
 \inf F \le c^\nu \le \sup_{x\in\R} Z^0(T,x) + C_{a,F}\sqrt{\nu T}.
\end{equation*}
Letting first $\nu\downarrow 0$ and then $T\to\infty$ gives $c^\nu\to c^0$.
\end{proof}

Under~\eqref{ap:tail-assumption}, apply Lemmas~\ref{ap:constant-limit} and~\ref{lem:ap-constant-vanishing} to the solutions $Z_\pm^\nu$ of~\eqref{eq:main-tail-potentials} with initial data $F_\pm$. Denote their limits by $c_\pm^\nu$ and put
\begin{equation*}
 \ell_\nu = \frac{c_+^\nu - c_-^\nu}{\Delta}.
\end{equation*}

\begin{lemma}[Inviscid limit of the shifts determined by the tails]\label{lem:limiting-phase-vanishing}
As $\nu\downarrow 0$, we have $\ell_\nu \to \ell_0 = (\inf F_+ - \inf F_-)/\Delta$ and $\mathcal{S}_{\ell_\nu}^\nu - \mathcal{S}_{\ell_0}^0 \to 0$ in $L^p(\R)$ for every $1\le p<\infty$.
\end{lemma}

\begin{proof}
Lemma~\ref{lem:ap-constant-vanishing} applied to the two pairs $(u_\pm, F_\pm)$ gives $\ell_\nu\to\ell_0$. The $L^1$ estimate of Lemma~\ref{lem:shock-profile-limit} with centers $\ell_\nu$ and $\ell_0$, followed by interpolation, gives convergence of the profiles in $L^p(\R)$.
\end{proof}

To complete the proof of Theorem~\ref{thm:vanishing}\textup{(4)}, it remains to identify $\lim_{t\to\infty}\xi^\nu(t)$ with $\ell_\nu$. In Proposition~\ref{ap:phase-limit} we do so by comparing each correction $W_\pm^\nu$ with the corresponding almost periodic potential $Z_\pm^\nu$.

\section{Long-time behavior of the shock shift}\label{sec:phase}\label{sec:phase-criterion}

We ask when the relative shift $\xi^\nu(t) = X^\nu(t) - st$ has a finite limit. Any position for which the uniform error tends to zero agrees asymptotically with the one given by~\eqref{eq:position-rule}. We characterize convergence in terms of the difference of the two corrections on the line $x=st$ and determine the limit for almost periodic tails. We then derive a sharp expansion under a power bound on the increments of the primitive and give explicit examples for Burgers' equation.

\subsection{Asymptotic uniqueness}

\begin{lemma}[Asymptotic uniqueness of the shock position]\label{lem:phase-uniqueness}
Fix $\nu>0$. If two functions $X(t)$ and $\widetilde{X}(t)$ satisfy
\begin{equation*}
 \bigl\|u^\nu(t) - \mathcal{S}_{X(t)}^\nu\bigr\|_\infty
 + \bigl\|u^\nu(t) - \mathcal{S}_{\widetilde{X}(t)}^\nu\bigr\|_\infty
 \longrightarrow 0
 \qquad \text{as } t\to\infty,
\end{equation*}
then $|X(t) - \widetilde{X}(t)|/\nu \to 0$ as $t\to\infty$. If the two errors tend to zero uniformly for $0<\nu\le\nu_*$, so does $|X(t) - \widetilde{X}(t)|/\nu$. For $\nu=0$ we have $X(t) = \widetilde{X}(t)$ whenever the sum of the two uniform errors for the step profile is strictly less than $\Delta$.
\end{lemma}

\begin{proof}
Put $d(a) = \|\mathcal{S}_a^1 - \mathcal{S}^1\|_\infty$ for $a\in\R$. Strict monotonicity of $\mathcal{S}^1$ gives $d(a)>0$ for $a\neq 0$. Evaluating the difference at the origin, we obtain for every $\varepsilon>0$
\begin{equation*}
 \inf_{|a|\ge\varepsilon} d(a)
 \ge \min\bigl\{\mathcal{S}^1(-\varepsilon) - \mathcal{S}^1(0),\,
 \mathcal{S}^1(0) - \mathcal{S}^1(\varepsilon)\bigr\} > 0.
\end{equation*}
By scaling and the triangle inequality, $\|\mathcal{S}_{X(t)}^\nu - \mathcal{S}_{\widetilde{X}(t)}^\nu\|_\infty = d\bigl((X(t) - \widetilde{X}(t))/\nu\bigr)$ is at most the sum of the two errors. Since the preceding lower bound is independent of $\nu$, both assertions for $\nu>0$ follow. For $\nu=0$, two distinct translates of $r_{\mathrm{in}}$ differ by $\Delta$ on the open interval between their jumps. Their $L^\infty$ distance is therefore $\Delta$.
\end{proof}

\subsection{Convergence of the relative shift}

By Lemma~\ref{lem:phase-uniqueness}, for each fixed $\nu\ge 0$ we need only consider the position $X^\nu(t)$ defined by~\eqref{eq:position-rule}. Recall that $\mathfrak{q}^\nu(t) = \Pi^\nu(t, st)$ by~\eqref{eq:phase-observable}.

\begin{proposition}[A criterion along the line $x=st$]\label{thm:phase-criterion}
Assume $u_- > u_+$, \eqref{eq:uniform-zero-mean} and~\eqref{eq:flux-hypothesis}. Fix $\nu\ge 0$. Then $\xi^\nu(t)$ has a finite limit as $t\to\infty$ if and only if $\mathfrak{q}^\nu(t)$ does. In that case,
\begin{equation}\label{eq:phase-limit-criterion}
 \begin{split}
  X_\infty^\nu = \lim_{t\to\infty}\xi^\nu(t)
  &= -\frac{1}{\Delta}\lim_{t\to\infty}\mathfrak{q}^\nu(t)
   = -\frac{1}{\Delta}\lim_{t\to\infty}\Pi^\nu(t, st)\\
  &= \frac{1}{\Delta}\lim_{t\to\infty}
   \bigl[W_+^\nu(t, st) - W_-^\nu(t, st)\bigr].
 \end{split}
\end{equation}
Similarly, $\xi^\nu$ is bounded for large times if and only if $\mathfrak{q}^\nu$ is.
\end{proposition}

\begin{proof}
By~\eqref{eq:shock-branch-decay}, $\|\partial_x\Pi^\nu(t)\|_\infty \le 2\delta(t)$. For $\nu>0$, identity~\eqref{eq:shock-phase-identity} expresses $-\Delta\xi^\nu(t)$ as the average of $\Pi^\nu(t, X^\nu(t) + z)$ with respect to $\rho^\nu(z)\dd z$. Using $|X^\nu(t) + z - st| \le |\xi^\nu(t)| + |z|$ and the first absolute moment $\int_\R |z|\rho^\nu(z)\dd z = C_g\nu$ from~\eqref{eq:shock-kernel-moments}, we obtain
\begin{equation}\label{eq:phase-observable-error}
 \bigl|\Delta\xi^\nu(t) + \mathfrak{q}^\nu(t)\bigr|
 \le 2\delta(t)\bigl(|\xi^\nu(t)| + C_g\nu\bigr).
\end{equation}
For $\nu=0$, the identity $-\Delta\xi^0(t) = \Pi^0(t, X^0(t))$ at the crossing point gives the same bound without the term $C_g\nu$. For $t$ so large that $2\delta(t)\le\Delta/2$, we can absorb the term involving the shift into the left-hand side and obtain
\begin{equation*}
 |\xi^\nu(t)|
 \le \frac{2}{\Delta}|\mathfrak{q}^\nu(t)| + \frac{4C_g}{\Delta}\nu\delta(t).
\end{equation*}
Conversely, if $\xi^\nu$ is bounded for large times, so is $\mathfrak{q}^\nu$ by~\eqref{eq:phase-observable-error}. Thus if either quantity has a finite limit, both are bounded for large times. For fixed $\nu$ the right-hand side of~\eqref{eq:phase-observable-error} then tends to zero as $t\to\infty$. This proves~\eqref{eq:phase-limit-criterion}.
\end{proof}

If the shift is unbounded, $\delta(t)\to 0$ alone gives no control of the product $2\delta(t)|\xi^\nu(t)|$ in~\eqref{eq:phase-observable-error}. We estimate this term in Section~\ref{sec:sharp-shift}.

\subsubsection{A criterion in terms of the initial data for Burgers' equation}

\begin{proposition}[The Cole--Hopf and Hopf--Lax formulas]\label{prop:burgers-phase-ratio}
Let $h\in\mathcal{U}$ and $f(q) = q^2/2$. Put $a = \Delta/2$, so that $u_- = s + a$ and $u_+ = s - a$. For $\nu>0$, define
\begin{equation*}
 G_{\nu t} = \Gamma_{\nu t},
 \qquad
 \mathcal{Z}^\nu(t,z) = \int_\R G_{\nu t}(z - y)
 e^{-H_{\mathrm{in}}(y)/(2\nu)}\dd y.
\end{equation*}
Then $\xi^\nu(t)$ converges to a finite limit as $t\to\infty$ if and only if
\begin{equation}\label{eq:burgers-ratio-limit}
 \lim_{t\to\infty}\frac{\mathcal{Z}^\nu(t, -at)}{\mathcal{Z}^\nu(t, at)} = r_\nu
 \qquad\text{for some } r_\nu\in(0,\infty),
\end{equation}
in which case $\lim_{t\to\infty}\xi^\nu(t) = (2\nu/\Delta)\log r_\nu$. For $\nu=0$, define
\begin{equation*}
 \mathcal{Z}^0(t,z) = \inf_{y\in\R}\left\{H_{\mathrm{in}}(y) + \frac{(z - y)^2}{2t}\right\}.
\end{equation*}
Then $\xi^0(t)$ has a finite limit if and only if $\mathcal{Z}^0(t, -at) - \mathcal{Z}^0(t, at)$ does. The limiting shift is $-1/\Delta$ times the limit of this difference.
\end{proposition}

\begin{proof}
Since $|H_{\mathrm{in}}(y)|\le m|y|$, the infimum defining $\mathcal{Z}^0$ is attained. For $\nu>0$ the Cole--Hopf datum is bounded above by $e^{m|y|/(2\nu)}$. Its Gaussian convolution $\mathcal{Z}^\nu$ is finite, strictly positive and smooth for $t>0$. It solves the heat equation and converges locally uniformly to $e^{-H_{\mathrm{in}}/(2\nu)}$ as $t\downarrow 0$. The Lipschitz bound on $H_{\mathrm{in}}$ gives $\mathcal{Z}^\nu(t, z+d) \le e^{m|d|/(2\nu)}\mathcal{Z}^\nu(t,z)$ for every $d\in\R$. Thus $-2\nu\log\mathcal{Z}^\nu$ is $m$-Lipschitz in space. The Cole--Hopf transformation~\cite{Cole1951} and a Galilean shift at speed $u_\pm$ give solutions in the uniqueness class of Lemma~\ref{lem:potential}. Hence
\begin{equation*}
 W_\pm^\nu(t,x) = -2\nu\log\mathcal{Z}^\nu(t, x - u_\pm t).
\end{equation*}
At $x = st$ this gives $\mathfrak{q}^\nu(t) = -2\nu\log\bigl[\mathcal{Z}^\nu(t,-at)/\mathcal{Z}^\nu(t,at)\bigr]$. Proposition~\ref{thm:phase-criterion} proves the assertion for $\nu>0$. For $\nu=0$ we have $W_\pm^0(t,x) = \mathcal{Z}^0(t, x - u_\pm t)$ by the Hopf--Lax formula, and the conclusion follows from Proposition~\ref{thm:phase-criterion}.
\end{proof}

\subsubsection{Explicit criteria for uniformly convex fluxes}

The Hopf--Lax formula gives a criterion for every $h\in\mathcal U$ when $\nu=0$. For fixed $\nu>0$, suppose the primitive is bounded and the perturbation tends to zero at both ends of the line. We show that the quadratic Taylor polynomials of $f$ at the two end states determine the shift up to an $o(1)$ error.

\begin{proposition}[Convergence of the relative shift in terms of the initial data]\label{prop:initial-shift-criteria}
Assume $u_->u_+$, $h\in L^\infty(\R)$, and~\eqref{eq:flux-hypothesis}. Write $H=H_{\mathrm{in}}$ and, for $\sigma\in\{-,+\}$, let
\begin{equation*}
 z_\sigma(t)=(s-f'(u_\sigma))t,
 \qquad G_\sigma(p)=f(u_\sigma+p)-f(u_\sigma)-f'(u_\sigma)p.
\end{equation*}
Thus $z_-(t)=-a_-t$ and $z_+(t)=a_+t$ in the notation of~\eqref{eq:incoming-mass}.
\begin{enumerate}
 \item Suppose $\nu=0$ and $h\in\mathcal U$. Let $G_\sigma^*(v)=\sup_{p\in\R}\{vp-G_\sigma(p)\}$ and set
 \begin{equation*}
  \mathcal F_\sigma(t)=\min_{y\in\R}
  \left\{H(y)+tG_\sigma^*\!\left(\frac{z_\sigma(t)-y}{t}\right)\right\}.
 \end{equation*}
 Then $\xi^0(t)$ converges to a finite limit if and only if
 \begin{equation*}
  \lim_{t\to\infty}\bigl[\mathcal F_+(t)-\mathcal F_-(t)\bigr]=\ell
  \qquad\text{for some }\ell\in\R.
 \end{equation*}
 In that case, $X_\infty^0=\ell/\Delta$.

 \item Fix $\nu>0$ and assume that
 \begin{equation*}
  H\in L^\infty(\R),
  \qquad \lim_{R\to\infty}\esssup_{|x|\ge R}|h(x)|=0.
 \end{equation*}
 Let $k_\sigma=f''(u_\sigma)$ and set
 \begin{equation*}
  \mathcal Z_\sigma^\nu(t)=
  \int_\R \Gamma_{\nu t}(z_\sigma(t)-y)
  \exp\!\left(-\frac{k_\sigma H(y)}{2\nu}\right)\dd y.
 \end{equation*}
 Then $\xi^\nu(t)$ converges to a finite limit if and only if
 \begin{equation*}
  \lim_{t\to\infty}
  \frac{(\mathcal Z_-^\nu(t))^{1/k_-}}{(\mathcal Z_+^\nu(t))^{1/k_+}}
  =r_\nu\qquad\text{for some }r_\nu\in(0,\infty).
 \end{equation*}
 In that case, $X_\infty^\nu=(2\nu/\Delta)\log r_\nu$.
\end{enumerate}
\end{proposition}

\begin{proof}
Fix $\sigma\in\{-,+\}$ and write $G=G_\sigma$, $z(t)=z_\sigma(t)$. In the frame moving at speed $f'(u_\sigma)$, the potential $Z(t,x)=W_\sigma^\nu(t,x+f'(u_\sigma)t)$ satisfies
\begin{equation*}
 Z_t+G(Z_x)=\nu Z_{xx},\qquad Z(0)=H,\qquad W_\sigma^\nu(t,st)=Z(t,z(t)).
\end{equation*}
For $\nu=0$, the Hopf--Lax formula gives $Z(t,z(t))=\mathcal F_\sigma(t)$. The minimum is attained since $H$ is Lipschitz and $G^*(v)\ge v^2/(2K_0)$ by~\eqref{eq:extended-flux}. Part~\textup{(1)} now follows from Proposition~\ref{thm:phase-criterion}.

In part~\textup{(2)}, boundedness of $H$ implies $h\in\mathcal U$ by Lemma~\ref{lem:uzm-classes}. Put $k=k_\sigma$ and denote by $S(t)F$ the solution at time $t$ with Hamiltonian $G$ and initial datum $F$. For the quadratic Hamiltonian $bp^2/2$ with $b>0$, the Cole--Hopf formula gives
\begin{equation*}
 Q_b(t)F=-\frac{2\nu}{b}\log\bigl(\Gamma_{\nu t}*e^{-bF/(2\nu)}\bigr).
\end{equation*}
For bounded Lipschitz $F$, comparison with constants gives $\|Q_k(t)F\|_\infty\le\|F\|_\infty$. The identity $Q_b(t)F=(k/b)Q_k(t)((b/k)F)$ and~\eqref{eq:potential-comparison} imply
\begin{equation*}
 \|Q_b(t)F-Q_k(t)F\|_\infty
 \le \frac{2|b-k|}{b}\|F\|_\infty,\qquad t\ge0.
\end{equation*}

For $R>0$, put $H_R(x)=H(\max\{x,R\})$ if $\sigma=+$ and $H_R(x)=H(\min\{x,-R\})$ if $\sigma=-$. Then $\|H_R\|_\infty\le\|H\|_\infty$ and $m_R:=\|H_R'\|_\infty\to0$ as $R\to\infty$. For each fixed $R$, Lemma~\ref{ap:tail-matching} below gives
\begin{equation*}
 |(S(t)H-S(t)H_R)(z(t))|
 +|(Q_k(t)H-Q_k(t)H_R)(z(t))|\longrightarrow0
 \qquad(t\to\infty).
\end{equation*}
We take $a=0$ and use the fluxes $G_\sigma$ and $p\mapsto kp^2/2$, both with derivative zero at $0$. The speed $s-f'(u_\sigma)$ has sign $\sigma$, and $H_R=H$ at the corresponding end.

Taylor's formula gives, for all sufficiently large $R$ and $|p|\le m_R$,
\begin{equation*}
 \frac{k-\eta_R}{2}p^2\le G(p)\le\frac{k+\eta_R}{2}p^2,
 \qquad \eta_R=Cm_R<k/2.
\end{equation*}
Comparison with translates preserves the Lipschitz bound $m_R$. Hence $Q_{k+\eta_R}(t)H_R$ and $Q_{k-\eta_R}(t)H_R$ are a subsolution and a supersolution, respectively, of the equation for $Z$. Comparison and the estimate for $Q_b(t)$ give
\begin{equation*}
 \|S(t)H_R-Q_k(t)H_R\|_\infty
 \le \frac{4\eta_R}{k}\|H\|_\infty,\qquad t\ge0.
\end{equation*}
Take the upper limit as $t\to\infty$ along $x=z(t)$ and then let $R\to\infty$. This gives
\begin{equation*}
 W_\sigma^\nu(t,st)=(Q_k(t)H)(z(t))+o(1)
 =-\frac{2\nu}{k_\sigma}\log\mathcal Z_\sigma^\nu(t)+o(1).
\end{equation*}
We have $|\xi^\nu(t)|\le\osc H/\Delta$ for large $t$ by~\eqref{eq:position-rule} and comparison with constants. Thus \eqref{eq:phase-observable-error} gives
\begin{equation*}
 \xi^\nu(t)=\frac{2\nu}{\Delta}
 \log\frac{(\mathcal Z_-^\nu(t))^{1/k_-}}{(\mathcal Z_+^\nu(t))^{1/k_+}}+o(1).
\end{equation*}
This proves part~\textup{(2)}.
\end{proof}

\subsection{Almost periodic tails of the primitive}\label{sec:phase-convergence}\label{ap:sec-convergence}

Write $H=H_{\mathrm{in}}$ and assume~\eqref{ap:tail-assumption} except in Lemma~\ref{ap:tail-matching}. To apply Proposition~\ref{thm:phase-criterion}, we compare each correction $W_\pm^\nu$, initially $H$, with the almost periodic potential $Z_\pm^\nu$, initially $F_\pm$. Near $x=st$ the sign of $f'(u_\pm) - s$ determines which tail of the initial datum governs the asymptotics.

\subsubsection{Matching along the line $x=st$}

\begin{lemma}[Comparison for initial data that agree asymptotically at one end]\label{ap:tail-matching}
Let $a, s\in\R$ and let $G, F\in W^{1,\infty}(\R)$ be bounded. For $\nu\ge 0$, let $W^\nu$ and $Z^\nu$ solve~\eqref{ap:pure-potential} with initial data $G$ and $F$, respectively. Fix $\nu_*>0$. If
\begin{equation*}
 f'(a) > s
 \qquad\text{and}\qquad
 \lim_{x\to-\infty}\bigl(G(x) - F(x)\bigr) = 0,
\end{equation*}
then, for every $R>0$,
\begin{equation}\label{ap:matching-conclusion}
 \lim_{t\to\infty}\sup_{0\le\nu\le\nu_*}
 \sup_{|x - st|\le R}\bigl|W^\nu(t,x) - Z^\nu(t,x)\bigr| = 0.
\end{equation}
The same conclusion holds if $f'(a) < s$ and $\lim_{x\to+\infty}(G(x) - F(x)) = 0$.
\end{lemma}

\begin{proof}
We may assume $f'(a)>s$, since reflection $x\mapsto -x$ replaces $(f(q), a, s)$ by $(f(-q), -a, -s)$ and interchanges the two tails. Put $q^\nu = W^\nu - Z^\nu$ for $\nu\ge 0$. For $0<\nu\le\nu_*$, define the drift
\begin{equation*}
 b^\nu(t,x) = \int_0^1 f'\bigl(a + Z_x^\nu(t,x) + \theta q_x^\nu(t,x)\bigr)\dd\theta,
\end{equation*}
so that the difference of the two equations reads
\begin{equation}\label{ap:difference-equation}
 q_t^\nu + b^\nu q_x^\nu = \nu q_{xx}^\nu.
\end{equation}
Set $L_0 = \max\{\|G'\|_\infty, \|F'\|_\infty\}$, $M_b = \max_{|p|\le L_0}|f'(a+p)|$ and $Q = 1 + \|G - F\|_\infty$. The maximum principle for derivatives and comparison for potentials give $|b^\nu|\le M_b$ and $|q^\nu|\le Q$, respectively.

The condition at the left end persists at each fixed time $T>0$, uniformly in $\nu$. Indeed, given $\varepsilon>0$, choose $R_0>0$ so that $|G(x) - F(x)|\le\varepsilon$ for $x\le -R_0$. For $\lambda>0$, put
\begin{equation*}
 \Phi_0(t,x) = \varepsilon + Q\exp\bigl\{\lambda[x + R_0 + (M_b + \nu_*\lambda)t]\bigr\}.
\end{equation*}
We have $|q^\nu(0,x)|\le\Phi_0(0,x)$ and
\begin{equation*}
 (\partial_t + b^\nu\partial_x - \nu\partial_{xx})\Phi_0
 = \lambda\bigl[M_b + b^\nu + (\nu_* - \nu)\lambda\bigr](\Phi_0 - \varepsilon) \ge 0.
\end{equation*}
Comparison applied to $\pm q^\nu$ gives $|q^\nu|\le\Phi_0$. Fix $T$ and let $x\to-\infty$, then $\varepsilon\downarrow 0$. We obtain
\begin{equation}\label{ap:finite-time-tail}
 \lim_{R\to\infty}\sup_{0<\nu\le\nu_*}
 \sup_{x\le -R}|q^\nu(T,x)| = 0.
\end{equation}
In both comparisons on $\R$ we may add $\gamma e^{C_0 t}(1 + x^2)$ to the barrier, with $\gamma>0$ and $C_0 > M_b + |s| + 2\nu_*$. Since $2|x|\le 1+x^2$, this term is a strict supersolution for any drift bounded in absolute value by $M_b + |s|$. We compare on large finite intervals and let $\gamma\downarrow 0$.

By~\eqref{eq:constant-bp-decay}, $\|W_x^\nu(t)\|_\infty + \|Z_x^\nu(t)\|_\infty \le Ct^{-1/2}$. Since $f'(a) > s$, we can choose $\eta>0$ and $T>0$ independently of $\nu$ so that
\begin{equation*}
 b^\nu(t,x) - s \ge 2\eta,
 \qquad t\ge T.
\end{equation*}
In the moving frame $z = x - st$, put $\widetilde{q}^\nu(t,z) = q^\nu(t, z+st)$. Given $\varepsilon>0$, use~\eqref{ap:finite-time-tail} to choose $L>0$ so that $|\widetilde{q}^\nu(T,z)|\le\varepsilon$ for $z\le -L$ and $0<\nu\le\nu_*$. Taking $0<\lambda\le\eta/(2\nu_*)$ and setting
\begin{equation*}
 \Phi_-(t,z) = \varepsilon + Q\exp\bigl\{\lambda[z + L - \eta(t - T)]\bigr\},
\end{equation*}
we obtain
\begin{equation*}
 \bigl[\partial_t + (b^\nu(t, z+st) - s)\partial_z - \nu\partial_{zz}\bigr]\Phi_-
 \ge \lambda(\eta - \nu\lambda)(\Phi_- - \varepsilon) \ge 0.
\end{equation*}
Comparison on $[T,\infty)\times\R$ gives, for $|z|\le R$,
\begin{equation}\label{ap:moving-barrier}
 |\widetilde{q}^\nu(t,z)|
 \le \varepsilon + Q\exp\bigl\{\lambda[R + L - \eta(t - T)]\bigr\}.
\end{equation}
For fixed $t$, Lemma~\ref{lem:potential-vanishing-rate} applied to $ax + G(x)$ and $ax + F(x)$ gives $q^\nu(t,\cdot)\to q^0(t,\cdot)$ uniformly on $\R$. Hence~\eqref{ap:moving-barrier} holds also for $\nu=0$. Letting $t\to\infty$ and then $\varepsilon\downarrow 0$ proves~\eqref{ap:matching-conclusion}.
\end{proof}

\subsubsection{The limiting shift}

\begin{proposition}[Limiting shifts for almost periodic tails]\label{ap:phase-limit}
Assume~\eqref{eq:flux-hypothesis}, $u_- > u_+$, and~\eqref{ap:tail-assumption}. Then $H_{\mathrm{in}}$ is bounded, so $h\in\mathcal{U}$. The limits in~\eqref{eq:main-limit-phase-notation} exist, are finite and satisfy
\begin{equation}\label{ap:limit-phase-definition}
 X_\infty^\nu = \frac{c_+^\nu - c_-^\nu}{\Delta},
 \qquad \nu\ge 0.
\end{equation}
For every $\nu_*>0$,
\begin{equation}\label{ap:phase-limit-uniform}
 \lim_{t\to\infty}\sup_{0\le\nu\le\nu_*}
 \bigl|X^\nu(t) - st - X_\infty^\nu\bigr| = 0,
\end{equation}
where for $\nu=0$ the limiting shift is given by~\eqref{eq:main-tail-phase-formula}. For each fixed $\nu>0$,
\begin{equation}\label{ap:fixed-profile-limit}
 \bigl\|u^\nu(t) - \mathcal{S}_{st+X_\infty^\nu}^\nu\bigr\|_\infty
 \le \bigl\|u^\nu(t) - \mathcal{S}_{X^\nu(t)}^\nu\bigr\|_\infty
 + \frac{\|(\mathcal{S}^1)'\|_\infty}{\nu}|\xi^\nu(t) - X_\infty^\nu|
 \longrightarrow 0
 \qquad (t\to\infty).
\end{equation}
\end{proposition}

\begin{proof}
Fix $\nu_*>0$. Since $f'(u_+) < s < f'(u_-)$, Lemma~\ref{ap:tail-matching} applies with $(a,G,F) = (u_-, H, F_-)$ on the left and $(u_+, H, F_+)$ on the right. Combining these comparisons with Lemma~\ref{ap:constant-limit}, we obtain for every $R>0$
\begin{equation}\label{ap:branches-near-shock}
 \lim_{t\to\infty}\sup_{0\le\nu\le\nu_*}
 \sup_{|x - st|\le R}\bigl|W_\pm^\nu(t,x) - c_\pm^\nu\bigr| = 0.
\end{equation}
Since $H$ is bounded, the proof of~\eqref{eq:shock-bp-rate} gives $|\xi^\nu(t)|\le\osc H/\Delta$ for $t\ge T_0$ and $0\le\nu\le\nu_*$. With $\ell_\nu = (c_+^\nu - c_-^\nu)/\Delta$ as in Lemma~\ref{lem:limiting-phase-vanishing}, we deduce from~\eqref{eq:phase-observable-error} that
\begin{equation*}
 \Delta|\xi^\nu(t) - \ell_\nu|
 \le 2\delta(t)\left(\frac{\osc H}{\Delta} + C_g\nu_*\right)
 + \sum_{\sigma\in\{-,+\}}\bigl|W_\sigma^\nu(t, st) - c_\sigma^\nu\bigr|.
\end{equation*}
By~\eqref{eq:shock-modulus-limits} and~\eqref{ap:branches-near-shock}, the right-hand side tends to zero uniformly for $0\le\nu\le\nu_*$. This proves~\eqref{ap:limit-phase-definition} and~\eqref{ap:phase-limit-uniform}. Lemma~\ref{ap:constant-limit} gives $c_\pm^0 = \inf F_\pm$. For fixed $\nu>0$, \eqref{ap:fixed-profile-limit} follows by the triangle inequality and~\eqref{eq:shock-scaling}. The two errors tend to zero by~\eqref{eq:shock-main-convergence} and~\eqref{ap:phase-limit-uniform}, respectively.
\end{proof}

\begin{proof}[Completion of the proof of Theorem~\ref{thm:vanishing}]
Proposition~\ref{ap:phase-limit} gives $X_\infty^\nu = \ell_\nu$ for every $\nu\ge 0$. Both assertions of part~\textup{(4)} now follow from Lemma~\ref{lem:limiting-phase-vanishing}.
\end{proof}

\paragraph{Independence of the flux extension.}
Under~\eqref{ap:tail-assumption}, the relative density of almost periods in~\eqref{ap:common-periods} allows us to choose $\sigma_n\to-\infty$ with $\|F_-(\cdot + \sigma_n) - F_-\|_\infty \le 1/n$. For fixed $x<y$, the interval $[x+\sigma_n, y+\sigma_n]$ moves to $-\infty$, where $H_{\mathrm{in}} - F_-\to 0$. Hence
\begin{equation*}
 F_-(y) - F_-(x)
 = \lim_{n\to\infty}\int_{x+\sigma_n}^{y+\sigma_n}
 \bigl(u_{\mathrm{in}}(z) - u_-\bigr)\dd z.
\end{equation*}
It follows that
\begin{equation*}
 (\underline{u} - u_-)(y - x)
 \le F_-(y) - F_-(x)
 \le (\overline{u} - u_-)(y - x),
\end{equation*}
so $u_- + F_-'\in I$ almost everywhere. Almost periods tending to $+\infty$ give $u_+ + F_+'\in I$ almost everywhere by the same argument. The maximum principle keeps $u_\pm + \partial_x Z_\pm^\nu$ in $I$. Thus the potentials $Z_\pm^\nu$, the constants $c_\pm^\nu$ and the limiting shifts $X_\infty^\nu$ are independent of the extension of the flux outside $I$.

\begin{corollary}[Vanishing viscosity uniformly in time]\label{cor:uniform-time}
Under~\eqref{ap:tail-assumption} and the hypotheses of Theorem~\ref{thm:shock}, for every $1\le p<\infty$,
\begin{equation}\label{eq:uniform-time-phase}
 \lim_{\nu\downarrow 0}\sup_{t\ge T_0}
 \Bigl(|X^\nu(t) - X^0(t)|
 + \bigl\|\mathcal{S}_{X^\nu(t)}^\nu - \mathcal{S}_{X^0(t)}^0\bigr\|_{L^p(\R)}\Bigr) = 0.
\end{equation}
For every bounded interval $J_0\subset\R$ we also have
\begin{equation}\label{eq:uniform-time-solution}
 \lim_{\nu\downarrow 0}\sup_{t\ge 0}
 \bigl\|u^\nu(t) - u^0(t)\bigr\|_{L^p(J_0)} = 0.
\end{equation}
\end{corollary}

\begin{proof}
Given $\varepsilon>0$, use~\eqref{ap:phase-limit-uniform} to choose $T>T_0$ so that $|\xi^\nu(t) - X_\infty^\nu| < \varepsilon$ for all $t\ge T$ and $0\le\nu\le\nu_*$. Then
\begin{equation*}
 \sup_{t\ge T}|X^\nu(t) - X^0(t)|
 \le 2\varepsilon + |X_\infty^\nu - X_\infty^0|.
\end{equation*}
On $[T_0, T]$ we use~\eqref{eq:phase-vanishing-main}. Letting first $\nu\downarrow 0$ and then $\varepsilon\downarrow 0$, we obtain uniform convergence of the positions by~\eqref{ap:phase-zero-limit}. Since $|\mathcal{S}_{X^\nu(t)}^\nu - \mathcal{S}_{X^0(t)}^0|^p \le \Delta^{p-1}|\mathcal{S}_{X^\nu(t)}^\nu - \mathcal{S}_{X^0(t)}^0|$, the $L^1$ estimate~\eqref{eq:profile-global-l1-limit} gives~\eqref{eq:uniform-time-phase}.

Increasing $T$ if necessary, we may assume by~\eqref{eq:shock-main-convergence} that $u^\nu(t)$ and $u^0(t)$ differ from their respective profiles by at most $\varepsilon$ in $L^\infty(\R)$ for all $t\ge T$. Together these errors contribute at most $2|J_0|^{1/p}\varepsilon$ in $L^p(J_0)$. Applying~\eqref{eq:uniform-time-phase} on $[T,\infty)$ and~\eqref{eq:solution-vanishing-main} on $[0,T]$ proves~\eqref{eq:uniform-time-solution}.
\end{proof}

\begin{remark}\label{ap:fixed-profile-scope}
Replacing $X^\nu(t)$ by $st + X_\infty^\nu$ introduces a factor $\nu^{-1}$ through the Lipschitz constant of $\mathcal{S}^\nu$. Thus~\eqref{ap:phase-limit-uniform} alone does not imply a uniform-in-$\nu$ estimate in~\eqref{ap:fixed-profile-limit}. At $\nu=0$ the distance between two distinct translates of the step function is $\Delta$ in $L^\infty(\R)$.
\end{remark}

\subsubsection{The limiting shift for Burgers' equation}

\begin{proposition}[Representation by Bohr means]\label{prop:burgers-ap-phase-formula}
Assume the hypotheses of Proposition~\ref{ap:phase-limit} and take $f(q) = q^2/2$ on the whole of $\R$, also in the auxiliary equations. Then for $\sigma\in\{-,+\}$ and $\nu>0$,
\begin{equation}\label{eq:burgers-ap-constant}
 c_\sigma^\nu = -2\nu\log\mathcal{M}\!\left(e^{-F_\sigma/(2\nu)}\right),
\end{equation}
where $\mathcal{M}$ denotes the Bohr mean defined in Section~\ref{subsec:phase-assumptions}. For each fixed $\nu>0$ the ratio in~\eqref{eq:burgers-ratio-limit} tends to
\begin{equation}\label{eq:burgers-ap-phase-formula}
 r_\nu = \exp\!\left(\frac{\Delta X_\infty^\nu}{2\nu}\right)
 = \frac{\mathcal{M}\!\left(e^{-F_-/(2\nu)}\right)}{\mathcal{M}\!\left(e^{-F_+/(2\nu)}\right)}.
\end{equation}
\end{proposition}

\begin{proof}
Fix $\sigma\in\{-,+\}$ and $\nu>0$. With $Z_\sigma^\nu$ from~\eqref{eq:main-tail-potentials}, set
\begin{equation*}
 E_\sigma^\nu(x) = e^{-F_\sigma(x)/(2\nu)},
 \qquad
 \Theta_\sigma^\nu(t,x) = e^{-Z_\sigma^\nu(t,x)/(2\nu)}.
\end{equation*}
Uniform polynomial approximation of the exponential on $[\inf F_\sigma,\sup F_\sigma]$ shows that $E_\sigma^\nu$ belongs to $\mathrm{AP}(\R)$. It is also bounded away from zero. The heat representation in the proof of Proposition~\ref{prop:burgers-phase-ratio} gives
\begin{equation}\label{eq:burgers-ap-heat-representation}
 \Theta_\sigma^\nu(t,x)
 = \int_\R G_{\nu t}(y)\,E_\sigma^\nu(x - u_\sigma t - y)\dd y.
\end{equation}
By uniform continuity of $E_\sigma^\nu$ and Gaussian decay, the integral is a uniform limit of finite linear combinations of translates of $E_\sigma^\nu$. Hence $\Theta_\sigma^\nu(t,\cdot)\in\mathrm{AP}(\R)$. Continuity and translation invariance of $\mathcal{M}$ give
\begin{equation}\label{eq:burgers-ap-mean-conservation}
 \mathcal{M}\bigl(\Theta_\sigma^\nu(t,\cdot)\bigr)
 = \int_\R G_{\nu t}(y)\,
 \mathcal{M}\bigl(E_\sigma^\nu(\cdot - u_\sigma t - y)\bigr)\dd y
 = \mathcal{M}(E_\sigma^\nu).
\end{equation}
By Lemma~\ref{ap:constant-limit}, $\Theta_\sigma^\nu(t,\cdot)\to e^{-c_\sigma^\nu/(2\nu)}$ uniformly on $\R$ as $t\to\infty$. Passing to the limit in~\eqref{eq:burgers-ap-mean-conservation} and taking logarithms gives~\eqref{eq:burgers-ap-constant}. Substitution in~\eqref{ap:limit-phase-definition} yields~\eqref{eq:main-burgers-phase-formula}, and Proposition~\ref{prop:burgers-phase-ratio} then implies~\eqref{eq:burgers-ap-phase-formula}.
\end{proof}

The relative shift converges uniformly for $0\le\nu\le\nu_*$ by~\eqref{ap:phase-limit-uniform}. For the ratio in~\eqref{eq:burgers-ratio-limit} we assert convergence only for fixed $\nu>0$. For given initial data,~\eqref{ap:tail-assumption} determines $F_\pm$ uniquely. Indeed, the difference of two candidates is almost periodic and tends to zero at one end of the line, so it vanishes identically by~\eqref{ap:common-periods}. Now consider a second datum with the same end states whose perturbation has primitive asymptotic to $F_\pm + b_\pm$ as $x\to\pm\infty$, with $b_\pm\in\R$. The corresponding potentials and constants are $Z_\pm^\nu + b_\pm$ and $c_\pm^\nu + b_\pm$. Hence $X_\infty^\nu$ changes by $(b_+ - b_-)/\Delta$ under the same normalization~\eqref{eq:shock-normalization}.

\subsubsection{Almost periodic perturbations with bounded primitives}

We give a sufficient condition for~\eqref{ap:tail-assumption} in terms of the perturbation $h$.

\begin{corollary}[Almost periodic tails with integrable remainders]\label{prop:tails}
Let $w_-, w_+ \in \mathrm{AP}(\R)$ satisfy
\begin{equation*}
 A_\pm(x) = \int_0^x w_\pm(y)\dd y \in L^\infty(\R).
\end{equation*}
Let $e_-\in L^\infty((-\infty,0))\cap L^1((-\infty,0))$ and $e_+\in L^\infty((0,\infty))\cap L^1((0,\infty))$, and define
\begin{equation*}
 u_{\mathrm{in}}(x) = u_- + w_-(x) + e_-(x) \quad (x<0),
 \qquad
 u_{\mathrm{in}}(x) = u_+ + w_+(x) + e_+(x) \quad (x>0).
\end{equation*}
If~\eqref{eq:flux-hypothesis} holds for this datum, then Proposition~\ref{ap:phase-limit} applies with
\begin{equation*}
 F_-(x) = A_-(x) - \int_{-\infty}^0 e_-(y)\dd y,
 \qquad
 F_+(x) = A_+(x) + \int_0^\infty e_+(y)\dd y.
\end{equation*}
\end{corollary}

By the Bohl--Bohr theorem~\cite[p.~17]{BasitPryde}, the bounded primitives $A_\pm$ belong to $\mathrm{AP}(\R)$. They are globally Lipschitz since $w_\pm$ are bounded. Integrating $e_\pm$ on the respective half-lines gives~\eqref{ap:tail-assumption}, so Proposition~\ref{ap:phase-limit} applies. The frequencies and amplitudes at $-\infty$ and $+\infty$ may differ, and the integrable remainders may have nonzero total mass.

\subsubsection{Quasiperiodic perturbations}

For quasiperiodic perturbations the boundedness of the primitives in Corollary~\ref{prop:tails} follows from a summability condition on the Fourier coefficients. Fix an integer $d\ge 1$ and let
\begin{equation*}
 \T^d := \R^d/(2\pi\Z)^d,
 \qquad
 \omega\in\R^d,
 \qquad
 \vartheta\in\T^d,
 \qquad
 U\in C(\T^d;\R),
\end{equation*}
where $\omega$ is the frequency vector and $\vartheta$ the phase. Addition on $\T^d$ is taken modulo $2\pi\Z^d$. Put
\begin{equation}\label{eq:qp-form}
 w(x) = U(\omega x + \vartheta),
 \qquad x\in\R.
\end{equation}
Approximating $U$ uniformly by trigonometric polynomials on $\T^d$, we see that $w\in\mathrm{AP}(\R)$. For $k\in\Z^d$, write
\begin{equation*}
 \widehat{U}(k) = (2\pi)^{-d}\int_{\T^d} U(\theta)\,e^{-ik\cdot\theta}\dd\theta.
\end{equation*}

\begin{proposition}[Bounded primitives of quasiperiodic perturbations]\label{prop:qp-primitive}
Suppose that $\widehat{U}(0) = 0$ and $k\cdot\omega\neq 0$ for every $k\in\Z^d\setminus\{0\}$. If
\begin{equation}\label{eq:qp-summability}
 \sum_{k\in\Z^d\setminus\{0\}}|\widehat{U}(k)|
 \left(1 + \frac{1}{|k\cdot\omega|}\right) < \infty,
\end{equation}
then the function in~\eqref{eq:qp-form} has a bounded primitive.
\end{proposition}

\begin{proof}
Under~\eqref{eq:qp-summability}, the Fourier series
\begin{equation*}
 \mathcal{P}(\theta) = \sum_{k\neq 0}\frac{\widehat{U}(k)}{i\,k\cdot\omega}\,e^{ik\cdot\theta}
\end{equation*}
converges absolutely and uniformly on $\T^d$. Its sum is continuous and, by conjugate symmetry, real. Along $x\mapsto\omega x + \vartheta$ we may differentiate term by term, since the differentiated series converges absolutely and uniformly. Its sum is $U(\omega x + \vartheta)$ by uniqueness of Fourier coefficients. Hence
\begin{equation*}
 \int_0^x w(y)\dd y = \mathcal{P}(\omega x + \vartheta) - \mathcal{P}(\vartheta),
\end{equation*}
which is bounded on $\R$.
\end{proof}

\begin{corollary}[Diophantine frequencies]\label{cor:qp-diophantine}
Suppose there exist constants $\gamma>0$ and $\tau\ge 0$ such that
\begin{equation*}
 |k\cdot\omega| \ge \gamma|k|^{-\tau},
 \qquad k\in\Z^d\setminus\{0\},
\end{equation*}
and let $U\in H^r(\T^d;\R)$ satisfy $\widehat{U}(0) = 0$ with $r > \tau + d/2$. With the continuous representative of $U$, the function in~\eqref{eq:qp-form} satisfies the hypotheses of Proposition~\ref{prop:qp-primitive}.
\end{corollary}

\begin{proof}
By the Cauchy--Schwarz inequality,
\begin{equation*}
 \sum_{k\neq 0}\frac{|\widehat{U}(k)|}{|k\cdot\omega|}
 \le \gamma^{-1}\|U\|_{H^r}
 \left(\sum_{k\neq 0}|k|^{2\tau}(1 + |k|^2)^{-r}\right)^{1/2} < \infty.
\end{equation*}
The same estimate without the factor $|k|^{2\tau}$ gives $\sum_k |\widehat{U}(k)|<\infty$. Thus the Fourier series converges uniformly to the continuous representative of $U$ and satisfies~\eqref{eq:qp-summability}.
\end{proof}

For a finite trigonometric sum of zero mean, it suffices to exclude resonances among the modes with nonzero coefficients. For instance, $w(x) = a\cos x + b\cos(\sqrt{2}\,x + \varphi)$ has a bounded primitive for all $a,b,\varphi\in\R$. For Bohr almost periodic perturbations, zero mean suffices for shock stability by Theorem~\ref{thm:shock}. To deduce convergence of the shift from Corollary~\ref{prop:tails} we also need bounded primitives.

\subsection{A sharp expansion of the relative shift}\label{sec:sharp-shift}

We now replace the assumption of almost periodic tails~\eqref{ap:tail-assumption} by the power bound~\eqref{eq:power-shift-hyp} on the increments of the primitive. Thus $H = H_{\mathrm{in}}$ may be unbounded. The characteristics of the constant states $u_\pm$ have speeds $f'(u_\pm)$. Traced back from $(t, st)$, they meet the initial line at $-a_- t$ and $a_+ t$, the endpoints in~\eqref{eq:incoming-mass}. To estimate $\xi^\nu(t) - \mathcal{I}_h(t)$, we first bound the variation of each correction along its characteristic. We then use~\eqref{eq:phase-observable-error} to account for the displacement from $X^\nu(t)$ to $st$ and, for $\nu>0$, the averaging about $X^\nu(t)$.

Fix $a\in\{u_-, u_+\}$ and let $W^\nu$ solve~\eqref{eq:constant-potential} with $W_0 = H$. In the frame moving at speed $f'(a)$, we write
\begin{equation*}
 Z^\nu(t,z) = W^\nu\bigl(t, z + f'(a)t\bigr),
 \qquad
 G_a(p) = f(a+p) - f(a) - f'(a)p.
\end{equation*}
By~\eqref{eq:extended-flux}, $Z^\nu$ solves
\begin{equation}\label{eq:incoming-frame}
 Z_t^\nu + G_a(Z_z^\nu) = \nu Z_{zz}^\nu,
 \qquad Z^\nu(0) = H,
 \qquad
 \frac{\kappa_0}{2}p^2 \le G_a(p) \le \frac{K_0}{2}p^2.
\end{equation}
The Legendre transform $G_a^*(v) = \sup_{p\in\R}\{vp - G_a(p)\}$ therefore satisfies
\begin{equation*}
 \frac{v^2}{2K_0} \le G_a^*(v) \le \frac{v^2}{2\kappa_0},
 \qquad v\in\R.
\end{equation*}
We use the heat kernel $\Gamma_\tau$ from Section~\ref{sec:prelim} with the convention $\Gamma_0 * H = H$.

\begin{lemma}[Comparison along the characteristics of the constant states]\label{lem:incoming-comparison}
For all $\nu\ge 0$, $t>0$, and $z,d\in\R$,
\begin{equation}\label{eq:incoming-sandwich}
 \inf_{y\in\R}\left\{H(y) + \frac{(z - y)^2}{4K_0 t}\right\}
 - \frac{\nu}{K_0}\log 2
 \le Z^\nu(t,z)
 \le (\Gamma_{\nu t} * H)(z - d) + \frac{d^2}{2\kappa_0 t}.
\end{equation}
If~\eqref{eq:power-shift-hyp} holds and $\gamma = r/(2-r)$, then for every $\nu_*>0$,
\begin{equation}\label{eq:incoming-increment}
 \sup_{0\le\nu\le\nu_*}\|Z^\nu(t) - H\|_\infty \le C t^\gamma,
 \qquad t\ge 1,
\end{equation}
where $C$ may depend on $r$, $C_\Omega$, $\kappa_0$, $K_0$, and $\nu_*$. If $\Omega(R)\le L R^r$ for all $R\ge 0$ with $L>0$ and $0<r<1$, then for every $t>0$ and $\nu\ge 0$ both corrections satisfy
\begin{equation*}
 \|W_\pm^\nu(t) - W_\pm^0(t)\|_\infty
 \le L M_r (\nu t)^{r/2},
 \qquad
 M_r = \int_\R |y|^r \Gamma_1(y)\dd y.
\end{equation*}
\end{lemma}

\begin{proof}
Fix $t>0$ and $z\in\R$. Let $m_t(z)$ denote the infimum in~\eqref{eq:incoming-sandwich}. It is finite since $H$ is Lipschitz. For $0\le\tau\le t$, set
\begin{equation*}
 \phi(\tau,y) = m_t(z) - \frac{(y - z)^2}{2K_0(2t - \tau)}
 - \frac{\nu}{K_0}\log\frac{2t}{2t - \tau}.
\end{equation*}
By construction $\phi(0,y)\le H(y)$, and direct differentiation gives
\begin{equation*}
 \phi_\tau - \nu\phi_{yy}
 = -\frac{(y - z)^2}{2K_0(2t - \tau)^2}
 = -\frac{K_0}{2}|\phi_y|^2
 \le -G_a(\phi_y),
\end{equation*}
so $\phi$ is a subsolution. We apply the comparison theorem of Da Lio and Ley~\cite[Theorem~3.1]{DL2011} as in Lemma~\ref{lem:potential}, with Hamiltonian $G_a$ and initial datum $H$. Both $\phi$ and $Z^\nu$ grow at most quadratically on $[0,t]$. Hence $\phi\le Z^\nu$ for every $\nu\ge 0$. Evaluation at $(t,z)$ gives the lower bound in~\eqref{eq:incoming-sandwich}. For the upper bound take the velocity $d/t$ in~\eqref{eq:heat-hj-comparison} with Hamiltonian $G_a$, using the Hopf--Lax formula for $\nu=0$. This gives
\begin{equation*}
 Z^\nu(t,z) \le (\Gamma_{\nu t} * H)(z - d) + t G_a^*(d/t)
 \le (\Gamma_{\nu t} * H)(z - d) + \frac{d^2}{2\kappa_0 t}.
\end{equation*}

Assume~\eqref{eq:power-shift-hyp}. For $t\ge 1$, the change of variables $\ell = t^{1/(2-r)}q$ gives
\begin{equation*}
 0 \le H(z) - m_t(z)
 \le \sup_{\ell\ge 0}\left\{C_\Omega(1+\ell)^r - \frac{\ell^2}{4K_0 t}\right\}
 \le C_\Omega + t^\gamma\sup_{q\ge 0}\left\{C_\Omega q^r - \frac{q^2}{4K_0}\right\},
\end{equation*}
where the last supremum is finite. The $r$th absolute moment of the heat kernel gives
\begin{equation}\label{eq:incoming-heat}
 \|\Gamma_{\nu t} * H - H\|_\infty
 \le C_\Omega\left(1 + (\nu t)^{r/2}\int_\R |y|^r \Gamma_1(y)\dd y\right).
\end{equation}
Taking $d=0$ in~\eqref{eq:incoming-sandwich} and using $r/2 < \gamma$, we obtain~\eqref{eq:incoming-increment}. If $\Omega(R)\le L R^r$, the estimate at the end of the proof of Lemma~\ref{lem:potential-vanishing-rate} applied to $G_a$ and $H$ gives, for $\nu>0$,
\begin{equation*}
 \|Z^\nu(t) - Z^0(t)\|_\infty
 \le L\int_\R |y|^r \Gamma_{\nu t}(y)\dd y
 = L M_r (\nu t)^{r/2}.
\end{equation*}
Translation back to the original coordinates preserves the $L^\infty$ norm. For $\nu=0$ the estimate is immediate.
\end{proof}

\begin{proof}[Proof of Theorem~\ref{thm:phase-main}\textup{(4)}]
Fix $\nu_*>0$. All error estimates below are uniform for $0\le\nu\le\nu_*$. Write $\gamma = r/(2-r)$ and $\beta = (1-r)/(2-r)$.

\paragraph{The expansion.}
Apply Lemma~\ref{lem:incoming-comparison} to the two corrections at $x = st$. Using~\eqref{eq:phase-observable} and~\eqref{eq:incoming-mass}, we obtain
\begin{equation*}
 \mathfrak{q}^\nu(t)
 = H(-a_- t) - H(a_+ t) + O(t^\gamma)
 = -\Delta\mathcal{I}_h(t) + O(t^\gamma).
\end{equation*}
Since $\Delta|\mathcal{I}_h(t)|\le\Omega((a_- + a_+)t)$ and $\gamma < r$, we have $\mathfrak{q}^\nu(t) = O(t^r)$. The inequality following~\eqref{eq:phase-observable-error} then gives $|\xi^\nu(t)|\le Ct^r$ uniformly for viscosities in $[0,\nu_*]$. Using $\delta(t) = O(t^{-\beta})$ from Corollary~\ref{cor:power-rate} in~\eqref{eq:phase-observable-error}, we obtain
\begin{equation}\label{eq:incoming-recentering}
 \bigl|\Delta\xi^\nu(t) + \mathfrak{q}^\nu(t)\bigr|
 \le 2\delta(t)\bigl(|\xi^\nu(t)| + C_g\nu_*\bigr)
 \le C t^{r - \beta} = o(t^\gamma),
\end{equation}
since $\gamma - (r - \beta) = (1 - r)^2/(2 - r) > 0$. This proves~\eqref{eq:main-shift-expansion}.

In the next two examples, $H(0)=0$, $h = H'$ almost everywhere and $\|h\|_\infty\le\varepsilon r$. Given $\eta>0$, the continuity and strict positivity of $f''$ on $[u_+, u_-]$ imply that for all sufficiently small $\varepsilon>0$, $\varepsilon r < \eta$ and the original flux is uniformly convex on $[u_+ - \varepsilon r, u_- + \varepsilon r]$. Fix such an $\varepsilon$ independently of $\nu_*$.

\paragraph{Sharpness of the growth bound.}
Define
\begin{equation*}
 H(x) = \varepsilon\bigl[(1 + \max\{-x, 0\})^r - 1\bigr],
 \qquad
 h(x) = -\varepsilon r(1 - x)^{r-1}\ (x<0),
 \qquad
 h(x) = 0\ (x>0).
\end{equation*}
The inequality $|b^r - c^r|\le |b - c|^r$ for $b,c\ge 0$ gives $\Omega(R)\le\varepsilon R^r$. Since $H(a_+ t) = 0$, the expansion~\eqref{eq:main-shift-expansion} yields
\begin{equation*}
 \xi^\nu(t)
 = -\frac{\varepsilon}{\Delta}\bigl[(1 + a_- t)^r - 1\bigr] + O(t^\gamma)
 = -\frac{\varepsilon a_-^r}{\Delta}\,t^r + o(t^r),
\end{equation*}
uniformly for $0\le\nu\le\nu_*$, with $h(x)\to 0$ as $x\to\pm\infty$.

\paragraph{Sharpness of the remainder.}
To isolate the remainder we choose the primitive to vanish at both characteristic footpoints at the times $t_n = 2^n$, $n\ge 1$. Put
\begin{equation*}
 z_n = -a_- t_n,
 \qquad
 E = [0,\infty)\cup\{z_n : n\ge 1\},
 \qquad
 d_E(y) = \inf_{z\in E}|y - z|,
\end{equation*}
and define
\begin{equation}\label{eq:sharp-distance}
 H(y) = -\varepsilon\bigl[(1 + d_E(y))^r - 1\bigr].
\end{equation}
Since $d_E$ is $1$-Lipschitz, $\|H'\|_\infty\le\varepsilon r$ and $|H(x) - H(y)|\le\varepsilon|x - y|^r$. In particular, $\Omega(R)\le\varepsilon R^r$. Local absolute continuity and $H(0)=0$ give $H(x) = \int_0^x h(y)\dd y$. Since $z_n, a_+ t_n \in E$, we have $\mathcal{I}_h(t_n) = 0$ for every $n\ge 1$.

The last estimate of Lemma~\ref{lem:incoming-comparison} with $L = \varepsilon$ gives
\begin{equation*}
 \sup_{0\le\nu\le\nu_*} t^{-\gamma}\|W_\pm^\nu(t) - W_\pm^0(t)\|_\infty
 \le \varepsilon M_r \nu_*^{r/2}\,t^{-r^2/[2(2-r)]} \longrightarrow 0.
\end{equation*}
We first consider the left inviscid correction. Put $R_n = t_n^{1/(2-r)}$, so that $R_n^r = t_n^\gamma$, $R_n/t_n = t_n^{-\beta}$ and $1 - \gamma = 2\beta$. In the Hopf--Lax formula make the change of variables $y = z_n - R_n q$ at $z = z_n$. This gives
\begin{equation*}
 \mathcal{B}_n(q) = \frac{H(z_n - R_n q)}{t_n^\gamma} + t_n^{2\beta} G_{u_-}^*(t_n^{-\beta} q),
 \qquad
 t_n^{-\gamma} W_-^0(t_n, st_n) = \inf_{q\in\R}\mathcal{B}_n(q).
\end{equation*}
Since $H(z_n)=0$, the increment bound on $H$ and the quadratic lower bound on $G_{u_-}^*$ imply
\begin{equation*}
 \mathcal{B}_n(q) \ge -\varepsilon|q|^r + \frac{q^2}{2K_0},
 \qquad \mathcal{B}_n(0) = 0.
\end{equation*}
Choose $Q>0$ so that this lower bound is strictly positive for $|q|>Q$. By continuity, $\mathcal{B}_n$ attains its global minimum on $[-Q, Q]$. For $n\ge 2$ the distance from $z_n$ to $E\setminus\{z_n\}$ is $a_- t_n/2$. Since $R_n = o(t_n)$, we have $QR_n < a_- t_n/4$ for all large $n$. Thus $d_E(z_n - R_n q) = R_n|q|$ on $[-Q, Q]$, and uniformly on this interval we have
\begin{equation*}
 \frac{H(z_n - R_n q)}{t_n^\gamma}
 = -\varepsilon\bigl[(R_n^{-1} + |q|)^r - R_n^{-r}\bigr]
 \longrightarrow -\varepsilon|q|^r.
\end{equation*}
Since $G_{u_-}(0) = G_{u_-}'(0) = 0$ and $G_{u_-}''(0) = f''(u_-) > 0$, the identity $(G_{u_-}^*)' = (G_{u_-}')^{-1}$ gives
\begin{equation*}
 G_{u_-}^*(0) = (G_{u_-}^*)'(0) = 0,
 \qquad
 (G_{u_-}^*)''(0) = \frac{1}{f''(u_-)}.
\end{equation*}
Define the limiting function
\begin{equation*}
 \mathcal{B}(q) = -\varepsilon|q|^r + \frac{q^2}{2f''(u_-)}.
\end{equation*}
Since $G_{u_-}^*$ is $C^3$ near $0$, the third-order remainder in Taylor's formula, multiplied by $t_n^{2\beta}$, is $O_Q(t_n^{-\beta})$ uniformly on $[-Q, Q]$. The error in the rescaled primitive is at most $\varepsilon R_n^{-r}$ by $|(x+y)^r - x^r|\le y^r$ for $x,y\ge 0$. The same lower bound confines the minima of $\mathcal{B}_n$ and $\mathcal{B}$ to this interval. Hence
\begin{equation*}
 \left|\min_\R \mathcal{B}_n - \min_\R \mathcal{B}\right|
 \le \sup_{|q|\le Q}|\mathcal{B}_n(q) - \mathcal{B}(q)|
 \le \varepsilon R_n^{-r} + C_Q t_n^{-\beta} \longrightarrow 0.
\end{equation*}
Put $q_* = (\varepsilon r f''(u_-))^{1/(2-r)}$. The derivative $\mathcal{B}'(q)$ changes sign from negative to positive at $q_*$ on $(0,\infty)$. By evenness, $\mathcal{B}$ attains its global minimum at $\pm q_*$. Thus
\begin{equation*}
 \lim_{n\to\infty} t_n^{-\gamma} W_-^0(t_n, st_n)
 = \min_{q\in\R}\mathcal{B}(q)
 = -\varepsilon\left(1 - \frac{r}{2}\right)\bigl(\varepsilon r f''(u_-)\bigr)^\gamma
 = -\Delta c_*.
\end{equation*}

For the right inviscid correction, recall that $H(y) = 0$ for $y\ge 0$ and $H(y)\ge -\varepsilon|y|^r$ for $y<0$. Since $a_+>0$ and $r<1$,
\begin{equation*}
 \sup_{y<0}\frac{2K_0 t\,\varepsilon|y|^r}{(a_+ t - y)^2}
 = 2K_0\varepsilon t^{r-1}\sup_{q>0}\frac{q^r}{(a_+ + q)^2}
 \longrightarrow 0.
\end{equation*}
By $G_{u_+}^*(v)\ge v^2/(2K_0)$, the Hopf--Lax functional at $z = a_+ t$ is nonnegative for every $y\in\R$ once $t$ is sufficiently large. It vanishes at $y = a_+ t$, so $W_+^0(t, st) = 0$. Combining the estimates for the two corrections with~\eqref{eq:incoming-recentering} gives, for all large $n$,
\begin{equation*}
 \sup_{0\le\nu\le\nu_*}\bigl|t_n^{-\gamma}\xi^\nu(t_n) - c_*\bigr|
 \le \left|\frac{W_-^0(t_n, st_n)}{\Delta t_n^\gamma} + c_*\right|
 + \frac{2\varepsilon M_r}{\Delta}\nu_*^{r/2} t_n^{r/2 - \gamma}
 + C_{\nu_*} t_n^{r - \beta - \gamma}.
\end{equation*}
The right-hand side tends to zero as $n\to\infty$ since $\gamma - r/2 = r^2/[2(2-r)] > 0$ and $\gamma - (r - \beta) > 0$. Choose $N(\nu_*)$ so that the left-hand side is at most $c_*/2$ for $n\ge N(\nu_*)$. Since $\mathcal{I}_h(t_n) = 0$, this proves the stated limit and the lower bound for the remainder.

\paragraph{Improved remainder for $L^p$ perturbations.}
Fix $1<p<\infty$ and $h\in L^\infty(\R)\cap L^p(\R)$. Put $r = 1 - 1/p$ and $\gamma = (p-1)/(p+1)$. By H\"older's inequality, $\Omega(R)\le\|h\|_{L^p} R^r$, so~\eqref{eq:incoming-recentering} applies. For $A>0$, split each interval of length at most $R$ into its intersections with $[-A,A]$ and $\{|y|>A\}$. Then
\begin{equation*}
 \Omega(R) \le \int_{-A}^A |h(y)|\dd y + R^r\|h\|_{L^p(\{|y|>A\})}.
\end{equation*}
Divide by $R^r$ and let $R\to\infty$, then $A\to\infty$. We obtain $\Omega(R) = o(R^r)$. Thus for each $\theta>0$ there is a constant $D_\theta<\infty$ such that $\Omega(\ell)\le D_\theta + \theta\ell^r$ for all $\ell\ge 0$. Put $C_{r,K_0} = \sup_{q\ge 0}\{q^r - q^2/(4K_0)\} < \infty$. With $m_t(z)$ as in the proof of Lemma~\ref{lem:incoming-comparison}, the substitution $\ell = (\theta t)^{1/(2-r)}q$ gives
\begin{equation*}
 0 \le H(z) - m_t(z)
 \le D_\theta + \sup_{\ell\ge 0}\left(\theta\ell^r - \frac{\ell^2}{4K_0 t}\right)
 = D_\theta + C_{r,K_0}\theta^{2/(2-r)} t^\gamma.
\end{equation*}
The lower bound in~\eqref{eq:incoming-sandwich} gives $H - Z^\nu \le H - m_t + (\nu_*/K_0)\log 2$. Taking $d=0$ in the upper bound and using~\eqref{eq:incoming-heat}, we find $Z^\nu - H \le C\bigl(1 + (\nu_* t)^{r/2}\bigr) = o(t^\gamma)$. Hence
\begin{equation*}
 \limsup_{t\to\infty} t^{-\gamma}\sup_{0\le\nu\le\nu_*}\|Z^\nu(t) - H\|_\infty
 \le C_{r,K_0}\theta^{2/(2-r)}.
\end{equation*}
Let $\theta\downarrow 0$ and apply the estimate to both corrections. This gives $\sup_{0\le\nu\le\nu_*}|\mathfrak{q}^\nu(t) + \Delta\mathcal{I}_h(t)| = o(t^\gamma)$. Combining this with~\eqref{eq:incoming-recentering} and using $\Delta|\mathcal{I}_h(t)|\le\Omega((a_- + a_+)t) = o(t^r)$ and $\gamma < r$, we obtain
\begin{equation}\label{eq:lp-incoming-expansion}
 \lim_{t\to\infty}\sup_{0\le\nu\le\nu_*}
 \left(\frac{|\xi^\nu(t) - \mathcal{I}_h(t)|}{t^\gamma}
 + \frac{|\xi^\nu(t)|}{t^r}\right) = 0.
\end{equation}
Here $h$ and $\nu_*$ are fixed as $t\to\infty$. The example~\eqref{eq:sharp-distance} does not establish sharpness of~\eqref{eq:lp-incoming-expansion}. Indeed, in~\eqref{eq:sharp-distance} we have $d_E(y) = z_n - y$ on $(z_n - 1, z_n)$ for all large $n$. Thus $|h|\ge\varepsilon r 2^{r-1}$ almost everywhere on infinitely many disjoint unit intervals, so $h\notin L^p(\R)$ for any finite $p$.

\paragraph{Sharpness for $L^p$ perturbations.}
Fix $1<p<\infty$, $\eta>0$ and $\omega$ as in the theorem. As before, $r = 1 - 1/p$, $\gamma = (p-1)/(p+1)$ and $\beta = 1/(p+1)$. We construct $h$ independently of $\nu_*$. Since $\omega(t)\to 0$, we can choose $(\tau_n)$ successively so that
\begin{equation*}
 \tau_1 \ge 2,
 \qquad
 \tau_{n+1} \ge 2\tau_n,
 \qquad
 \omega(\tau_n) \le n^{-3}
 \quad (n\ge 1).
\end{equation*}
Put $b = f''(u_-) > 0$. Choose $\chi\in C_c^\infty(\R)$ with $\supp\chi\subset(1/2, 3/2)$, $0\le\chi\le 1$ and $\chi(1)=1$. Then $\Phi(q) = (1 + q^2/2)\chi(q)$ satisfies
\begin{equation*}
 -\Phi(q) + \frac{q^2}{2} \ge -1,
 \qquad
 -\Phi(1) + \frac{1}{2} = -1.
\end{equation*}

We place a negative bump in the primitive just to the left of each footpoint $y_n = -a_-\tau_n$. We choose its depth and width to balance the quadratic cost in the Hopf--Lax formula. For $0<\varepsilon\le 1$, put
\begin{equation*}
 D_n = \frac{\varepsilon}{n^2}\tau_n^\gamma,
 \qquad
 L_n = \sqrt{b\tau_n D_n},
 \qquad
 \frac{L_n}{\tau_n} = \frac{\sqrt{b\varepsilon}}{n}\tau_n^{-\beta}.
\end{equation*}
Since $\tau_n\ge 2^n$, we can choose $n_0$ independently of $\varepsilon$ so that $3L_n/2 < a_-\tau_n/4$ for all $n\ge n_0$. Define
\begin{equation*}
 H(x) = -\sum_{n\ge n_0} D_n\Phi\!\left(\frac{y_n - x}{L_n}\right),
 \qquad h = H'.
\end{equation*}
The $n$th summand is supported in $(y_n-3L_n/2,y_n-L_n/2)\subset J_n:=(y_n-a_-\tau_n/4,y_n+a_-\tau_n/4)$. Since $\tau_{n+1}\ge2\tau_n$, the intervals $J_n$ are pairwise disjoint and recede to $-\infty$. The sum is locally finite, so $H,h\in C^\infty(\R)$. Since $H(0)=H(y_n)=H(a_+\tau_n)=0$, we have $H=H_{\mathrm{in}}$ and $\mathcal{I}_h(\tau_n)=0$.

The supports are disjoint and $\gamma(p+1) = p - 1$. Hence
\begin{align*}
 \|h\|_{L^p}^p
 &= \|\Phi'\|_{L^p}^p\sum_{n\ge n_0} D_n^p L_n^{1-p}
  = b^{(1-p)/2}\|\Phi'\|_{L^p}^p\,\varepsilon^{(p+1)/2}\sum_{n\ge n_0} n^{-(p+1)},\\
 \|h\|_{L^\infty(J_n)}
 &\le \|\Phi'\|_\infty\frac{D_n}{L_n}
  = \|\Phi'\|_\infty\sqrt{\frac{\varepsilon}{b}}\,n^{-1}\tau_n^{-\beta}.
\end{align*}
Thus $h(x)=0$ for $x\ge 0$ and $h(x)\to 0$ as $x\to-\infty$. Fix $\varepsilon>0$ so small that $\|h\|_{L^p} + \|h\|_\infty < \eta$ and the original flux remains uniformly convex on $[u_+ - \|h\|_\infty, u_- + \|h\|_\infty]$. Since $H(y_n - L_n) = -3D_n/2 \to -\infty$, we have $h\notin L^1(\R)$.

We evaluate the two inviscid corrections at $(\tau_n, s\tau_n)$. For $a\in\{u_-, u_+\}$, set $z = (s - f'(a))\tau_n$, so that $z = y_n$ on the left and $z = a_+\tau_n$ on the right. Write $A_p = \|h\|_{L^p}$. Since $H(z)=0$, H\"older's inequality and the lower bound on $G_a^*$ give
\begin{equation*}
 H(y) + \tau_n G_a^*\!\left(\frac{z - y}{\tau_n}\right)
 \ge -A_p|z - y|^r + \frac{|z - y|^2}{2K_0\tau_n}.
\end{equation*}
Put $c = \min\{a_-/4, a_+/2\} > 0$. For $|z - y|\ge c\tau_n$ the right-hand side is at least $|z - y|\bigl[c/(2K_0) - A_p(c\tau_n)^{r-1}\bigr]$, which is positive for all large $n$. At $y = z$ the left-hand side vanishes. Thus all minimizers for the right branch lie in $(0,\infty)$, where $H\equiv 0$. This gives $W_+^0(\tau_n, s\tau_n) = 0$. All minimizers for the left branch lie in $J_n$, where only the $n$th term can contribute.

On the left, put $y = y_n - L_n q$. Since $(G_{u_-}^*)''(0) = 1/b$ and $L_n^2 = b\tau_n D_n$, Taylor's formula at zero gives, uniformly for $q\in[1/2, 3/2]$,
\begin{equation*}
 \frac{H(y_n - L_n q) + \tau_n G_{u_-}^*(L_n q/\tau_n)}{D_n}
 = -\Phi(q) + \frac{q^2}{2} + O\!\left(\frac{L_n}{\tau_n}\right).
\end{equation*}
The limiting function attains its minimum $-1$ at $q=1$. For points in $J_n$ with $q\notin[1/2, 3/2]$, we have $H=0$ and the cost is nonnegative. Hence we may restrict the minimization to $[1/2, 3/2]$ for all sufficiently large $n$, obtaining
\begin{equation*}
 \frac{W_-^0(\tau_n, s\tau_n)}{D_n} = -1 + O\!\left(\frac{L_n}{\tau_n}\right).
\end{equation*}

Fix $\nu_*>0$. Since $D_n = o(\tau_n^\gamma)$, estimate~\eqref{eq:lp-incoming-expansion} alone does not determine the remainder on the scale $D_n$. The last estimate of Lemma~\ref{lem:incoming-comparison} with $L = A_p$ gives $\|W_\pm^\nu(t) - W_\pm^0(t)\|_\infty \le A_p M_r (\nu t)^{r/2}$. Combining the estimates for the two corrections at $(\tau_n, s\tau_n)$ with~\eqref{eq:incoming-recentering} gives, for all large $n$,
\begin{equation*}
 \sup_{0\le\nu\le\nu_*}\left|\frac{\Delta\xi^\nu(\tau_n)}{D_n} - 1\right|
 \le C\frac{L_n}{\tau_n}
 + \frac{2A_p M_r \nu_*^{r/2}\tau_n^{r/2} + C_{\nu_*}\tau_n^{r - \beta}}{D_n}.
\end{equation*}
We have $L_n/\tau_n\to 0$ and
\begin{equation*}
 \frac{\tau_n^{r/2}}{D_n}
 = \frac{n^2}{\varepsilon}\tau_n^{-(p-1)^2/[2p(p+1)]},
 \qquad
 \frac{\tau_n^{r - \beta}}{D_n}
 = \frac{n^2}{\varepsilon}\tau_n^{-1/[p(p+1)]},
\end{equation*}
so both ratios tend to zero as $n\to\infty$ since $\tau_n\ge 2^n$. Thus for every $\nu_*>0$,
\begin{equation*}
 \lim_{n\to\infty}\sup_{0\le\nu\le\nu_*}
 \left|\frac{n^2}{\tau_n^\gamma}\bigl(\xi^\nu(\tau_n) - \mathcal{I}_h(\tau_n)\bigr)
 - \frac{\varepsilon}{\Delta}\right| = 0.
\end{equation*}
In particular, we can choose $N = N(\nu_*)$ so that $\xi^\nu(\tau_n) \ge D_n/(2\Delta)$ for $n\ge N$ and $0\le\nu\le\nu_*$. Since $\mathcal{I}_h(\tau_n) = 0$ and $\omega(\tau_n)\le n^{-3}$, it follows that
\begin{equation*}
 \inf_{0\le\nu\le\nu_*}
 \frac{|\xi^\nu(\tau_n) - \mathcal{I}_h(\tau_n)|}{\omega(\tau_n)\,\tau_n^\gamma}
 \ge \frac{\varepsilon}{2\Delta n^2\omega(\tau_n)}
 \ge \frac{\varepsilon n}{2\Delta} \longrightarrow +\infty,
\end{equation*}
which proves the $\limsup$ assertion. For the same perturbation, replacing $\omega(\tau_n)\tau_n^\gamma$ by $\tau_n^\sigma$ with $\sigma<\gamma$ gives the lower bound $\varepsilon\tau_n^{\gamma-\sigma}/(2\Delta n^2)\to+\infty$. Thus this one example excludes every smaller exponent.
\end{proof}

\paragraph{Relation to the inviscid shift in~\cite{YY2025}.}
Assume~\eqref{eq:power-shift-hyp} and take $\nu=0$. The shift $X(t)$ in~\cite[(2.5)]{YY2025} corresponds to our $\xi^0(t)$. The two lines in~\cite[(2.13)]{YY2025} pass through the shock at $X^0(t) = st + \xi^0(t)$ and meet $t=0$ at the endpoints of $[-a_- t + \xi^0(t),\, a_+ t + \xi^0(t)]$. Using $\Omega$ to bound the change at each endpoint and applying~\eqref{eq:main-shift-expansion}, we obtain
\begin{equation*}
 \left|\int_{-a_- t + \xi^0(t)}^{a_+ t + \xi^0(t)} h(y)\dd y - \Delta\mathcal{I}_h(t)\right|
 \le 2\Omega\bigl(|\xi^0(t)|\bigr) = O(t^{r^2}) = o(t^\gamma),
\end{equation*}
since $\gamma - r^2 = r(1-r)^2/(2-r) > 0$. The expansion therefore holds with either choice of footpoints. In the example proving sharpness of the growth bound, $\mathcal{I}_h(t)$ is of order $t^r$. This contradicts the bound on the shift in~\cite[(2.5)]{YY2025}. By Lemma~\ref{lem:phase-uniqueness}, any inviscid shock position for which the uniform error tends to zero eventually coincides with $X^0(t)$.

\subsection{Examples and counterexamples for Burgers' equation}\label{sec:counterexamples}

Throughout this subsection we take $f(q)=q^2/2$, $u_-=1$ and $u_+=-1$. Then $s=0$ and $\Delta=2$, so $X^\nu(t)=\xi^\nu(t)$. Unless otherwise specified, $X^\nu(t)$ denotes the position defined by~\eqref{eq:position-rule}. The normalized profiles are
\begin{equation}\label{ex:burgers-profiles}
 \mathcal{S}^\nu(z) = -\tanh\!\left(\frac{z}{2\nu}\right) \quad (\nu>0),
 \qquad
 \mathcal{S}^0(z) = \ind_{(-\infty,0)}(z) - \ind_{(0,\infty)}(z),
\end{equation}
where the value at $z=0$ does not affect the $L^\infty$ estimates. For $\nu>0$, the averaging kernel $\rho^\nu = -(g^\nu)'$ of Section~\ref{subsec:shock-normalization} is the even probability density
\begin{equation}\label{ex:burgers-phase-kernel}
 \rho^\nu(z) = \frac{1}{4\nu}\sech^2\!\left(\frac{z}{2\nu}\right).
\end{equation}

\subsubsection{A bounded oscillatory shift}

\begin{proposition}[A bounded oscillatory shift]\label{ex:bounded-oscillating-phase}
Fix $0<\varepsilon<1/4$ and define
\begin{equation}\label{ex:logarithmic-primitive}
 H_{\mathrm{in}}(x) =
 \begin{cases}
  \varepsilon\sin\log(1-x), & x<0,\\
  0, & x\ge 0,
 \end{cases}
 \qquad
 u_{\mathrm{in}}(x) =
 \begin{cases}
  1 - \dfrac{\varepsilon\cos\log(1-x)}{1-x}, & x<0,\\[6pt]
  -1, & x>0.
 \end{cases}
\end{equation}
Then $u_{\mathrm{in}}\in L^\infty(\R)$ with
\begin{equation*}
 H_{\mathrm{in}}(x) = \int_0^x \bigl(u_{\mathrm{in}}(y) - \mathcal{S}^0(y)\bigr)\dd y,
 \qquad
 \|H_{\mathrm{in}}\|_\infty = \varepsilon,
\end{equation*}
and for each fixed $\nu\ge 0$ the shock position satisfies
\begin{equation}\label{ex:logarithmic-phase-asymptotic}
 X^\nu(t) = -\frac{\varepsilon}{2}\sin\log(1+t) + o(1)
 \qquad \text{as } t\to\infty.
\end{equation}
Thus $X^\nu(t)$ is bounded and has no limit.
\end{proposition}

\begin{proof}
Put $\chi_\varepsilon(t) = H_{\mathrm{in}}(-t) = \varepsilon\sin\log(1+t)$. By~\eqref{eq:shock-initial-splitting}, both corrections $W_\pm^\nu$ have initial datum $H_{\mathrm{in}}$. Fix $\nu>0$. Let $\mathcal{N}$ be a standard normal random variable and denote expectation and probability by $\mathbb{E}$ and $\mathbb{P}$. The heat representation in Proposition~\ref{prop:burgers-phase-ratio} gives
\begin{equation}\label{ex:branch-cole-hopf}
 W_\pm^\nu(t,x) = -2\nu\log\mathbb{E}\exp\!\left[
 -\frac{W_{\pm,\mathrm{in}}(x - u_\pm t + \sqrt{2\nu t}\,\mathcal{N})}{2\nu}\right].
\end{equation}
Fix $R>0$. For $|d|\le t/2$ the mean value theorem gives
\begin{equation*}
 |H_{\mathrm{in}}(d - t) - \chi_\varepsilon(t)|
 \le \frac{2\varepsilon|d|}{1+t},
 \qquad
 H_{\mathrm{in}}(d + t) = 0.
\end{equation*}
Set $d = x + \sqrt{2\nu t}\,\mathcal{N}$. Uniformly for $|x|\le R$,
\begin{equation*}
 \mathbb{E}|d| = O(\sqrt{t}),\qquad
 \mathbb{P}(|d|>t/2) \le 4\mathbb{E}(d^2)/t^2 = O(t^{-1}).
\end{equation*}
Using $|H_{\mathrm{in}}|\le\varepsilon$ on $\{|d|>t/2\}$ and the mean value estimate on its complement, we find that the mean absolute deviations of $H_{\mathrm{in}}(d-t)$ from $\chi_\varepsilon(t)$ and of $H_{\mathrm{in}}(d+t)$ from $0$ are both $O(t^{-1/2})$. For fixed $\nu>0$, the map $w\mapsto e^{-w/(2\nu)}$ and its inverse are Lipschitz on the respective compact ranges. Hence~\eqref{ex:branch-cole-hopf} gives
\begin{equation}\label{ex:logarithmic-branch-limits}
 \lim_{t\to\infty}\sup_{|x|\le R}|W_-^\nu(t,x) - \chi_\varepsilon(t)| = 0,
 \qquad
 \lim_{t\to\infty}\sup_{|x|\le R}|W_+^\nu(t,x)| = 0.
\end{equation}

For $\nu=0$ the Hopf--Lax formula reads
\begin{equation*}
 W_\pm^0(t,x) = \inf_{d\in\R}\left\{H_{\mathrm{in}}(d \pm t) + \frac{(d - x)^2}{2t}\right\}.
\end{equation*}
Comparison with the value at $d=x$ gives $|d-x|\le2\sqrt{\varepsilon t}$ for every minimizer. For $|x|\le R$ and all large $t$, both the minimizers and $d=x$ thus satisfy $|d|\le t/2$. The mean value estimate and the nonnegativity of the quadratic cost give $W_-^0(t,x)=\chi_\varepsilon(t)+O(t^{-1/2})$ and $W_+^0(t,x)=0$. This proves~\eqref{ex:logarithmic-branch-limits} also for $\nu=0$.

Since $|X^\nu(t)|\le\varepsilon$, we deduce from~\eqref{eq:phase-observable-error} that $2X^\nu(t) = -\chi_\varepsilon(t) + o(1)$ for each fixed $\nu\ge 0$. Along the sequences $t = e^{\pi/2 + 2n\pi} - 1$ and $t = e^{3\pi/2 + 2n\pi} - 1$ the limits are $-\varepsilon/2$ and $\varepsilon/2$, respectively.
\end{proof}

By Lemma~\ref{lem:phase-uniqueness}, every shock position for which the uniform error tends to zero satisfies~\eqref{ex:logarithmic-phase-asymptotic}.

The two corrections in Theorem~\ref{thm:phase-main}\textup{(2)} can oscillate even when the shift is zero. To see this, extend the primitive in~\eqref{ex:logarithmic-primitive} from $(-\infty,0]$ by even reflection. For $0<\varepsilon<1/4$ this gives
\begin{equation*}
 H_{\mathrm{in}}(x) = \varepsilon\sin\log(1+|x|),
 \qquad h = H_{\mathrm{in}}' \quad\text{almost everywhere}.
\end{equation*}
By symmetry, $W_-^\nu(t,-x) = W_+^\nu(t,x)$. Thus $P_-^\nu(t,\cdot) - P_+^\nu(t,\cdot)$ is odd and $0$ solves~\eqref{eq:position-rule} for $\nu=0$. Since $\rho^\nu$ is even, the same holds for $\nu>0$. Uniqueness gives $X^\nu(t)=0$ for all sufficiently large $t$. The estimate for $H_{\mathrm{in}}(d-t)$ is unchanged for $|d|\le t/2$, and $|H_{\mathrm{in}}|\le\varepsilon$ on $\R$. The Gaussian estimate for $\nu>0$ and the bound on the Hopf--Lax minimizers for $\nu=0$ therefore give, for each fixed $\nu\ge 0$,
\begin{equation*}
 W_-^\nu(t,0) = W_+^\nu(t,0) = \varepsilon\sin\log(1+t) + o(1)
 \qquad (t\to\infty).
\end{equation*}
Neither correction converges, although their difference at $x=st=0$ is identically zero.

\subsubsection{An unbounded shift along a sequence of times}

\begin{proposition}[An almost periodic perturbation with unbounded primitive]\label{ex:ap-unbounded-phase}
Fix $0<\varepsilon<1/4$ and choose positive frequencies $\{\lambda_n\}_{n\ge 1}$ satisfying
\begin{equation}\label{ex:small-frequencies}
 \lambda_n \downarrow 0,
 \qquad
 0 < n\lambda_n \le \varepsilon 2^{-n-1}
 \qquad (n\ge 1).
\end{equation}
Define
\begin{equation}\label{ex:ap-series}
 H_{\mathrm{ap}}(x) = \sum_{n=1}^\infty n\bigl(\cos(\lambda_n x) - 1\bigr),
 \qquad
 w(x) = -\sum_{n=1}^\infty n\lambda_n\sin(\lambda_n x),
\end{equation}
and consider the initial datum
\begin{equation}\label{ex:one-tail-ap-data}
 u_{\mathrm{in}}(x) =
 \begin{cases}
  1 + w(x), & x<0,\\
  -1, & x>0.
 \end{cases}
\end{equation}
Then $w$ is continuous and Bohr almost periodic, has zero mean and satisfies $\|w\|_\infty < \varepsilon$. Its primitive $H_{\mathrm{ap}}$ is unbounded on $\R$. The perturbation of the Riemann data has primitive $H_{\mathrm{in}}(x) = H_{\mathrm{ap}}(x)\ind_{(-\infty,0)}(x)$. Put $t_n = \pi/\lambda_n$. For each fixed $\nu\ge 0$, every position $\widetilde{X}^\nu(t)$ satisfying
\begin{equation}\label{ex:admissible-approximating-phase}
 \lim_{t\to\infty}\bigl\|u^\nu(t) - \mathcal{S}_{\widetilde{X}^\nu(t)}^\nu\bigr\|_\infty = 0
\end{equation}
obeys
\begin{equation}\label{ex:phase-unbounded-subsequence}
 \widetilde{X}^\nu(t_n) > \frac{n}{8}
\end{equation}
for all sufficiently large $n$. In particular, no such position has a finite limit.
\end{proposition}

\begin{proof}
By~\eqref{ex:small-frequencies}, the series for $w$ converges absolutely and uniformly on $\R$. Its partial sums are trigonometric polynomials of zero mean. Hence $w\in\mathrm{AP}(\R)$ and
\begin{equation*}
 \|w\|_\infty \le \sum_{n=1}^\infty n\lambda_n < \varepsilon,
 \qquad
 \lim_{L\to\infty}\sup_{x\in\R}\left|\frac{1}{L}\int_x^{x+L} w(y)\dd y\right| = 0.
\end{equation*}
For every $R>0$ and $|x|\le R$ we have $|n(\cos(\lambda_n x) - 1)|\le n\lambda_n^2 R^2/2$. Thus the series for $H_{\mathrm{ap}}$ converges uniformly on compact intervals. Termwise differentiation gives $H_{\mathrm{ap}}\in C^1(\R)$ with $H_{\mathrm{ap}}' = w$ and $H_{\mathrm{ap}}(0) = 0$. Since every summand is nonpositive,
\begin{equation}\label{ex:negative-primitive-values}
 H_{\mathrm{ap}}(x) \le 0,
 \qquad
 H_{\mathrm{ap}}(t_n) = H_{\mathrm{ap}}(-t_n) \le -2n,
\end{equation}
showing that $H_{\mathrm{ap}}$ is unbounded. By Lemma~\ref{lem:uzm-classes}, $h = w\ind_{(-\infty,0)}\in\mathcal{U}$.

We estimate the two corrections at $(t_n, 0)$. Write $H = H_{\mathrm{in}}$. If $|y + t_n|\le t_n/2$, then $\lambda_n y\in[-3\pi/2, -\pi/2]$, so $\cos(\lambda_n y)\le 0$. All terms in the series for $H_{\mathrm{ap}}$ in~\eqref{ex:ap-series} are nonpositive. Hence
\begin{equation*}
 H(y) \le -n \quad (|y + t_n|\le t_n/2),
 \qquad
 -\varepsilon|y| \le H(y) \le 0 \quad (y\in\R),
\end{equation*}
where the second bound follows from $H(0)=0$ and $\|h\|_\infty < \varepsilon$. For the right branch, observe that for all $t>0$
\begin{equation*}
 H(y) + \frac{(t - y)^2}{2t}
 \ge \frac{t}{2} + (1 - \varepsilon)|y| + \frac{y^2}{2t} \quad (y<0),
 \qquad
 H(y) = 0 \quad (y\ge 0).
\end{equation*}

For $\nu=0$, use the formulas of Proposition~\ref{prop:burgers-phase-ratio}. On the left take $y = -t_n$ as a trial point. On the right the minimum is attained at $y = t_n$. Thus, by~\eqref{ex:negative-primitive-values},
\begin{equation*}
 W_-^0(t_n, 0) \le -2n,
 \qquad
 W_+^0(t_n, 0) = 0.
\end{equation*}
For fixed $\nu>0$, let $G_{\nu t}$ and $\mathcal{Z}^\nu$ be as in Proposition~\ref{prop:burgers-phase-ratio} and put $p_n = \int_{-t_n/2}^{t_n/2} G_{\nu t_n}(z)\dd z$. Since the second moment of $G_{\nu t_n}$ is $2\nu t_n$, Chebyshev's inequality gives $1 - p_n \le 8\nu/t_n \to 0$. Restrict the left integral to $|y + t_n|\le t_n/2$ and split the right integral at $y=0$. We obtain
\begin{equation*}
 \mathcal{Z}^\nu(t_n, -t_n) \ge p_n e^{n/(2\nu)},
 \qquad
 1 \le \mathcal{Z}^\nu(t_n, t_n) \le 1 + \frac{1}{2}e^{-t_n/(4\nu)},
\end{equation*}
where the lower bound for the second integral follows from $H\le 0$. For the upper bound, the contribution of $(-\infty,0)$ is at most $e^{-t_n/(4\nu)}\int_{-\infty}^0 G_{\nu t_n}(y)\dd y$. Taking logarithms and multiplying by $-2\nu$ gives
\begin{equation*}
 W_-^\nu(t_n, 0) \le -n - 2\nu\log p_n = -n + o(1),
 \qquad
 W_+^\nu(t_n, 0) = o(1).
\end{equation*}

Thus $\mathfrak{q}^\nu(t_n) \le -n + o(1)$ for each fixed $\nu\ge 0$. Since $s=0$ and $\Delta=2$, inequality~\eqref{eq:phase-observable-error} gives
\begin{equation*}
 2X^\nu(t_n) + 2\delta(t_n)|X^\nu(t_n)| \ge n - o(1).
\end{equation*}
For large $n$ we have $\delta(t_n)<1$, so $X^\nu(t_n)>0$. Since $\delta(t_n)\to 0$, we obtain $X^\nu(t_n) \ge (n - o(1))/(2 + 2\delta(t_n)) > n/4$. By Lemma~\ref{lem:phase-uniqueness}, every position satisfying~\eqref{ex:admissible-approximating-phase} differs from $X^\nu(t_n)$ by $o(1)$ at these times. This proves~\eqref{ex:phase-unbounded-subsequence}.
\end{proof}

\begin{remark}[A smooth quasiperiodic realization]\label{ex:smooth-quasiperiodic-realization}
We can choose the frequencies in Proposition~\ref{ex:ap-unbounded-phase} as integer combinations of two basic frequencies. Let $\alpha_{\mathrm{L}}$ be a Liouville number. For each $m\in\N$ there are arbitrarily large $q\in\N$ and corresponding $p\in\Z$ such that $0 < |q\alpha_{\mathrm{L}} - p| < q^{-m}$. Put $\omega = (1, \alpha_{\mathrm{L}})$ and choose $k_n\in\Z^2\setminus\{0\}$ successively, reversing signs if necessary, so that
\begin{equation*}
 \lambda_n = k_n\cdot\omega > 0,
 \qquad
 \lambda_n \downarrow 0,
 \qquad
 n\lambda_n \le \varepsilon 2^{-n-1},
 \qquad
 n\lambda_n(1 + |k_n|)^n \le 2^{-n}.
\end{equation*}
At step $n$ take $m = n+2$ and $k_n = \pm(-p, q)$. Then $|k_n|\le C_{\alpha_{\mathrm{L}}} q$ and $n\lambda_n(1 + |k_n|)^n \le C_{n,\alpha_{\mathrm{L}}} q^{-2}$, so all the conditions hold for sufficiently large $q$. On $\T^2 = (\R/2\pi\Z)^2$, put
\begin{equation*}
 \mathcal{W}(\vartheta) = -\sum_{n=1}^\infty n\lambda_n\sin(k_n\cdot\vartheta),
 \qquad \vartheta\in\T^2.
\end{equation*}
For fixed $m$ and every $n\ge m$, each $m$th-order partial derivative of the $n$th summand has sup norm at most $2^{-n}$. Thus $\mathcal{W}\in C^\infty(\T^2)$ has zero mean on the torus and $w(x) = \mathcal{W}(\omega x)$. Proposition~\ref{ex:ap-unbounded-phase} therefore applies with smooth quasiperiodic data on the left. Even with this regularity, zero mean does not ensure convergence of the shift.
\end{remark}

\subsubsection{Cancellation by symmetry}

\begin{proposition}[Odd perturbations]\label{ex:odd-perturbation-zero-phase}
Let $H_{\mathrm{ap}}$ and $w$ be as in Proposition~\ref{ex:ap-unbounded-phase} and take the odd initial datum
\begin{equation}\label{ex:symmetric-ap-data}
 u_{\mathrm{in}}(x) = \mathcal{S}^0(x) + w(x)
 \qquad (x\neq 0).
\end{equation}
The primitive $H_{\mathrm{in}} = H_{\mathrm{ap}}$ is still unbounded. Fix $\nu_*>0$ and let $T_0$ be as in Theorem~\ref{thm:shock}. The position defined by~\eqref{eq:position-rule} satisfies
\begin{equation}\label{ex:identically-zero-phase}
 X^\nu(t) = 0,
 \qquad t\ge T_0,\quad 0\le\nu\le\nu_*.
\end{equation}
If we extend $X^\nu$ by zero on $[0, T_0]$, the comparison profile is the stationary shock $\mathcal{S}_0^\nu$ for all time.
\end{proposition}

\begin{proof}
By~\eqref{ex:ap-series}, $H_{\mathrm{ap}}$ is even. Hence $P_{\mathrm{in}}(x) = -|x| + H_{\mathrm{ap}}(x)$ is even and $P_{-,\mathrm{in}}(-x) = P_{+,\mathrm{in}}(x)$. The potential equation is invariant under reflection $x\mapsto -x$. By uniqueness in Lemma~\ref{lem:potential}, $P^\nu(t,\cdot)$ is even, $u^\nu(t,\cdot)$ is odd almost everywhere, and
\begin{equation*}
 P_-^\nu(t,-x) = P_+^\nu(t,x),
 \qquad
 F^\nu(t,-x) = -F^\nu(t,x).
\end{equation*}
For $\nu>0$, the kernel in~\eqref{ex:burgers-phase-kernel} is even, so $\int_\R F^\nu(t,z)\rho^\nu(z)\dd z = 0$. Uniqueness in~\eqref{eq:shock-phase-definition} gives $X^\nu(t) = 0$. For $\nu=0$, we have $F^0(t,0) = 0$. Uniqueness of the crossing point for $t\ge T_0$ gives $X^0(t) = 0$. Uniform stability follows from~\eqref{eq:shock-main-convergence}.
\end{proof}

\subsubsection{Unbounded oscillations under perturbations vanishing at infinity}

Fix $1<p<\infty$ and set $\alpha = 1 - 1/p$. For $b > 1/p$ and $t\ge 0$, define
\begin{equation*}
 B_{p,b}(t) = (1 + t)^\alpha\bigl[\log(e(1 + t))\bigr]^{-b}.
\end{equation*}
Multiply the primitive in Proposition~\ref{ex:bounded-oscillating-phase} by $B_{p,b}(-x)$ on $(-\infty,0)$. The resulting perturbation belongs to $L^p(\R)$ and the shift oscillates with increasing amplitude.

\begin{proposition}[Growth of the shift for $L^p$ perturbations]\label{ex:lp-oscillating-phase}
For each fixed $\nu\ge 0$ and every $h\in L^p(\R)\cap L^\infty(\R)$, we have $X^\nu(t) = o(t^\alpha)$. For $\varepsilon\in\R\setminus\{0\}$, set
\begin{equation*}
 H_{\mathrm{in}}(x) =
 \begin{cases}
  \varepsilon B_{p,b}(-x)\sin\log(1-x), & x<0,\\
  0, & x\ge 0,
 \end{cases}
 \qquad
 h = H_{\mathrm{in}}' \quad\text{almost everywhere}.
\end{equation*}
Then $h\in L^p(\R)\cap L^\infty(\R)$, $h\notin L^1(\R)$, and $\lim_{|x|\to\infty} h(x) = 0$. For each fixed $\nu\ge 0$,
\begin{equation*}
 X^\nu(t) = -\frac{\varepsilon}{2}B_{p,b}(t)\sin\log(1+t) + o\bigl(B_{p,b}(t)\bigr)
 \qquad \text{as } t\to\infty.
\end{equation*}
In particular,
\begin{equation*}
 \liminf_{t\to\infty}\frac{X^\nu(t)}{B_{p,b}(t)} = -\frac{|\varepsilon|}{2},
 \qquad
 \limsup_{t\to\infty}\frac{X^\nu(t)}{B_{p,b}(t)} = \frac{|\varepsilon|}{2}.
\end{equation*}
\end{proposition}

\begin{proof}
Here $a_- = a_+ = 1$. Hence~\eqref{eq:lp-incoming-expansion} gives $X^\nu(t) = o(t^\alpha)$, with leading term $\mathcal{I}_h(t) = (H_{\mathrm{in}}(t) - H_{\mathrm{in}}(-t))/2$ and remainder $o(t^{(p-1)/(p+1)})$. The primitive $H_{\mathrm{in}}$ is continuous at $0$ and locally absolutely continuous. For $x<0$, put $r = 1 - x$ and $\ell(r) = \log(er)$. Then
\begin{equation*}
 h(x) = -\varepsilon r^{-1/p}\ell(r)^{-b}
 \left[\left(\alpha - \frac{b}{\ell(r)}\right)\sin(\log r) + \cos(\log r)\right],
\end{equation*}
and $h(x) = 0$ for $x\ge 0$. Thus $h(x)\to 0$ as $x\to\pm\infty$. Since $bp > 1$,
\begin{equation*}
 \int_1^\infty \frac{\dd r}{r\,\ell(r)^{bp}} < \infty,
 \qquad
 \|h\|_{L^p} + \|h\|_\infty \le C_{p,b}|\varepsilon|.
\end{equation*}
Along $x_n = 1 - e^{\pi/2 + 2n\pi}$, we have $|H_{\mathrm{in}}(x_n)|\to\infty$, so $h\notin L^1(\R)$.

Since $H_{\mathrm{in}}(t) = 0$ for $t>0$ and $t^{(p-1)/(p+1)} = o(B_{p,b}(t))$, substitution of $H_{\mathrm{in}}(-t)$ in~\eqref{eq:lp-incoming-expansion} gives the asserted formula for $X^\nu(t)$. Consider the three sequences
\begin{equation*}
 t_n = e^{\pi/2 + 2n\pi} - 1,
 \qquad
 t_n' = e^{3\pi/2 + 2n\pi} - 1,
 \qquad
 \tau_n = e^{n\pi} - 1,
\end{equation*}
along which $\sin\log(1+t)$ equals $1$, $-1$ and $0$, respectively. Together with $|\sin\log(1+t)|\le 1$ this proves the formulas for the $\liminf$ and $\limsup$ and also gives
\begin{equation*}
 \limsup_{t\to\infty}\frac{|X^\nu(t)|}{B_{p,b}(t)} = \frac{|\varepsilon|}{2},
 \qquad
 \liminf_{t\to\infty}\frac{|X^\nu(t)|}{B_{p,b}(t)} = 0. \qedhere
\end{equation*}
\end{proof}

Taking $0 < |\varepsilon| < \eta/C_{p,b}$ gives $\|h\|_{L^p} + \|h\|_\infty < \eta$. Since $B_{p,b}(t)/t^{\alpha-\sigma}\to\infty$ for every $\sigma>0$, the shift tends to opposite infinities along $(t_n)$ and $(t_n')$. This excludes any bound of order $O(t^{1-1/p-\sigma})$. In particular, the exponent $1/2$ in $o(\sqrt{t})$ for $p=2$ is optimal.

\begin{proof}[Completion of the proof of Theorem~\ref{thm:phase-main}]
Parts~\textup{(1)} and~\textup{(2)} follow from Lemma~\ref{lem:phase-uniqueness} and Proposition~\ref{thm:phase-criterion}, respectively. Part~\textup{(3)} follows from Lemma~\ref{ap:constant-limit} and Propositions~\ref{ap:phase-limit} and~\ref{prop:burgers-ap-phase-formula}. We proved part~\textup{(4)} in Section~\ref{sec:sharp-shift}. Propositions~\ref{ex:bounded-oscillating-phase}, \ref{ex:ap-unbounded-phase}, \ref{ex:odd-perturbation-zero-phase} and~\ref{ex:lp-oscillating-phase} give the examples in part~\textup{(5)}. Remark~\ref{ex:smooth-quasiperiodic-realization} gives the smooth quasiperiodic example in~\textup{(b)}. All these perturbations belong to $\mathcal{U}$ by Lemma~\ref{lem:uzm-classes}. In cases~\textup{(a)}, \textup{(b)} and~\textup{(d)}, part~\textup{(1)} shows that any position for which the uniform error tends to zero differs from $X^\nu(t)$ by $o(1)$ and hence cannot converge.
\end{proof}

\subsubsection{Limits of the stability estimates}

Recall the best uniform approximation error $E^\nu(t)$ defined in Section~\ref{subsec:stability-statement}.

\begin{proposition}[Lower bounds on the uniform error]\label{prop:limitations}
\leavevmode
\begin{enumerate}
 \item For $0<\alpha<1/2$, consider the initial datum
 \begin{equation}\label{eq:slow-tail-data}
  u_{\mathrm{in}}(x) = 1 \quad (x<0),
  \qquad
  u_{\mathrm{in}}(x) = -1 - (1+x)^{-\alpha} \quad (x\ge 0).
 \end{equation}
 Then $h\in\mathcal{U}$ and $\sup_{0<\nu\le 1} E^\nu(t) \ge (1 + 5t)^{-\alpha}$ for every $t>0$.
 \item For the unperturbed Riemann data $u_{\mathrm{in}} = \mathcal{S}^0$, one has $\inf_{\nu>0} E^\nu(\nu) > 0$.
\end{enumerate}
Thus membership in $\mathcal{U}$ alone gives no $O(t^{-1/2})$ decay rate uniform for $0<\nu\le 1$. Even for step data the error does not tend to zero uniformly over all $\nu>0$.
\end{proposition}

\begin{proof}
In part~\textup{(1)}, $h(x)\to 0$ as $x\to\pm\infty$, so $h\in\mathcal{U}$ by Lemma~\ref{lem:uzm-classes}. At $x = 3t$ the Hopf--Lax functional is
\begin{equation*}
 \mathcal{F}_t(y) = \int_0^y u_{\mathrm{in}}(z)\dd z + \frac{(3t - y)^2}{2t}.
\end{equation*}
For $y<0$, $\mathcal{F}_t'(y) = y/t - 2 < 0$. For $y>0$, we have $\mathcal{F}_t'(0+) = -5$, $\mathcal{F}_t'(+\infty) = +\infty$ and
\begin{equation*}
 \mathcal{F}_t''(y) = \frac{1}{t} + \alpha(1+y)^{-\alpha-1} > 0.
\end{equation*}
Thus $\mathcal{F}_t$ has a unique minimizer $y_t > 0$ satisfying
\begin{equation*}
 y_t = 4t + t(1 + y_t)^{-\alpha},
 \qquad 4t < y_t < 5t.
\end{equation*}
The minimizer depends smoothly on the spatial variable near $x = 3t$. Hence $u^0(t,\cdot)$ is continuous at $3t$ and
\begin{equation}\label{eq:slow-tail-lower}
 u^0(t, 3t) = -1 - (1 + y_t)^{-\alpha} \le -1 - (1 + 5t)^{-\alpha}.
\end{equation}
Put $e(t) = \sup_{0<\nu\le 1} E^\nu(t)$. Since $\mathcal{S}_b^\nu \ge -1$ for every translate, $u^\nu(t,\cdot)\ge -1 - e(t)$ for $0<\nu\le 1$. Fix $t>0$ and let $\nu\downarrow 0$. By~\eqref{eq:solution-vanishing-main} the same lower bound holds for $u^0(t,\cdot)$ almost everywhere, hence also at $x = 3t$ by continuity. Comparison with~\eqref{eq:slow-tail-lower} gives $e(t) \ge (1 + 5t)^{-\alpha}$.

For part~\textup{(2)}, let $U^\nu$ denote the solution with step datum $\mathcal{S}^0$. Parabolic scaling gives $U^\nu(\nu, \nu z) = U^1(1, z)$. At unit viscosity the initial potential is $-|x|$. The Cole--Hopf formula, as in Proposition~\ref{prop:burgers-phase-ratio}, gives
\begin{equation*}
 \Theta_{\mathrm{CH}}(t,x) = \int_\R G_t(x - y) e^{|y|/2}\dd y,
 \qquad
 U^1 = -\frac{2(\Theta_{\mathrm{CH}})_x}{\Theta_{\mathrm{CH}}}.
\end{equation*}
Let $\delta_0$ be the Dirac measure at zero. The distributional identity $(e^{|x|/2})'' = \frac{1}{4}e^{|x|/2} + \delta_0$ gives
\begin{equation*}
 U_x^1(t,0) = -\frac{1}{2} - \frac{2G_t(0)}{\Theta_{\mathrm{CH}}(t,0)} < -\frac{1}{2} = (\mathcal{S}^1)'(0).
\end{equation*}
Since $\Theta_{\mathrm{CH}}$ is even, $U^1(t,0) = 0$. The only zero of $\mathcal{S}^1$ is the origin. Hence any translate equal to $U^1(1,\cdot)$ would have zero shift, contrary to the strict inequality between the derivatives at the origin. In fact,
\begin{equation*}
 \inf_{a\in\R}\|U^1(1,\cdot) - \mathcal{S}_a^1\|_\infty > 0;
\end{equation*}
indeed, if $\mathcal{S}_{a_n}^1$ converged uniformly to $U^1(1,\cdot)$, evaluation at $x=0$ would give $a_n\to 0$ and hence $U^1(1,\cdot) = \mathcal{S}^1$, a contradiction. Since $\mathcal{S}_a^\nu(\nu z) = \mathcal{S}_{a/\nu}^1(z)$, scaling gives $E^\nu(\nu) = E^1(1) > 0$ for every $\nu>0$.
\end{proof}

\section*{Acknowledgments}
\addcontentsline{toc}{section}{Acknowledgments}
Qian Yuan is supported by the National Natural Science Foundation of China (grant no.~12522113) and the CAS Project for Young Scientists in Basic Research (grant no.~YSBR-031). Yuan Yuan is supported by the National Natural Science Foundation of China (grant no.~12471210).

\end{document}